\documentclass{article}
\usepackage[utf8]{inputenc}
\usepackage{amsmath}
\usepackage{amsfonts, amsmath, amssymb, amscd, amsthm, color, graphicx, mathrsfs, wasysym, setspace, mdwlist, calc, float, mathtools, tikz-cd,enumitem}

\usepackage{libertine,libertinust1math} 
\usepackage{tocloft}
\usepackage{comment}

\usepackage{xcolor}

\usepackage{hyperref}

\usepackage{cleveref}

\hypersetup{colorlinks,
    linkcolor={red!50!black},
    citecolor={blue!80!black},
    urlcolor={blue!80!black}}
\usepackage{float}

\numberwithin{equation}{section}

\renewcommand{\phi}{\varphi}

\renewcommand{\implies}{\Rightarrow}
\renewcommand{\P }{\mathcal P}

\newcommand{\M}{\mathcal M}

\newcommand{\ra}{\rightarrow}
\newcommand{\ca}{\curvearrowright}
\newcommand{\A}{\mathcal A}
\newcommand{\B}{\mathcal B}
\newcommand{\C}{\mathcal C}
\newcommand{\D}{\mathcal D}

\renewcommand{\L}{\mathcal L}
\newcommand{\Q}{\mathcal Q}
\newcommand{\R}{\mathcal R}
\renewcommand{\S}{\mathcal S}
\newcommand{\T}{\mathbb T}
\newcommand{\U}{\mathcal U}

\newcommand{\Z}{\mathcal Z}

\newcommand{\bC}{\mathbb{C}}
\newcommand{\claimqed}{%
  \begingroup
  \renewcommand{\qedsymbol}{\rule{0.675em}{0.675em}}%
  \qed
  \endgroup
}

\newtheorem{thm}{Theorem}[section]
\newtheorem*{thm*}{Theorem}
\newtheorem{cor}[thm]{Corollary}
\newtheorem{lem}[thm]{Lemma}
\newtheorem{claim}[thm]{Claim}
\newtheorem{prop}[thm]{Proposition}

\theoremstyle{definition}
\newtheorem{defn}[thm]{Definition}

\theoremstyle{remark}
\newtheorem{rem}[thm]{Remark}

\theoremstyle{plain}
\newtheorem{introtheorem}{Theorem}
\newtheorem{introcorollary}[introtheorem]{Corollary}

\newcommand{\twoone}{\text{II}_1}

\DeclareMathOperator{\Hom}{Hom}

\renewcommand{\subset}{\subseteq}

\title{Structural results for twisted II$
_1$ factors of product groups}

\author{Ionu\c t Chifan and Nandita Vijayakumar Nair}

\date{}

\begin{document}
\maketitle

\begin{abstract}
\noindent We study tensor decompositions and group reconstruction for scalar-twisted
von Neumann algebras of products of non-amenable, icc, bi-exact groups.
We show that every tensor decomposition arises, up to unitary conjugacy
and amplification, from a partition of the coordinate groups
across which the cocycle splits. This gives prime factors containing
finite-index tensor-product subfactors. For split source cocycles, we
reconstruct an icc target group as a direct product and recover the
coordinate algebras up to amplification. For arbitrary source cocycles,
we obtain a co-amenable direct-product subgroup after quotienting by the
finite FC-subgroup. An explicit counterexample shows that co-amenability
cannot in general be replaced by finite index, even for free source
groups. As a byproduct we also obtain a twisted $W^*$-superrigidity application for products
of property $(T)$ wreath-like product groups.
\end{abstract}

\section{Introduction}

\noindent The study of tensor product decompositions of $\mathrm{II}_1$ factors
goes back to the fundamental question of primeness. A von Neumann algebra $\mathcal M$ is called prime if it cannot be decomposed as a tensor product $\M \ncong\A \bar\otimes \B$ for any  diffuse von Neumann algebras $\A$ and $\B$. The first examples
of (nonseparable) prime $\mathrm{II}_1$ factors were obtained by Popa \cite{Po83},
while Ge subsequently established the primeness of free group factors
using Voiculescu's free entropy theory \cite{Ge98}. This was later
extended, using C$^*$-algebraic techniques by Ozawa, who proved that group von Neumann algebras of icc
hyperbolic groups are in fact solid\footnote{A von Neumann algebra $\M$ is \emph{solid} if for any diffuse subalgebra $\A\subseteq \M$ the relative commutant $\A'\cap \M$ is amenable}, and hence prime \cite{Oz03}.
A breakthrough was the pioneering work of Ozawa and Popa
\cite{OP03}, which established the first unique prime factorization
results for tensor products of $\mathrm{II}_1$ factors arising from
hyperbolic groups and related classes of groups. These results showed
that tensor product decompositions are uniquely determined, up to
permutation of the factors, amplification, and unitary conjugacy.

\noindent A particularly influential development was Popa's new approach
to proving solidity, and hence primeness, of free group factors
\cite{Po06b}, using deformation and spectral gap techniques within
his deformation/rigidity theory. Beyond providing a new proof of
solidity, this work opened up an entirely new approach to studying
the structure of von Neumann algebras. The deformation/spectral gap
method was subsequently developed extensively and has become a
fundamental tool in the study of primeness and rigidity of tensor
product decompositions. These developments have led to numerous
further results on primeness and unique prime factorization; see,
for instance,
\cite{Pe06,CS11,PV11,CKP14,HI17,DHI16,CdSS17,
Dr20,Is19,IM22}, to mention only a few.

\noindent
A closely related direction concerns product rigidity, which asks
whether the direct product structure of a group can be recovered
from its group von Neumann algebra. The first results of this type
were obtained in \cite{CdSS15},
where it was shown that if a group factor associated with a product of
icc hyperbolic groups is isomorphic to the group von Neumann
algebra of an arbitrary group, then the latter must also admit
a corresponding direct product decomposition, with the coordinate
group factors identified up to amplification. Further developments
and extensions of this product rigidity phenomenon were obtained
in \cite{DHI16,CdSS17,CU18,Dr21,CDAD20}.

\noindent
In this paper, we investigate both tensor product decompositions
and product rigidity in the setting of scalar-twisted group
von Neumann algebras.

\noindent A scalar $2$-cocycle on a direct product need not split into
cocycles on the coordinate groups. Its mixed part is described by a
bicharacter, which records the scalar commutation relations between
the canonical coordinate unitaries. Thus the coordinate groups may
commute while their twisted von Neumann algebras do not. Our results
identify the effect of this obstruction on tensor decompositions and
on reconstruction from another twisted group presentation.
Throughout the introduction, all groups are countable and all cocycles
are normalized and scalar-valued. We write $\mu\sim\nu$ for
cohomologous cocycles and $G_J=\prod_{j\in J}G_j$.
\vskip 0.05in
\noindent Our first result describes tensor decompositions of twisted
factors associated with finite products of non-amenable bi-exact groups in the sense of Ozawa \cite{Oz03,Oz04,BO08}; see
Theorem~\ref{thm:classification tensors of twist}.

\begin{introtheorem}\label{introthm:tensor-decomposition}
Let $G_1,\ldots,G_n$ be non-amenable, icc, bi-exact groups, let
$G=G_1\times\cdots\times G_n$, and let $\mu\in Z^2(G,\mathbb T)$.
Suppose that $\mathcal M=\mathcal L_\mu(G)
=\mathcal P_1\bar\otimes\mathcal P_2$, where $\mathcal P_1$ and
$\mathcal P_2$ are $\mathrm{II}_1$ factors. Then one can find a partition
$J_1\sqcup J_2=\overline{1,n}$ into nonempty subsets such that
$\mu\sim\mu_1\times\mu_2$, where
$\mu_i\in Z^2(G_{J_i},\mathbb T)$. Moreover, one can find $t>0$, a unitary
$u\in\mathcal M$, and a permutation $\sigma$ of $\overline{1,2}$ such that
\begin{equation*}
 u\mathcal P_{\sigma(1)}^t u^*=\mathcal L_{\mu_1}(G_{J_1})
 \text{ and }
 u\mathcal P_{\sigma(2)}^{1/t}u^*=\mathcal L_{\mu_2}(G_{J_2}).
\end{equation*}

\end{introtheorem}

\noindent In particular, a nonsplit cocycle on a direct product of two such
groups yields a prime factor. The finite-order bicharacters on products
of free groups yield the following consequence of
Corollary~\ref{relsoliditycontrol}.

\begin{introcorollary}
For every integer $q\ge2$, one can find $\omega_q\in Z^2(\mathbb F_2\times \mathbb F_2,\mathbb T)$ such that
$\mathcal L_{\omega_q}(\mathbb F_2\times\mathbb F_2)$ is a prime
$\mathrm{II}_1$ factor containing a subfactor isomorphic to
$\mathcal L(\mathbb F_{q+1})\bar\otimes\mathcal L(\mathbb F_2)$
with Jones index $q$.
\end{introcorollary}

\noindent We next investigate to what extent the algebraic structure of a group can be reconstructed from a twisted group von Neumann algebra. In the case of a split source cocycle, we recover the direct-product decomposition of the target group and the splitting of its cocycle, provided that the target group is icc. Building on the methods developed in \cite{Io11,CdSS15,DHI16}, we obtain the following product rigidity result for twisted group von Neumann algebras.

\begin{introtheorem}\label{introthm:twisted product rigidity}
Let $G_1,G_2$ be nonamenable icc bi-exact groups, let
$\mu_i\in Z^2(G_i,\mathbb T)$, and let
$\mathcal P_i=\mathcal L_{\mu_i}(G_i)$, for $i=1,2$.
Suppose that
$\mathcal M=\mathcal P_1\bar\otimes\mathcal P_2=\mathcal L_\nu(H)$,
where $H$ is icc and $\nu\in Z^2(H,\mathbb T)$.
Then there are non-amenable icc subgroups $H_1,H_2<H$ such that
$H=H_1\times H_2$ and $\nu\sim\nu_1\times\nu_2$, where
$\nu_i=\nu|_{H_i\times H_i}$. Moreover, one can find $t>0$ and a
unitary $u\in\mathcal M$ such that
\begin{equation*}
 u\mathcal L_{\nu_1}(H_1)u^*=\mathcal P_1^t
 \text{ and }
 u\mathcal L_{\nu_2}(H_2)u^*=\mathcal P_2^{1/t},
\end{equation*}
inside the tensor decomposition
$\mathcal M=\mathcal P_1^t\bar\otimes\mathcal P_2^{1/t}$.
\end{introtheorem}

\noindent In particular, this result generalizes the main results of \cite{CdSS15,CDAD20} and follows from Theorems~\ref{thm:extraction}, \ref{thm:localfi}, \ref{thm: virtual product} and~\ref{thm:global} in the main text. Without the icc assumption on $H$, we still obtain virtual product rigidity, up to a finite normal subgroup. More precisely, Theorem~\ref{thm: virtual product} shows that a finite-index subgroup of the target group admits a direct-product decomposition after quotienting by a finite normal subgroup.

\noindent Theorem \ref{introthm:twisted product rigidity} can be used effectively to establish superrigidity results of twisted algebras of direct products of property (T) wreath-like product groups. To properly introduce the result we first recall this notion. For countable groups $A,B$ and an action $B\curvearrowright I$, we
write $\mathcal{WR}(A,B\curvearrowright I)$ for the class of
wreath-like products introduced in \cite{CIOS21}. These are
extensions $1\to A^{(I)}\to G\xrightarrow{\pi}B\to1$ such that
$gA_jg^{-1}=A_{\pi(g)j}$ for every $g\in G$ and $j\in I$, where
$A_j$ denotes the $j$-th copy of $A$ in
$A^{(I)}=\bigoplus_{j\in I}A_j$. We call $A^{(I)}$ the base.
Combining our Theorem \ref{introthm:twisted product rigidity} with \cite[Theorem A]{CY26} and
\cite[Theorem F]{CFQOT26} we obtain the following corollary.

\begin{introcorollary}\label{introcor:wreathlike-twisted-products}
For $i=\overline{1,2}$, let $G_i\in\mathcal{WR}(A_i,B_i\curvearrowright I_i)$
be a group with property $(T)$, where $A_i$ is nontrivial
free abelian, $B_i$ is a nontrivial icc subgroup of a hyperbolic
group, and $B_i\curvearrowright I_i$ is an action on a nonempty
countable set with amenable stabilizers.
Let $\mu_i\in Z^2(G_i,\mathbb T)$ have cohomologically trivial
restriction to the base $A_i^{(I_i)}$, and denote by
$G=G_1\times G_2$ and $\mu=\mu_1\times\mu_2$.

\noindent Suppose that $H$ is icc, $\nu\in Z^2(H,\mathbb T)$, and
$\Theta:\L_\mu(G)\to \L_\nu(H)$ is any $*$-isomorphism.

\noindent Then there are a group isomorphism $\delta:G\to H$, a map
$b:G\to\mathbb T$, and a unitary $w\in \L_\nu(H)$ such that for every $g\in G$ we have 
\[
 \Theta(u_g)=b(g)wv_{\delta(g)}w^*
 \text { and }
 \mu\sim \nu\circ(\delta\times\delta).
\]
More precisely, $\mu(g,h)=b(g)b(h)\overline{b(gh)}
\nu(\delta(g),\delta(h))$ for all $g,h\in G$.
In particular, $H\cong G_1\times G_2$ and the isomorphism
identifies the corresponding scalar cohomology classes.
\end{introcorollary}

\noindent We then ask what can be reconstructed when the source cocycle is arbitrary, rather than a product cocycle as above. A reconstruction result remains possible, but the conclusion is considerably weaker: finite index is replaced by co-amenability, and we pass to a quotient by an amenable normal subgroup, which in fact can be chosen finite. Recall that a subgroup $S<H$ is co-amenable if the action of $H$ on $H/S$ admits an invariant mean. We obtain the following result.

\begin{introtheorem}\label{introthm:general-cocycles}
Let $G_1,G_2$ be non-amenable icc bi-exact groups, and let
$\mu\in Z^2(G_1\times G_2,\mathbb T)$.
Suppose that
$\mathcal L_\mu(G_1\times G_2)\cong\mathcal L_\nu(H)$ for a group
$H$ and $\nu\in Z^2(H,\mathbb T)$.
Then its FC center, $F_H=\operatorname{FC}(H)$ (i.e.\ the subgroup of all finite
conjugacy classes of $H$) is finite, and $H/F_H$ contains a co-amenable subgroup
isomorphic to a direct product of two non-amenable groups.
In particular, if $H$ is icc or torsion-free, then $H$ itself contains
such a co-amenable direct product.
\end{introtheorem}

\noindent This conclusion concerns the group quotient; no descent of $\nu$ to $H/F_H$ is asserted. The next result shows that the co-amenability conclusion is optimal in general, without additional assumptions on the initial data. In particular, the co-amenable product in Theorem~\ref{introthm:general-cocycles} cannot, in general, be chosen to have finite index. Its construction and the additional coordinate-algebra properties are given in Theorem~\ref{thm:counterexample}.

\begin{introtheorem}\label{introthm:counterexample}
There are a normalized scalar $2$-cocycle $\mu$ on
$\mathbb F_\infty\times\mathbb F_\infty$, trivial on both coordinate
groups, and a torsion-free icc group $H$ such that
$\mathcal L_\mu(\mathbb F_\infty\times\mathbb F_\infty)
\cong\mathcal L(H)$.
Every finite-index subgroup of $H$ has trivial amenable radical,
and no finite-index subgroup of $H$ is a direct product of two
nontrivial groups. Nevertheless, $H$ contains a normal coamenable
subgroup of infinite index which is a direct product of two
nonamenable groups.
\end{introtheorem}

\noindent Thus, the obstruction persists even when the source groups are weakly amenable and the target has trivial amenable radical. As an application of the split-cocycle reconstruction theorem, Corollary~\ref{cor:wreathlike-twisted-products} gives twisted superrigidity for products of property $(T)$ wreath-like groups, under the stated hypotheses on the groups and on the restrictions of the cocycles to their bases.

\noindent The proofs use relative solidity and Popa's intertwining
techniques, together with Ioana's ultrapower method and the
finite-index and reconstruction arguments developed in
\cite{Io11,CdSS15,CKP14,DHI16}. For arbitrary source cocycles,
we additionally analyze the compact conjugation action on the
virtual-centralizer algebra. A uniform bound on its irreducible
representation dimensions allows us to pass to a coamenable
subgroup and recover commutation modulo a finite group.


\noindent{\bf Acknowledgments.} First author was supported in part by NSF grant DMS-2452247. Second author was supported in part by NSF grant DMS-2452247, Erwin and Peggy Kleinfeld Graduate Fellowship fund, and the Graduate College Post-Comprehensive Research Fellowship from the University of Iowa.

\noindent{\bf AI statement.}
ChatGPT Astra 6 was used to assist in constructing the counterexample
presented in Theorem~\ref{thm:counterexample}. Some of the results
in Section~9, including Lemmas~\ref{gen:degree}
and~\ref{gen:compact-amenable}, were also obtained with its assistance.
It was further used to check some of the mathematical arguments
and proofs, particularly those in Section~9, to improve the
organization and presentation of the results, to revise and
simplify several proofs originally written by the authors, and
to polish the English throughout the manuscript. The authors
take full responsibility for the mathematical content and the
final form of all results.
\section{Preliminaries on groups}

This section reviews the basic structure of low-degree group cohomology with coefficients in the unit circle $\T\subset\mathbb C$ and its implications. We begin with the definition of a 2-cocycle on a group.
\begin{defn}
    Let G be a group with identity $e$. A \emph{(normalized) 2-cocycle on $G$} is a map $\mu:G\times G\rightarrow \T$ satisfying:
    \begin{itemize}
        \item  $\mu(g,hk)\mu(h,k)=\mu(gh,k)\mu(g,h)$, for all  $g,h,k\in G$.
        \item  $\mu(g,e)=\mu(e,g)=1$, for any $g\in G$. 
    \end{itemize}
\end{defn}
\noindent This notion of a 2-cocycle coincides with the standard definition in group cohomology where the group $G$ acts trivially on the $\mathbb Z(G)$-module $\T$. Under these constraints, we identify the ${\rm zero}^{\rm th}$ cohomology group $H^0(G,\T)$ with $\T$, the first cohomology group $H^1(G,\T)$ with $\Hom(G,\T)$, the group of all homomorphisms from $G$ to $\T$, and $H^2(G,\T)$ with the equivalence classes of all central extensions of $G$. 

\noindent For the $n^\text{th}$ cohomology group, we denote by $C^n(G,T)$ the set of all $n$-cochains, by $Z^n(G,\T)$ the group of all $n$-cocycles, and by $B^n(G,\T)$ the subgroup of all $n$-coboundaries. A \emph{1-cocycle} in $Z^1(G,\T)$ is a group homomorphism $\alpha:G\to\T$. A \emph{2-coboundary} in $Z^2(G,T)$ is the image of a 1-cochain $\phi:G\to\T$ under the boundary map $\delta$ given by $\delta(\phi)(x,y)=\phi(x)\phi(y)\overline{\phi(xy)}$ for any $x,y\in G$. A \emph{3-coboundary} generated by a 2-cochain $\gamma:G\times G\to\T$ is the map $\delta(\gamma):G\times G\times G\to \T$ given by $\delta(\gamma)(x,y,z)=\gamma(y,z)\overline{\gamma(xy,z)}\gamma(x,yz)\overline{\gamma(x,y)}$ for any $x,y,z\in G$.

\noindent Since the action of $G$ on $\T$ is trivial, and $\T$ is an injective $\mathbb Z$-module, the dual universal coefficients theorem for group cohomology applied to the 2-cohomology group relates it to the second homology group of $G$ with coefficients in $Z$ as $H^2(G,T)\cong \Hom(H_2(G,\mathbb Z),\T)$. Via the Künneth theorem for homology with coefficients in $\mathbb Z$, we obtain that for a product $G=G_1\times G_2$ of groups $G_1$ and $G_2$, $H_2(G,\mathbb Z)\cong \bigoplus_{i+j=2} H_i(G_1,\mathbb Z)\otimes H_j(G_2,\mathbb Z)$. For any group $K$, the first two homology groups of $H$ with coefficients in $\mathbb Z$ are characterized as $H_0(K,\mathbb Z)\cong \mathbb Z$, $H_1(K,\mathbb Z)\cong K/[K,K]=K_{ab}$, the abelianization of $K$, and so for $G=G_1\times G_2$, we have $H_2(G,\mathbb Z)\cong \bigoplus_{i+j=2} H_i(G_1,\mathbb Z)\otimes H_j(G_2,\mathbb Z)\cong H_2(G_1,\mathbb Z)\oplus H_2(G_2,\mathbb Z)\oplus \big((G_1)_{ab}\otimes (G_2)_{ab}\big)$. By the properties of $\Hom$ with respect to direct sums and tensor products, we obtain the following result:
\begin{align}
    H^2(G,T)&\cong \Hom(H_2(G,\mathbb Z),\T)\\
    &\cong \Hom(H_2(G_1,\mathbb Z)\oplus H_2(G_2,\mathbb Z)\oplus \big((G_1)_{ab}\otimes (G_2)_{ab}\big),\T)\\
    &\cong \Hom(H_2(G_1,\mathbb Z),\T)\oplus \Hom(H_2(G_2,\mathbb Z),\T)\oplus \Hom((G_1)_{ab}\otimes (G_2)_{ab},\T)\\
    &\cong H^2(G_1,\T)\oplus H^2(G_2,\T) \oplus \Hom((G_1)_{ab}\otimes (G_2)_{ab},\T)
\end{align}
where $\Hom((G_1)_{ab}\otimes (G_2)_{ab},\T)$ is the group of bicharacters of $(G_1)_{ab}\times (G_2)_{ab}$. The following theorem explicitly constructs the bicharacter corresponding to a 2-cocycle $\mu$ on $G$ and shows that the 2-cocycles on $G_1$ and $G_2$ given by this isomorphism is the natural restriction of $\mu$ to the subgroup.

\begin{thm}\label{structure1}
Let $G = G_1 \times G_2$. Every $2$-cocycle ${\mu}\in Z^2(G_1 \times G_2, \T)$ is cohomologous to a cocycle $\mu'$ of the form
\begin{equation}
\mu'((g, h), (g', h')) = \mu_1(g, g') \mu_2(h, h') \kappa(g, h'),
\end{equation}
where:
\begin{enumerate}
    \item For $i=1,2$, $\mu_i \in Z^2(G_i, \T)$ is the restriction of $\mu$ to $G_i\times G_i$, where $G_i$ is identified with its copy $G_i\times \{e\}\in G$.
    \item $\kappa: G_1 \times G_2 \to \T$ is a bicharacter, i.e. satisfies $\kappa(gg', h) = \kappa(g, h)\kappa (g', h)$ and $\kappa (g, hh') = \kappa(g, h)\kappa(g, h')$. for all $g,g'\in G_1$ and $h,h'\in G_2$.
\end{enumerate}
\end{thm}
\begin{proof}
Let $\kappa(g,h):=\mu((g,e),(e,h))\overline{\mu((e,h),(g,e))}$ for every $(g,h)\in G$. Applying the cocycle identity to triples with two elements in one coordinate subgroup and one in the other shows that $\kappa$ is multiplicative in each variable. Let $\tau:G\rightarrow\T$ be the 1-cochain given by $\tau(g,h):=\mu\big((e,h),(g,e)\big)$. Applying the cocycle identity repeatedly to the indicated triples gives the following formula, which shows that $\mu'=\mu\,\delta\tau$: 
\begin{align}\label{prodbichar}
    \mu((g, h), (g', h')) 
    &= \dfrac{\mu((g,h),(e,h'))\mu((g,hh'),(g',e))}{\mu((e,h'),(g',e))}\tag{$(g,h),(e,h'),(g',e)$}\\
    &=\dfrac{\mu((e,h),(g,h'))\mu((g,hh'),(g',e))\mu((g,e),(e,h'))}{\mu((e,h),(g,e))\mu((e,h'),(g',e))}\tag{$(e,h),(g,e),(e,h')$}\\
    &=\dfrac{\mu((e,hh'),(g,e))\mu((g,hh'),(g',e))\mu((e,h),(e,h'))\mu((g,e),(e,h'))}{\mu((e,h'),(g,e))\mu((e,h),(g,e))\mu((e,h'),(g',e))}\tag{$(e,h),(e,h'),(g,e)$}\\
    &=\dfrac{\mu((g,e),(g',e))\mu((e,h),(e,h'))\mu((g,e),(e,h'))\mu((e,hh'),(gg',e))}{\mu((e,h'),(g,e))\mu((e,h),(g,e))\mu((e,h'),(g',e))}\tag{$(e,hh'),(g,e),(g',e)$}\\
    &=\mu_1(g, g') \mu_2(h, h') \kappa(g, h')\dfrac{\tau(gg',hh')}{\tau(g,h)\tau(g',h')}
\end{align} 
\end{proof}

\noindent For ease of notation, we let $\mu(g,h)$ denote $\mu\big((g,e),(e,h)\big)$ for every $g\in G_1$ and $h\in G_2$.

\begin{cor}\label{0.1} Let $G =G_1 \times G_2 $ be a product group, let $\mu:G\times G\ra \T$ be a $2$-cocycle and $\mu_i$ be defined as in \ref{structure1} for $i=1,2$. Then the following are equivalent:
\begin{enumerate}
    \item\label{cond1} For $i=1,2$ there exist $\mu_i^\prime: G_i\times G_i \ra \T$ $2$-cocycle such that $\mu$ is cohomologous to $\mu_1^\prime \times \mu_2^\prime$.
    \item\label{cond2} $\mu$ is cohomologous to $\mu_1\times\mu_2$.
    \item\label{cond3} $\mu(g_1,g_2)= \mu(g_2, g_1)$ for every $g_i\in G_i$, $i=1,2$.
\end{enumerate}
\begin{proof} Let $\kappa$ be as defined in \ref{structure1}.

\noindent \ref{cond1}$\implies$\ref{cond2}: If $\mu$ is cohomologous to $\mu_1^\prime\times\mu_2^\prime$, by \ref{structure1}, $\mu_1^\prime\times\mu_2^\prime$ is cohomologous to $\mu'$ and there is a 1-cochain $\alpha:G\rightarrow\T$ such that for $(g,h),(g'h')\in G$, we have: \begin{equation}
    \kappa(g,h')=\frac{\alpha(g,h)\alpha(g',h')}{\alpha(gg',hh')}(\mu_1^\prime\overline{\mu_1})(g,g')(\mu_2^\prime\overline{\mu_2})(h,h')
\end{equation}
Since $(g,e)$ and $(e,h)$ commute for $g\in G_1,h\in G_2$ and our 2-cocycles are normalized, we get:
\begin{align*}
    \kappa(g,h)&=\dfrac{\alpha(g,e)\alpha(e,h)}{\alpha(ge,eh))}(\mu_1^\prime\overline{\mu_1})(g,e)(\mu_2^\prime\overline{\mu_2})(e,h)\\
    &=\dfrac{\alpha(e,h)\alpha(g,e)}{\alpha(eg,he)}(\mu_1^\prime\overline{\mu_1})(e,g)(\mu_2^\prime\overline{\mu_2})(h,e)=\kappa(e,e)=1
\end{align*} and thus $\mu\cong\mu_1\times\mu_2$.

\noindent \ref{cond2}$\implies$\ref{cond3}: Let $\mu$ be cohomologous to $\mu_1\times\mu_2$. In the proof of \ref{cond1}$\implies$\ref{cond2}, we let $\mu_i^\prime=\mu_i$ for $i=\overline{1,2}$, and similarly conclude that for any $g_1\in G_1,g_2\in G_2$, $\kappa(g_1,g_2)=\mu\big((g_1,e),(e,g_2)\big)\overline{\mu\big((e,g_2),(g_1,e)\big)}=1$, and hence $\mu(g_1,g_2)=\mu(g_2,g_1)$.

\noindent \ref{cond3}$\implies$\ref{cond1}:  Suppose $\mu(g_1,g_2)= \mu(g_2, g_1)$ for every $g_i\in G_i,i=1,2$. By definition, $\kappa(g,h)=\mu(g,h)\overline{\mu(h,g)}= 1$, and so the bicharacter $\kappa\equiv 1$ on $G$. By \ref{structure1}, $\mu$ is cohomologous to $\mu_1\times\mu_2$ and \ref{cond2} holds.
\end{proof}
    
\end{cor}
\begin{cor} Let $G =G_1 \times G_2 $ be a product of perfect groups. Then any $2$-cocycle  $\mu:G\times G\ra \T$ is cohomologous to $\mu_1 \times \mu_2$ for some $\mu_i\in Z^2(G_i,\T)$, $i=\overline{1,2}$.     
\end{cor}

\begin{proof}
$G$ is perfect since $G_1$ and $G_2$ are perfect, and by the Künneth theorem for homology, we have \begin{equation}\label{perfgrphom}
    H_2(G,\mathbb Z)\cong H_2(G_1,\mathbb Z)\oplus H_2(G_2,\mathbb Z) \oplus \big({(G_1)}_{ab}\otimes {(G_2)}_{ab}\big)\cong H_2(G_1,\mathbb Z)\oplus H_2(G_2,\mathbb Z)
\end{equation} Since $H^2(G,\T)\cong\Hom(H_2(G,\mathbb Z),\T)$, the above equation implies $H^2(G,\T)\cong H^2(G_1,\T)\oplus H^2(G,\T)$. Therefore, any $\mu\in Z^2(G,\T)$ is cohomologous to $\mu_1\times\mu_2$ for some $\mu_i\in Z^2(G_i,\T)$, $i=\overline{1,2}$.
\end{proof}

\begin{prop} Let $\mu\in Z^2(G\times H , \mathbb T)$. Let $G_0 =\{ g\in G\,|\,\mu(g,h)=\mu(h,g) \text{ for all } h\in H \}$. Then $G_0 <G$ is a normal subgroup such that $G/G_0$ is abelian.
    
\end{prop}

\subsection{Examples of cocycles on product groups}

Let $\mathbb F_n=\langle x_1,\ldots,x_n\rangle$ and
$\mathbb F_m=\langle y_1,\ldots,y_m\rangle$, where $n,m\geq2$.
Denote their abelianization maps by
$E:\mathbb F_n\to\mathbb Z^n$ and
$F:\mathbb F_m\to\mathbb Z^m$. Thus $E_i(g)$ is the exponent sum
of $x_i$ in $g$, and $F_j(h)$ is the exponent sum of $y_j$ in $h$.
The following description makes the mixed part of a cocycle explicit.

\begin{prop}\label{prop:free-group-cocycles}
For $\Theta\in M_{n,m}(\mathbb R/\mathbb Z)$, let
\begin{equation}\label{eq:free-group-cocycles}
\begin{split}
\kappa_\Theta(g,h)
 &=\exp\!\bigl(2\pi i E(g)^{\mathsf T}\Theta F(h)\bigr),\\
\omega_\Theta\bigl((g,h),(g',h')\bigr)
 &=\kappa_\Theta(g,h').
\end{split}
\end{equation}
Then $\kappa_\Theta$ is a bicharacter and $\omega_\Theta$ is a
normalized scalar $2$-cocycle on $\mathbb F_n\times\mathbb F_m$,
trivial on both factors. Every scalar $2$-cocycle on this product
is cohomologous to $\omega_\Theta$ for a unique $\Theta$.
Moreover, $\omega_\Theta$ is cohomologous to a split cocycle if
and only if $\Theta=0$ in $M_{n,m}(\mathbb R/\mathbb Z)$.
\end{prop}

\begin{proof}
The homomorphism properties of $E$ and $F$ show that
$\kappa_\Theta$ is a bicharacter, and its multiplicativity in each
variable gives the cocycle identity for $\omega_\Theta$.
Normalization and triviality on the two factors follow directly
from the definition. Every bicharacter factors through the two
abelianizations and is determined by its values on $(x_i,y_j)$.
Writing these values as $\exp(2\pi i\theta_{ij})$ gives the unique
matrix $\Theta\in M_{n,m}(\mathbb R/\mathbb Z)$.

\noindent Free groups have cohomological dimension one, so
$H^2(\mathbb F_n,\mathbb T)=H^2(\mathbb F_m,\mathbb T)=0$;
see \cite{Br82}. Theorem~\ref{structure1} therefore shows that
every scalar $2$-cocycle on the product is cohomologous to one
of the displayed cocycles. A scalar coboundary has equal values
on $(s,t)$ and $(t,s)$ whenever $s$ and $t$ commute. Consequently,
the mixed commutation ratio is unchanged under cohomology.
For $\omega_\Theta$, this ratio at $((g,e),(e,h))$ is
$\kappa_\Theta(g,h)$. This proves uniqueness and, by
Corollary~\ref{0.1}, the last assertion.
\end{proof}

\noindent In particular, the map $\Theta\mapsto[\omega_\Theta]$
identifies $H^2(\mathbb F_n\times\mathbb F_m,\mathbb T)$ with
$(\mathbb R/\mathbb Z)^{nm}$. For the canonical projective
unitaries, the mixed relations are
$u_{(x_i,e)}u_{(e,y_j)}=\exp(2\pi i\theta_{ij})
u_{(e,y_j)}u_{(x_i,e)}$. Thus a nonzero matrix gives a nontrivial
mixed class, rather than a twist on either coordinate group.

\noindent A useful finite-order example is obtained by taking
$\theta_{11}=1/q$ and all other entries zero, where $q\geq2$.
Denote the resulting cocycle by $\omega_q$; explicitly,
\begin{equation}\label{eq:finite-order-free-cocycle}
\omega_q\bigl((g,h),(g',h')\bigr)
 =\exp\!\left(\frac{2\pi i}{q}E_1(g)F_1(h')\right).
\end{equation}
Its cohomology class has order $q$ by the preceding proposition.
The subgroup $K_q=\ker(E_1\bmod q)<\mathbb F_n$ is normal and
has index $q$, and the restriction of $\omega_q$ to
$K_q\times\mathbb F_m$ is trivial. By the Schreier index formula,
$K_q\cong\mathbb F_{1+q(n-1)}$. Corollary~\ref{relsoliditycontrol}
will show that these cocycles yield prime factors containing
finite-index tensor-product subfactors.

\noindent More generally, if one of two groups has finite
abelianization, every bicharacter on their product factors through
finite quotients of both groups. Indeed, the homomorphism from
the other group into the character group of that finite
abelianization has finite image. The two radicals therefore have
finite index, and the mixed cocycle is trivial on their product.
This observation does not by itself guarantee a nontrivial mixed
class; such a class requires a nontrivial pairing of the two
abelianizations.

\section{Preliminaries on von Neumann algebras}

Let $G$ be a countable group and let $\mu\in {\rm Z}^2(G,\T)$ be a normalized scalar $2$-cocycle. Denote by $(u_g)_{g\in G}$ the canonical projective unitaries on $\ell^2G$, given by $u_g\delta_h=\mu(g,h)\delta_{gh}$, for all $g,h\in G$. Then $u_gu_h=\mu(g,h)u_{gh}$, and the twisted group von Neumann algebra is $\L_\mu(G)=\{u_g\,|\,g\in G\}''$. It is equipped with the canonical trace $\tau(u_g)=\mathbf 1_{\{e\}}(g)$. Every $x\in\L_\mu(G)$ has a Fourier decomposition $x=\sum_{g\in G}x_gu_g$, converging in $\|\cdot\|_2$. For a subgroup $H<G$, we denote by $\L_\mu(H)$ the von Neumann subalgebra generated by $\{u_h\,|\,h\in H\}$.

\begin{prop}
If $c_1, c_2 \in H^2(G, \mathbb T)$ are two cohomologous cocycles then $\L_{c_1}(G) \cong \L_{c_2}(G)$.  
\end{prop}

\noindent The cocycle decomposition from the group-theoretic preliminaries gives the following description of twisted group von Neumann algebras of direct products.

\begin{prop}\label{prop:product-diagonal}
Let $G=G_1\times G_2$ and let $\mu\in {\rm Z}^2(G,\T)$. Denote by $\mu_i$ the restriction of $\mu$ to $G_i$, for $i=1,2$, and let $\beta:G_2\times G_1\to\T$ be the bicharacter given by $\beta(h,g)=\mu((e,h),(g,e))\overline{\mu((g,e),(e,h))}$. Put $\mu_\beta((g,h),(g',h'))=\beta(h,g')$. Then $\L_\mu(G)$ is isomorphic, via a trace preserving isomorphism, to the diagonal subalgebra
\[
\Bigl\{(u_g^{(1)}\otimes u_h^{(2)})\otimes v_{(g,h)}
\,|\,g\in G_1,\ h\in G_2\Bigr\}''
\subset
\bigl(\L_{\mu_1}(G_1)\bar\otimes\L_{\mu_2}(G_2)\bigr)
\bar\otimes\L_{\mu_\beta}(G),
\]
where $(u_g^{(i)})_{g\in G_i}$ and $(v_s)_{s\in G}$ are the corresponding canonical unitaries. In particular, if $\beta=1$, then $\L_\mu(G)\cong\L_{\mu_1}(G_1)\bar\otimes\L_{\mu_2}(G_2)$.
\end{prop}
\begin{proof}
First observe that if $c_1,c_2\in  Z^2(\Lambda,\T)$ have canonical unitaries $(a_s)_{s\in\Lambda}$ and $(b_s)_{s\in\Lambda}$, respectively, then $(a_s\otimes b_s)(a_t\otimes b_t)=c_1(s,t)c_2(s,t)a_{st}\otimes b_{st}$. Moreover, the tensor product trace satisfies $(\tau_1\otimes\tau_2)(a_s\otimes b_s)=\mathbf 1_{\{e\}}(s)$. Thus the correspondence $u_s\mapsto a_s\otimes b_s$ extends to a normal trace preserving isomorphism of $\L_{c_1c_2}(\Lambda)$ onto the diagonal subalgebra generated by these unitaries.

\noindent By the cocycle decomposition from the group-theoretic preliminaries, $\mu$ is cohomologous to $(\mu_1\times\mu_2)\mu_\beta$. The preceding proposition therefore allows us to replace $\mu$ by this cocycle. Applying the above observation with $c_1=\mu_1\times\mu_2$ and $c_2=\mu_\beta$, and using the canonical identification $\L_{\mu_1\times\mu_2}(G)=\L_{\mu_1}(G_1)\bar\otimes\L_{\mu_2}(G_2)$, gives the claimed diagonal realization. When $\beta=1$, the cocycle $\mu$ is cohomologous to the split cocycle $\mu_1\times\mu_2$, which proves the last assertion.
\end{proof}

\begin{prop}\label{relcom1} Let $H<G$ be groups and let $\mu\in {\rm Z}^2(G, \T)$. If $\M= \L_\mu(G)$, then $\L_\mu(H)'\cap \M \subseteq \L_\mu({\rm vC}_G(H))$.
\end{prop}
\begin{proof}
Fix $x\in \mathcal L_\mu(H)'\cap\mathcal M$ and consider its Fourier decomposition $x=\sum_{g\in G} x_g u_g$ with $x_g\in \mathbb C$. Since $x u_h =u_h x$ for all $h\in H$ using the above decomposition we get that $\sum_g \mu(g,h) x_g u_{gh}= \sum_g \mu(h,g)x_g u_{hg}$. Reindexing we get $\sum_s \mu(sh^{-1},h) x_{sh^{-1}} u_s= \sum_s \mu(h, h^{-1}s) x_{h^{-1}s} u_s$. Identifying the Fourier coefficients we get $\mu(sh^{-1},h) x_{sh^{-1}}= \mu(h,h^{-1}s)x_{h^{-1}s}$ for all $s\in G$ and $h\in H$. This further implies that \begin{equation}\label{commrel1}x_s= \overline{\mu(s,h)}\mu(h,h^{-1}sh) x_{h^{-1}sh}\text{ for all }s\in G, h\in H.\end{equation} 
In particular, taking absolute values we have that $|x_s|=|x_{h^{-1}sh}|$ for all $s\in G, h\in H$. Since the coefficients of $x$ are $\ell^2$-summable, we have $x_s\neq 0$ only if the $H$-conjugation orbit $\{h^{-1}g h\,|\,h\in H\}$ is finite, i.e.\ $s\in {\rm vC}_G(H)$. Thus $x\in \mathcal L_\mu({\rm vC}_G(H))$, as desired.   
\end{proof}.

\begin{prop}\label{relcomprod} Let $G=H\times K$ where $H$ is icc and let $\mu\in Z^2(G, \T)$. Let $H_0 \leqslant H$ be a finite index subgroup. If $\M = \L_\mu(G)$ then $\L_\mu (H_0)'\cap \M= \L_\mu (K_0)$ where $K_0 =\{ g\in K\,|\,\mu(g,h)=\mu(h,g)  \text{ for all }h\in H_0\}$. 

\end{prop}
\begin{proof} First we argue the virtual centralizer satisfies ${\rm vC}_G(H_0)= K$. We only need to show  ${\rm vC}_G(H_0)\leqslant K$ as the opposite containment is obvious. Towards this fix $g \in{\rm vC}_G(H_0)$ and write $g=ab$ with $a\in K, b\in H$. If $1\neq b$, since $H$ is icc and $H_0\leqslant H$ has finite index, then the orbit $b^{H_0}$ is infinite. Since $G= K\times H$ we further have that $g^{H_0} = a (b^{H_0})$ and hence $g^{H_0}$ is infinite. This concludes our claim.

\noindent By Proposition \ref{relcom1} we have $\mathcal L_\mu(H_0)'\cap\mathcal M \subseteq \mathcal L_\mu(K)$. Fix $x\in \mathcal L_\mu(H_0)'\cap\mathcal M$ and consider its Fourier decomposition $x=\sum_{g\in K} x_g u_g$ with $x_g\in \mathbb C$. Notice that the relation \eqref{commrel1} in the proof of the previous result, becomes that for all  $s\in K$ with $x_s\neq 0$ we must have
$\mu(s,h)=\mu(h,s)
\text{ for all }h\in H_0.$ 

\noindent Denote by $K_0 =\{ g\in K\,|\,\mu(g,h)=\mu(h,g), \text{ for all }h\in H_0\}$, and note it forms a subgroup of  $K$. The conclusion then follows from the above relations.
\end{proof}

\begin{lem} The group $K_0$ defined in the previous proposition is co-amenable in $K$.
    
\end{lem}

\begin{lem}\label{lem:comm1} Let $G=G_1\times G_2$ and let $\mu \in Z^2(G, \mathbb T)$. Let $\M = \L_\mu(G)$ be the corresponding von Neumann algebra. For every $i\in \overline{1,2}$ let $G_i':=[G_i,G_i]<G_i$ be its commutator. Then we have that \begin{equation}[\L_\mu(G'_i), \L_\mu(G_{3-i})]=0,\text{ for all }i=1,2.\end{equation}    
    
\end{lem} 
\begin{proof} For simplicity, denote by
 $a_g=u_{g}$ and $b_h=u_{h}$ be the canonical group unitaries, $g\in G_1,h\in G_2$.
Since $gh=hg$, there are scalars $\chi(g,h)=\mu(h,g)\overline{\mu(g,h)}\in\T$ such that \(b_h a_g=\chi(g,h)a_g b_h\). Now fix $g,k\in G_1$ and $h\in G_2$. Then using the prior relation repeatedly we see that \begin{equation}\begin{split}&\chi(gk,h) a_{gk}b_h = b_h a_{gk} = \overline{\mu(g,k)} b_h (a_g a_k)=\overline{\mu(g,k)} (b_h a_g) a_k= \overline{\mu(g,k)} \chi(g,h)a_g (b_h a_k)\\& = \overline{\mu(g,k)} \chi(g,h)\chi(k,h)a_g (a_k b_h)= \overline{\mu(g,k)} \chi(g,h)\chi(k,h)(a_g a_k) b_h=\chi(g,h)\chi(k,h)a_{gk} b_h.
\end{split}\end{equation} Thus $\chi$ is multiplicative in the first variable. Similarly, it is multiplicative in the second variable. Thus $\chi$ is trivial on commutators in either variable. In conclusion, we get  $[\L_\mu(G'_i), \L_\mu(G_{3-i})]=0,\text{ for all }i=1,2$. \end{proof}

\section{Popa's intertwining techniques}

In \cite{Po03} introduced the following powerful criterion for the existence of intertwining between von Neumann algebras.

\begin{thm}\emph{\cite{Po03}} \label{corner} Let $(\mathcal{M},{\rm \tau})$ be a  tracial von Neumann algebra and let $ \mathcal{P},  \mathcal{Q}\subseteq  \mathcal{M}$ be (not necessarily unital) von Neumann subalgebras. 
	Then the following are equivalent:
	\begin{enumerate}
		\item There exist projections $ p\in    \mathcal{P}, q\in    \mathcal{Q}$, a $\ast$-homomorphism $\Theta:p  \mathcal{P} p\rightarrow q \mathcal{Q} q$  and a partial isometry $0\neq v\in  \mathcal{M} $ such that $v^*v\leq p$, $vv^*\leq q$ and $\Theta(x)v=vx$, for all $x\in p  \mathcal{P} p$.
		\item For any group $ \mathcal G \subset \mathscr U( \mathcal{P})$ such that $ \mathcal G''=  \mathcal{P}$ there is no net $(u_n)_n\subset \mathcal G$ satisfying $\|\mathbb{E}_{  \mathcal{Q}}(xu_ny)\|_2\rightarrow 0$, for all $x,y\in   \mathcal{M}$.
		\item There exist finitely many $x_i, y_i \in  \mathcal{M}$ and $c>0$ such that  $\sum_i \| \mathbb{E}_{\mathcal{Q}}(x_i u y_i) \|^2_2 \geq c$, for all $u\in \mathscr U (\mathcal{P})$.
	\end{enumerate}
\end{thm} 
\vskip 0.02in
\noindent If one of the equivalent conditions from Theorem \ref{corner} holds, one says \emph{a corner of $ \mathcal{P}$ embeds into $ \mathcal{Q}$ inside $ \mathcal{M}$}, and writes $ \mathcal{P}\prec_{ \mathcal{M}} \mathcal{Q}$. If we moreover have that $ \mathcal{P} p'\prec_{ \mathcal{M}} \mathcal{Q}$, for any projection  $0\neq p'\in  \mathcal{P}'\cap 1_{ \mathcal{P}}  \mathcal{M} 1_{ \mathcal{P}}$, then one writes $ \mathcal{P}\prec_{ \mathcal{M}}^{\rm s} \mathcal{Q}$.
\vskip 0.05in

\noindent We continue this section with a few elementary intertwining results that that will be used in an essential way in deriving our main results. First we recall  the following twisted version of \cite[Lemma 2.2]{CI18}.

\begin{lem}\label{groupsint} Let $H,K\leqslant G$ be groups and let $\mu\in Z^2(G,\mathbb T)$. Denote by $\M=\L_\mu(G)$ the corresponding twisted group von Neumann algebra. Then $\L_\mu(H)\prec_\M \L_\mu(K)$ if and only if one can find $g\in G$ such that $[H: H\cap gKg^{-1}]<\infty$. 
    
\end{lem}
\noindent Next we prove a basic transfer of intertwining from the case twisted group von Neumann algebras to the non-twisted case.

\begin{lem}\label{lem:transfer}
Let $K<H$, let $\nu\in Z^2(H,\T)$, and put
$V=\operatorname{vC}_H(K)$,
$\mathcal D_\nu=\L_\nu(K)'\cap \L_\nu(H)$, and
$\mathcal D_0=\L(K)'\cap \L(H)$.
Then $\mathcal D_\nu\subset \L_\nu(V)$ and $\mathcal D_0\subset \L(V)$. Also, if 
$\L_\nu(V)\prec_{\L_\nu(V)}\mathcal D_\nu$ then
$\L(V)\prec_{\L(V)}\mathcal D_0$.
\end{lem}

\begin{proof}
Let $(v_h)_{h\in H}\subset \L_\nu(H)$ and $(u_h)_{h\in H}\subset \L(H)$ be the canonical unitaries. The action
$k\mapsto{\rm ad}(v_k)$ on $L^2(\L_\nu(H))$ preserves the
subspaces spanned by the individual $K$-conjugacy orbits. On each
orbit it permutes the canonical basis up to scalars of modulus one.
An invariant vector therefore has coefficients of constant modulus,
so it vanishes on every infinite orbit; thus $\D_\nu\subset \L_\nu(V)$. Similarly we have $\D_0\subset \L(V)$.

\noindent Next we prove the following elementary inequality 

\begin{claim} For every $h\in H$ we have that 

\begin{equation}\label{eq:orbit-domination}
 \|\mathbb E_{\mathcal D_\nu}(v_h)\|_2^2
 \leq \|\mathbb E_{\mathcal D_0}(u_h)\|_2^2
 =\begin{cases}
   |\mathcal O_K(h)|^{-1},& |\mathcal O_K(h)|<\infty,\\
   0,& |\mathcal O_K(h)|=\infty.
  \end{cases}
\end{equation}
    
\end{claim}

\noindent\emph{Proof of Claim \ref{eq:orbit-domination}.} Fix  $h\in H$. If $\mathcal O_K(h)$ is infinite then $\mathbb E_{\D_0}(u_h)=0$. Now assume that $\mathcal O_K(h)$ is finite.  Notice that $\mathbb E_{\D_0}(u_h )= \frac{1}{|\mathcal O_K(h)|}\sum_{g\in \mathcal O_K(h)} u_g$ and hence \begin{equation}\label{eq: cond exp untiwisted}
    \|\mathbb E_{\D_0}(u_h)\|_2^2= |\mathcal O_K(h)|^{-1}.
\end{equation}

\noindent Fix $h\in H$ and denote by $x=\mathbb E_{\D_\nu}(v_h)$ Then we have that $\|x\|^2_2= \tau(\mathbb E_{\D_\nu} (v^*_h) x)=\tau(v_h^* x)$. Also for every $k\in K$ we have $v_k v_h v_k^{-1}=\lambda(k,h)v_{khk^{-1}}$, for a scalar satisfying $|\lambda(k,h)|=1$. Since    $x\in \D_\nu$ we have $v_k^* xv_k=x$, for all $k\in K$. Thus $\|x\|^2_2=|\tau(v_h^*x)|= |\tau(v_h^* v_k^* xv_{k})|= |\tau(v_{k}v^*_h v^*_k x )| = |\lambda(k,h)||\tau (v_{khk^{-1}}^*x)|=|\tau (v_{khk^{-1}}^*x)| $. Hence $|\tau({v_g}^*x)|=\|x\|_2^2$ for all $g\in \mathcal O_K(h)$. This implies that \begin{equation}\label{eq:bessel ineq}
    \|x\|_2^2\geq \sum_{g\in \mathcal O_K(h)}|\tau({v_g}^*x)|^2\geq |\mathcal O_K(h)|\|x\|_2^4
\end{equation}

\noindent This implies that for every $h\in H$ with $\mathcal O_K(h)$ is infinite, we have  $\mathbb E_{\D_\nu}(v_h)=0$. If $\mathcal O_K(h)$ is finite then inequality \eqref{eq:bessel ineq} implies that $|\mathcal O_K(h)|^{-1}\geq \|x\|_2^2=\|\mathbb E_{\D_\nu}(v_h)\|^2_2$. Combining this with \eqref{eq: cond exp untiwisted} we get the claim. \qed

\noindent Now assume $\mathcal L_\nu(V)\prec_{\L_\nu(V)}\mathcal D_\nu$.
By part 2) in Theorem \ref{corner} (applied to the generating subgroup
$\{\lambda v_g\,|\,\lambda\in\T,\ g\in V\}$ of
$\mathscr U(\L_\nu(V))$) one can find $a_i,b_i\in \L_\nu(V)$ and $\delta>0$ such that
$\sum_i\|\mathbb E_{\mathcal D_\nu}(a_iv_gb_i)\|_2^2\geq\delta$ for every $g\in V$.
Approximate the coefficients successively by finite Fourier sums.
The errors are uniform in $g$, since
$\|av_gb-a'v_gb'\|_2\leq
\|a-a'\|_2\|b\|+\|a'\|\|b-b'\|_2$.
Expanding these sums and applying the Cauchy--Schwarz inequality gives
finitely many $s_j,t_j\in V$ and $\delta'>0$ such that for all $g\in V$ we have $\delta'\leq
 \sum_j\|\mathbb E_{\mathcal D_\nu}(v_{s_jgt_j})\|_2^2
 \leq \sum_j\|\mathbb E_{\mathcal D_0}(u_{s_jgt_j})\|_2^2$. Using this in combination with inequality \eqref{eq:orbit-domination} we get 
$\delta'\leq
  \sum_j\|\mathbb E_{\mathcal D_0}(u_{s_jgt_j})\|_2^2= \sum_j\|\mathbb E_{\mathcal D_0}(u_{s_j}u_gu_{t_j})\|_2^2$ fro all $g\in V$. Using Theorem \ref{corner} again we get $\L(V)\prec_{\L(V)}\mathcal D_0$, as desired.
\end{proof}

\noindent We end this section by recalling the following result which was established in the proof of \cite[Theorem 6.2]{DHI16}. In turn this was largely inspired by \cite[Theorem 4.3, Claims 4.9-4.11]{CdSS15} which is the first result of its kind in the literature.   

\begin{lem}\label{lem:DHI}
Let $K<H$ and put $V={\rm vC}_H(K)$. Suppose that
$\L(V)\prec_{\L(V)}\L(K)'\cap \L(H)$.
Then there are finite-index subgroups $V_0<V$ and $K_0<K$ such that
$[V_0,K_0]$ is finite and central in $\langle V_0,K_0\rangle$.
\end{lem}
\begin{proof}
The argument goes back to the proof of \cite[Theorem 4.3, Claims 4.9–4.11]{CdSS15} and was developed in \cite[Theorem 6.2]{DHI16}. We include the proof in the form needed here. Since the intertwining already takes place inside $\L(V)$, we begin with the argument following \cite[Lemma 6.4]{DHI16}.

\noindent Thfrought this proof we let $\R:=\L(V)$ and $\B:=\L(K)'\cap \L(H)\subset \R$.
Choose nonzero projections $p\in \R$ and $q\in \B$, a unital,
$*$-homomorphism $\alpha:p\R p\to q\B q$, and a nonzero partial isometry
$w\in q\R p$ such that $wx=\alpha(x)w$ for all $x\in p\R p$.
Let $c=z_\R(p)$ be its central support. Since
$w^*w\in \mathscr Z(p\R p)$, there is a projection  $0\neq z\in \mathscr(\R)$
with $z\le c$ and $w^*w=pz$.

\noindent For every $\varepsilon>0$, we claim that there is a finite-index
subgroup $K_\varepsilon<K$ so that, if
$\D_\varepsilon:=\L(K_\varepsilon)'\cap \R$, then
\begin{equation}\label{eq:uniform}
 \sup_{x\in \R,\ \|x\|\le1}
 \|xz-\mathbb E_{\D_\varepsilon}(xz)\|_2\le\varepsilon.
\end{equation}
Pick $r_i\in \R$ partial isometries with $r_i^*r_i\le p$ and $\sum_i r_ir_i^*=c$.
Let $e_n=\sum_{i=1}^n r_ir_i^*$ and pick $n$ so that
$2\|c-e_n\|_2<\varepsilon/2$. Let $a_i=r_iw^*$ for $i\in \overline{1, n}$.
For every contraction $x\in \R$, the intertwining relation gives
$e_nxe_nz=\sum_{i,j=1}^n a_i\alpha(r_i^*xr_j)a_j^*$.
The middle coefficients are contractions in $\B$, and hence commute
with $\L(K)$.

\noindent Approximate the finitely many $a_i$ in $\|\cdot\|_2$ by Fourier sums
supported on a common finite set $F\subset V$, with errors smaller
than $\varepsilon/4n^2$. By the definition of $V$, the subgroup
$K_\varepsilon=\bigcap_{s\in F}C_K(s)$ has finite index in $K$.
These Fourier sums belong to $D_\varepsilon$, so the contractions
$b_i=\mathbb E_{\D_\varepsilon}(a_i)$ satisfy
$\|a_i-b_i\|_2<\varepsilon/4n^2$. Consequently, for every $x\in (\R)_1$, we have
\[
\begin{aligned}
 y_x&=\sum_{i,j=1}^n
       b_i\alpha(r_i^*xr_j)b_j^*\in \D_\varepsilon \text{ and}\\
 \|xz-y_x\|_2
 &\le 2\|c-e_n\|_2
      +2n\sum_{i=1}^n\|a_i-b_i\|_2
 <\varepsilon.
\end{aligned}
\]
Since conditional expectation is the orthogonal projection in
$L^2(\R)$, this proves \eqref{eq:uniform}.

\noindent Consider the subgroup $S=\{h\in H\,|\,u_hz=z\}<H$.
The identity
$\|u_hz-z\|_2^2=2\tau(z)-2\operatorname{Re}\tau(u_hz)$,
together with the fact that the Fourier coefficients of $z$ vanish
at infinity, shows that $S$ is finite and that there is $\eta>0$
such that $\|u_hz-z\|_2<\eta$ implies $h\in S$.
Moreover, $S\subset V$, since $z$ is nonzero and supported on $V$,
and $V$ normalizes $S$, since $z\in \mathscr Z(\R)$.

\noindent Apply \eqref{eq:uniform} for $\varepsilon<\eta/4$. Thus, for $g\in V$ and $k\in K_\varepsilon$, we have
\[
\begin{aligned}
 \|u_{g^{-1}kgk^{-1}}z-z\|_2
 &\le \|u_ku_gzu_k^*-u_gz\|_2
      +\|u_kzu_k^*-z\|_2\le 4\varepsilon<\eta.
\end{aligned}
\]
Thus all commutators of $V$ and $K_\varepsilon$ belong to $S$.
Set $V_0=C_V(S)$ and $K_0=K_\varepsilon\cap C_K(S)$.
The first subgroup has finite index because $V$ normalizes the
finite group $S$; the second does because $S$ is a finite subset
of ${\rm vC}_H(K)$. Finally, $[V_0,K_0]\subset S$, and both $V_0$ and
$K_0$ centralize $S$. Hence $[V_0,K_0]$ is finite and central in
$\langle V_0,K_0\rangle$.\end{proof}

\section{Relative solidity results in von Neumann algebras}\label{section:rel solidity}
We begin with a consequence of \cite[Theorem~6.1]{CSU11}.
For completeness, we explain the reductions needed to treat
scalar twists and matrix corners.

\begin{lem}\label{lem:compact-normalizers}
Let $\Gamma$ be a countable bi-exact group and let
$\P=\L_\mu(\Gamma)$ be a $\mathrm{II}_1$ factor, where
$\mu\in Z^2(\Gamma,\mathbb T)$. Let $e\in \mathbb M_m(
\P)$ be a nonzero
projection, let $\A\subset e\mathbb M_m(\P)e$ be a diffuse amenable von Neumann
algebra with $1_{\mathcal A}=e$, and let
$\mathcal G\subset\mathcal N_{e\mathbb M_m(\P)e}(\A)$ be a group.
If the conjugation action $\mathcal G\curvearrowright \A$ is compact, then
$(\A\cup\mathcal G)''$ is amenable.
\end{lem}

\begin{proof}
We use \cite[Proposition~2.3 and the proof of Theorem~6.1(3)]{CSU11},
with the family consisting of the trivial subgroup. For a free ergodic
pmp action $\Lambda \curvearrowright \B$, with $\Lambda$ bi-exact and $\mathcal B$ abelian, the normalizer argument in these results gives the
following alternative: if a group
$\mathcal H\subset\mathcal N_{\mathcal B\rtimes\Lambda}(\mathcal C)$
acts weakly compactly on a diffuse amenable algebra
$\mathcal C\subset\mathcal B\rtimes\Lambda$, then either
$\mathcal C\prec_{\mathcal B\rtimes\Lambda}\mathcal B$ or
$(\mathcal C\cup\mathcal H)''$ is amenable.
Although the theorem is stated for the full normalizer, its proof
uses only the weak compactness vectors for the normalizing unitaries
under consideration. Replacing the full normalizer by the group
generated by $\mathscr U(\mathcal C)$ and $\mathcal H$ therefore gives
this formulation. We verify the reductions needed for the scalar
twist and the matrix corner.

\noindent
We first realize $\P$ as a von Neumann subalgebra of an ordinary
group measure space algebra. We use the normalization
$\mu(1,g)=\mu(g,1)=1$ for all $g\in\Gamma$.

\noindent Let $\mathcal D=L^\infty(\mathbb T^\Gamma)$ with its product Haar trace, and denote its coordinate Haar
unitaries by $(z_t)_{t\in\Gamma}$, so that
$z_t((y_r)_{r\in\Gamma})=y_t$. For every $g\in\Gamma$, define a trace-preserving automorphism $\theta_g\in {\rm Aut}(\mathcal D)$ by letting $\theta_g(z_t)=\overline{\mu(g,t)}\,z_{gt}$ $t\in\Gamma$. One can see this is well-defined. Also, consider the
diagonal action $\mathbb T\curvearrowright^\delta \mathcal D$,
given by $\delta_\lambda(z_t)=\lambda z_t$ for all 
$\lambda\in\mathbb T$ and $ t\in\Gamma$. 

\noindent Notice that $\delta_\lambda\circ \theta_g=\theta_g\circ \delta_\lambda$ for all $\lambda \in \mathbb T\text{ and }g\in \Gamma$. Moreover, notice that,
the cocycle identity gives
\begin{align*}
\theta_g\theta_h(z_t)
=
\overline{\mu(h,t)\mu(g,ht)}\,z_{ght}=
\overline{\mu(g,h)\mu(gh,t)}\,z_{ght}=
\delta_{\overline{\mu(g,h)}}\theta_{gh}(z_t).
\end{align*}
Since the coordinate unitaries generate $\mathcal D$, it follows
that $\theta_g\theta_h
=
\delta_{\overline{\mu(g,h)}}\theta_{gh}$.

\noindent Now consider the von Neumann algebra  $\mathcal B=\mathcal D^\delta
=
\{a\in\mathcal D\mid
  \delta_\lambda(a)=a\text{ for every }\lambda\in\mathbb T\}$.
Equivalently,
$\mathcal B=L^\infty(X)$, where
$X=\mathbb T^\Gamma/\mathbb T$ is equipped with the quotient
Haar probability measure. Since the diagonal rotations act
trivially on $\mathcal B$, the restrictions $\alpha_g=\theta_g|_{\mathcal B}$ for all $ g\in\Gamma$, form a genuine trace-preserving action of $\Gamma \curvearrowright\mathcal B$.

\noindent For every $g\in\Gamma$, define $b_g=z_1z_g^*\in\mathscr U(\mathcal B)$. Using the normalization of $\mu$, we obtain $\alpha_g(b_h)
=
\theta_g(z_1z_h^*)
=
\mu(g,h)z_gz_{gh}^*$. Consequently, for every $g,h \in \Gamma$ we have 
\begin{equation}\label{eq:scalar-untwisting}
b_g\alpha_g(b_h)
=
\mu(g,h)z_1z_{gh}^*
=
\mu(g,h)b_{gh}.
\end{equation}

\noindent Now let
$\mathcal M=\mathcal B\rtimes_\alpha\Gamma$,
and denote its canonical crossed-product unitaries by
$(u_g)_{g\in\Gamma}$. Relation\eqref{eq:scalar-untwisting} yields
\[
(b_gu_g)(b_hu_h)
=
b_g\alpha_g(b_h)u_{gh}
=
\mu(g,h)b_{gh}u_{gh}.
\]
Also, $b_1u_1=1$, and the canonical trace satisfies $\widehat{\tau}(b_gu_g)=0$ for every $g\ne 1$.

\noindent These imply that the map $\P\ni u_g^\mu\to b_gu_g\in \M $ preserves the multiplication and canonical trace of the twisted
group algebra. By the corresponding GNS identifications, it
extends to a normal trace-preserving embedding $\P=\L_\mu(\Gamma)\hookrightarrow \mathcal M$. We henceforth identify $\P$ with its image under this embedding.

\noindent We next argue that the action $\Gamma\curvearrowright X$ is free
and ergodic. First, we note the monomials
\[
z^{\mathbf k}
=
\prod_{t\in\Gamma}z_t^{k_t},
\qquad
\mathbf k=(k_t)_{t\in\Gamma}\in\mathbb Z^{(\Gamma)},
\quad
\sum_{t\in\Gamma}k_t=0,
\]
form an orthonormal basis of $L^2(\mathcal B)$. The nonconstant
monomials correspond to $\mathbf k\ne0$. For every $g\in\Gamma$,
the element $\alpha_g(z^{\mathbf k})$ is a scalar of modulus one
times the monomial obtained by translating the indices by $g$.
Hence, for nonzero $\mathbf k,\mathbf l$, we have $\bigl\langle
\alpha_g(z^{\mathbf k}),z^{\mathbf l}
\bigr\rangle=0,$ whenever
$g\,\operatorname{supp}(\mathbf k)$ and
$\operatorname{supp}(\mathbf l)$ are disjoint. Since these supports
are finite, this holds for all but finitely many $g\in\Gamma$.
By density, the action is mixing. Since $\Gamma$ is infinite,
it is therefore ergodic.

\noindent To see that the action is essentially free, fix $g\ne1$.
The preceding formulas give $\alpha_g(b_g)b_g^*
=
\mu(g,g)\,z_g^2z_{g^2}^*z_1^*$.

\noindent The expression on the right is a scalar multiple of a nontrivial
character of $\mathbb T^\Gamma/\mathbb T$, and hence has Haar
distribution on $\mathbb T$. In particular, its level set at $1$
has measure zero. On the other hand, every fixed point of $g$
belongs to this level set, because
$\alpha_g(b_g)(x)=b_g(x)$ at such a point. Thus $g$ has a null
fixed-point set. Since $\Gamma$ is countable, the action is
essentially free.

\noindent In conclusion, we have embedded $\P$ into the ordinary crossed product
$\mathcal M=\mathcal B\rtimes_\alpha\Gamma$, where $\Gamma \curvearrowright^\alpha X$ is a free ergodic pmp action.

\noindent Let $\mathcal R=\mathbb M_m(\mathcal M)$ and
$\mathcal Q=\mathbb M_m(\mathcal B)$, equipped with the normalized
matrix traces. We claim that every diffuse unital von Neumann
subalgebra $\mathcal C\subset\mathbb M_m(\P)$ satisfies
\begin{equation}\label{eq:compact-normalizers-nonintertwining}
\mathcal C\nprec_{\mathcal R}\mathcal Q.
\end{equation}
Indeed, let $v\in\mathcal C$ be  Haar unitary and denote by $c_j=v^j$; hence
$c_j\to0$ weakly. Under the above embedding above,
write $c_j
=
\sum_{r\in\Gamma}a_{j,r}\otimes u_r^\mu
=
\sum_{r\in\Gamma}a_{j,r}\otimes b_ru_r$ where 
$a_{j,r}\in\mathbb M_m(\mathbb C)$. For every fixed $r\in\Gamma$, weak convergence gives
$\|a_{j,r}\|_{2,\operatorname{tr}_m}\to0$.
Now take
$x=X_0\otimes a u_s$ and $y=Y_0\otimes d u_t$,
where $X_0,Y_0\in\mathbb M_m(\mathbb C)$ and $a,d\in\mathcal B$.
Only the coefficient indexed by $r=s^{-1}t^{-1}$ contributes
to the conditional expectation, and hence
$\mathbb E_{\mathcal Q}(xc_jy)
= X_0a_{j,r}Y_0
\otimes a\,\alpha_s(b_r)\,\alpha_{sr}(d)$. Since $\alpha_s(b_r)$ is unitary, it follows that
\begin{equation}\label{eq:away from fin dim}
\|\mathbb E_{\mathcal Q}(xc_jy)\|_2
\leq
\|X_0\|\,\|Y_0\|\,\|a\|\,\|d\|\,
\|a_{j,r}\|_{2,\operatorname{tr}_m}
\to 0.
\end{equation}
Linearity, $\|\cdot\|_2$-approximation, and $\|c_j\|=1$ further show that \eqref{eq:away from fin dim} holds for all $x,y\in\mathcal R$.
Thus Theorem~\ref{corner} yields
\eqref{eq:compact-normalizers-nonintertwining}.

\noindent
To apply the normalizer alternative, we realize $\mathcal R$
as a group measure space algebra with an abelian base.
Let $C_m$ be the cyclic group of order $m$, acting on itself
by translations and note that  $\ell^\infty(C_m)\rtimes C_m
\cong\mathbb M_m(\mathbb C)$, the algebra $\ell^\infty(C_m)$ corresponds to the diagonal
algebra $\mathcal D_m$. Hence $\mathcal R
\cong
\bigl(\ell^\infty(C_m)\bar\otimes\mathcal B\bigr)
\rtimes(C_m\times\Gamma)$. This product action is free and ergodic, and $C_m\times\Gamma$
is bi-exact. Its abelian base identifies with $\mathcal B_m=\mathcal D_m\bar\otimes\mathcal B
\subset\mathcal Q$.

\noindent Since
$\mathbb E_{\mathcal B_m}
=\mathbb E_{\mathcal B_m}\circ\mathbb E_{\mathcal Q}$,
the same unitaries used above show that $\mathcal C\nprec_{\mathcal R}\mathcal B_m$ for every diffuse unital
$\mathcal C\subset\mathbb M_m(\P)$.

\noindent
Finally, suppose first that $e\ne1$. Since $\mathbb M_m(\P)$
is a $\mathrm{II}_1$ factor, choose a diffuse abelian von Neumann
algebra
$\mathcal A_1\subset(1-e)\mathbb M_m(\P)(1-e)$
with unit $1-e$, and let $\widetilde{\mathcal A}=\mathcal A\oplus\mathcal A_1$ and $
\widetilde{\mathcal G}
=
\{g+(1-e)\mid g\in\mathcal G\}$.
If $e=1$, simply put
$\widetilde{\mathcal A}=\mathcal A$ and
$\widetilde{\mathcal G}=\mathcal G$.
In either case, $\widetilde{\mathcal A}$ is a diffuse amenable
unital subalgebra of $\mathbb M_m(\P)$, and
$\widetilde{\mathcal G}$ normalizes it and acts compactly.
Indeed, when $e\ne1$, the action on the complementary summand
$\mathcal A_1$ is trivial. By \cite[Proposition~3.2]{OP07},
this action is weakly compact.
Since
$\widetilde{\mathcal A}\nprec_{\mathcal R}\mathcal B_m$,
the normalizer alternative recalled at the beginning of the
proof shows that
$\widetilde{\mathcal N}
=
(\widetilde{\mathcal A}\cup\widetilde{\mathcal G})''$
is amenable. The projection $e$ is central in
$\widetilde{\mathcal N}$, and $e\widetilde{\mathcal N}e
= (\mathcal A\cup\mathcal G)''$.
Therefore $(\mathcal A\cup\mathcal G)''$ is amenable.
\end{proof}

\noindent For further use we also recall the following  spectral gap property in the same spirit of \cite[Theorem 2.1]{CF26}.

\begin{thm}\label{controlcentseq}
Let $G$ be a countable icc non-inner amenable group, and let
$G\ca^{\sigma,\alpha}(\P,\tau)$ be a trace-preserving cocycle
action on a tracial von Neumann algebra. Let
$\M=\P\rtimes_{\sigma,\alpha}G$ be the corresponding cocycle
crossed product equipped with its canonical trace.
Then $\M'\cap\M^\omega\subseteq\P^\omega$.
\end{thm}

\begin{proof}
We first establish the corresponding spectral-gap estimate.
Let $\rho$ be the conjugation representation of $G$ on
$\ell^2(G\setminus\{e\})$, given by $(\rho_s f)(h)=f(s^{-1}hs)$. Since $G$ is icc and non-inner amenable, there exist a finite
subset $K\subset G$ and a constant $\kappa>0$ such that for every $f\in\ell^2(G\setminus\{e\}$ we have 
\begin{equation}\label{controlcentseq:groupgap}
\kappa\|f\|_2^2
\leq
\sum_{s\in K}\|\rho_s f-f\|_2^2.
\end{equation}
We will use this to prove a spectral gap property for our cross-product case. Let $(u_g)_{g\in G}$ be the canonical cross-product unitaries, i.e.\ for all $a\in\P,\ s,g\in G$ we have $u_s a u_s^*=\sigma_s(a)$ and $u_su_g=\alpha(s,g)u_{sg}$.

\noindent Fix $\eta\in L^2(\M)\ominus L^2(\P)$ and consider its Fourier decomposition 
$\eta=\sum_{g\ne e}a_gu_g$, where $a_g\in L^2(\P)$.
Let $f(g)=\|a_g\|_2$ for $g\ne e$. By orthogonality we get $f\in\ell^2(G\setminus\{e\})$ and 

\[
\|f\|_2^2=\sum_{g\ne e}\|a_g\|_2^2=\|\eta\|_2^2.
\]

\noindent Fix $s\in G$. The crossed-product relations yields $u_su_gu_s^*=\alpha(s,g)\alpha(sgs^{-1},s)^*u_{sgs^{-1}}$. Consequently, if we denote by $b_h^{(s)}
=
\sigma_s(a_{s^{-1}hs})
\alpha(s,s^{-1}hs)\alpha(h,s)^*$ then we have $u_s\eta u_s^*
=
\sum_{h\ne e}b_h^{(s)}u_h$. Here $\sigma_s$ denotes also its isometric extension to
$L^2(\P)$. Since $\sigma_s$ preserves the trace and both
cocycle factors belong to $\mathscr U(\P)$, we have $
\|b_h^{(s)}\|_2=\|a_{s^{-1}hs}\|_2$.

\noindent Using the reverse triangle inequality in $L^2(\P)$ and then
orthogonality of the Fourier summands, we obtain
\begin{align*}
\|\rho_s f-f\|_2^2
&=
\sum_{h\ne e}
\bigl|\|a_{s^{-1}hs}\|_2-\|a_h\|_2\bigr|^2=
\sum_{h\ne e}
\bigl|\|b_h^{(s)}\|_2-\|a_h\|_2\bigr|^2\leq
\sum_{h\ne e}\|b_h^{(s)}-a_h\|_2^2\\
&=
\left\|
\sum_{h\ne e}(b_h^{(s)}-a_h)u_h
\right\|_2^2=
\|u_s\eta u_s^*-\eta\|_2^2.
\end{align*}
Combining this with \eqref{controlcentseq:groupgap} yields
\begin{equation}\label{controlcenseq:crossedgap1}
 \kappa\|\eta\|_2^2
\leq
\sum_{s\in K}\|u_s\eta u_s^*-\eta\|_2^2.   
\end{equation}

\noindent Now let $\xi\in L^2(\M)$ and let
$\eta=\xi-\mathbb E_\P(\xi)$. Then one can see that $u_s\eta u_s^*-\eta
=
(1-\mathbb E_\P)(u_s\xi u_s^*-\xi)$ and since $1-\mathbb E_\P$ is an orthogonal projection on $L^2(\M)$,
we have
\begin{equation*}
\|u_s\eta u_s^*-\eta\|_2
\leq
\|u_s\xi u_s^*-\xi\|_2
=
\|u_s\xi-\xi u_s\|_2.
\end{equation*}
Thus combining this with \eqref{controlcenseq:crossedgap1} we get that, for every $\xi\in L^2(\M)$,
\begin{equation}\label{controlcentseq:crossedgap}
\kappa\|\xi-\mathbb E_\P(\xi)\|_2^2
\leq
\sum_{s\in K}\|u_s\xi-\xi u_s\|_2^2.
\end{equation}

\noindent Finally, let $x=(x_n)_n\in\M'\cap\M^\omega$. 
Applying \eqref{controlcentseq:crossedgap} to $x_n$ yields $\lim_{n\to \omega}\kappa\|x_n-\mathbb E_\P(x_n)\|_2^2
\leq\lim_{n\to\omega}
\sum_{s\in K}\|u_sx_n-x_nu_s\|_2^2=0$. Thsi implies that $x\in\P^\omega$, as desired.
\end{proof}

\begin{lem}\label{intersection}
Let $(\M,\tau)$ be a tracial von Neumann algebra and let
$\P,\Q\subseteq\M$ be von Neumann subalgebras such that their
trace-preserving conditional expectations satisfy
$\mathbb E_\P\circ\mathbb E_\Q=\mathbb E_{\P\cap\Q}$.
Then $\P^\omega\cap\Q^\omega=(\P\cap\Q)^\omega$.
\end{lem}

\begin{proof}
Let $x=(x_n)_n\in\P^\omega\cap\Q^\omega$ be represented by a
uniformly bounded sequence in $\M$. Then
$\lim_\omega \|x_n-\mathbb E_\P(x_n)\|_2=0$ and
$\lim_\omega\|x_n-\mathbb E_\Q(x_n)\|_2=0$.
Using $\mathbb E_\P\circ\mathbb E_\Q=\mathbb E_{\P\cap\Q}$ and contractivity of $\mathbb E_\P$,
we obtain
\begin{equation*}
\begin{aligned}
 \|x_n-\mathbb E_{\P\cap\Q}(x_n)\|_2
 &\le\|x_n-\mathbb E_\P(x_n)\|_2
      +\|\mathbb E_\P(x_n-\mathbb E_\Q(x_n))\|_2\le\|x_n-\mathbb E_\P(x_n)\|_2
      +\|x_n-\mathbb E_\Q(x_n)\|_2\to0.
\end{aligned}
\end{equation*}
As $(\mathbb E_{\P\cap\Q}(x_n))_n$ is uniformly bounded,
then $x\in(\P\cap\Q)^\omega$. The reverse inclusion is immediate.
\end{proof}

\begin{lem}\label{lem:corner}
Let $\M=\P_1\bar\otimes\P_2$ be a tensor product of
$\mathrm{II}_1$ factors. Let $\mathcal N\subset\M$ be a von Neumann
algebra such that there exist nonzero projections $p\in\P_1$ and
$q\in\mathcal N$, a unital normal injective $*$-homomorphism
$\theta:p\P_1p\to q\mathcal Nq$, and a nonzero partial isometry
$v\in q\M p$ such that $q\mathcal Nq$ is a factor and
\begin{equation}\label{eq:reconstruction-FI}
 \theta(x)v=vx\quad\text{for all }x\in p\P_1p,
 \qquad [q\mathcal Nq:\theta(p\P_1p)]<\infty.
\end{equation}
Let $\mathcal D=\mathcal N'\cap\M$ and
$\mathcal A=\mathcal N\vee\mathcal D$. Then there is a nonzero
projection $f\in\mathcal D$ such that
$f\mathcal Af\subset f\M f$ is a finite-index inclusion of factors.
Moreover, $f\mathcal Df$ is a factor, and there exist nonzero
projections $e\in\mathcal N$, $a\in\P_1$, $b\in\P_2$, and a partial
isometry $w\in\M$ with $w^*w=ef$ and $ww^*=a\otimes b$, such that
$d\mapsto wdw^*$ is a normal $*$-isomorphism from
$f\mathcal Df$ onto $a\otimes b\P_2b$. In particular,
$f\mathcal Df\cong b\P_2b$ and $\P_2\prec_\M\mathcal D$.
\end{lem}

\begin{proof}
We follow the argument from \cite[Claim 4.5]{CdSS15}, keeping track
of the support projections. For the reader's convenience, we
include the details.

\noindent Let $\mathcal R=\theta(p\P_1p)$, and let $r$ be the support
of $\mathbb E_{\mathcal N}(vv^*)$. Then
$r\in\mathcal R'\cap q\mathcal Nq$, and faithfulness of
$\mathbb E_{\mathcal N}$ gives $rv=v$. The inclusion
$\mathcal Rr\subset r\mathcal Nr$ still has finite index, by the local
index formula for a projection in the relative commutant.
Replacing $q$ and $\theta$ by $r$ and $x\mapsto\theta(x)r$, we may
therefore assume that the support of
$\mathbb E_{\mathcal N}(vv^*)$ equals $q$.

\noindent Jones' downward basic construction for
$\mathcal R\subset q\mathcal Nq$ gives a subfactor
$\mathcal R_-\subset\mathcal R$ and a nonzero projection
$e\in q\mathcal Nq$ such that
$q\mathcal Nq=\langle\mathcal R,e\rangle$,
$e\mathcal Ne=\mathcal R_-e$, and
$[\mathcal R:\mathcal R_-]<\infty$.
Thus $\mathcal T=\theta^{-1}(\mathcal R_-)$ has finite index in
$p\P_1p$, and $\psi:e\mathcal Ne\to\mathcal T$, given by
$\psi(ye)=\theta^{-1}(y)$ for $y\in\mathcal R_-$, is an isomorphism.
Also, $\|v^*e\|_2^2=\tau(e\mathbb E_{\mathcal N}(vv^*))>0$.
The polar part $w$ of $v^*e$ is therefore nonzero and satisfies
$wx=\psi(x)w$ for all $x\in e\mathcal Ne$.

\noindent Let $\mathcal C=(e\mathcal Ne)'\cap e\mathcal Me$ and
$\mathcal C_0=\mathcal T'\cap p\P_1p$.
Then $w^*w\in\mathcal C$ and
$ww^*\in\mathcal C_0\bar\otimes\P_2$, while $\mathcal C_0$ is
finite dimensional. Cutting $ww^*$ inside one factor summand of
$\mathcal C_0\bar\otimes\P_2$ and conjugating by a unitary in this
relative commutant, we may assume that $ww^*=a\otimes b$, where
$a\in\mathcal C_0$ is minimal and $b\in\P_2$ is nonzero.
Indeed, the cut can be chosen small enough to be equivalent to a
projection under $a\otimes1$, which has the form $a\otimes b$.
These operations preserve the intertwining relation.
Writing $s=w^*w$, we obtain
\[
\begin{aligned}
 w(e\mathcal Ne)sw^*&=\mathcal Ta\otimes b \text{ and}\\
 w(s\mathcal Cs)w^*&=a\otimes b\P_2b.
\end{aligned}
\]
For the second equality, we used
$(\mathcal Ta)'\cap a\P_1a=a\mathcal C_0a=\mathbb C a$.
Since $\mathcal Ta\subset a\P_1a$ has finite index, it follows that
$(e\mathcal Ne)s\vee s\mathcal Cs\subset s\M s$ has finite index.

\noindent Let $z$ be the central support of $q$ in $\mathcal N$.
Since $q\mathcal Nq$ is a factor, so is $\mathcal Nz$, and $e$ has
central support $z$ in $\mathcal N$. Compression gives an
isomorphism $\Phi:\mathcal Dz\to\mathcal C$, $\Phi(d)=ed$.
Explicitly, choose partial isometries
$n_1,\ldots,n_k\in\mathcal Nz$ with $n_i^*n_i\le e$, pairwise
orthogonal range projections, and $\sum_i n_in_i^*=z$.
Then $\Phi^{-1}(y)=\sum_i n_iyn_i^*$ for $y\in\mathcal C$;
the identities follow from the fact that $y$ commutes with
$e\mathcal Ne$. There is therefore a unique nonzero projection
$f\in\mathcal Dz$ with $s=ef$, and $\Phi$ maps $f\mathcal Df$
onto $s\mathcal Cs$. The second displayed equality shows that
$f\mathcal Df$ is a factor and that $d\mapsto wdw^*$ gives the
asserted isomorphism onto $a\otimes b\P_2b$.

\noindent The algebra $\mathcal Nf$ is a factor, since it is a nonzero
normal image of $\mathcal Nz$. Hence the commuting factors
$\mathcal Nf$ and $f\mathcal Df$ generate the factor $f\mathcal Af$.
Moreover, $s=ef$ is a nonzero projection in $f\mathcal Af$ and
$s(f\mathcal Af)s=(e\mathcal Ne)s\vee s\mathcal Cs$.
The preceding finite-index inclusion is thus the compression of
$f\mathcal Af\subset f\M f$ by $s$. Since the index of an inclusion
of factors is unchanged by simultaneous compression by a nonzero
projection in the smaller factor, $[f\M f:f\mathcal Af]<\infty$.
Finally, if $\rho:b\P_2b\to f\mathcal Df$ is determined by
$w\rho(x)w^*=a\otimes x$, then
$\rho(x)w^*=w^*(1\otimes x)$ for every $x\in b\P_2b$.
Thus $w^*$ also gives $\P_2\prec_\M\mathcal D$.
\end{proof}

\section{Tensor decompositions of twisted factors of product groups}\label{sec:classification tensors}

This section is devoted to proving Theorem \ref{introthm:tensor-decomposition}.

\begin{thm}\label{thm:classification tensors of twist}Let $G_1, G_2, \ldots, G_n$ be icc, non-amenable, bi-exact groups and let $G=G_1\times G_2\times \cdots \times G_n$. Suppose that $\mu: G \times G\ra \T$ is a 2-cocycle and $\M= \L_{\mu}(G)$ is the corresponding twisted group factor. Assume that there exist II$_1$ factors $\P_1, \P_2$ such that $\M =  \P_1\bar\otimes \P_2$. 

\noindent Then one can find a nontrivial partition $J_1 \sqcup J_2 =\{1,\ldots, n\}$ such that $\mu$ is cohomologous to $\mu_1 \times \mu_2$, for 2-cocycles $\mu_i : G_{J_i}\times G_{J_i}\ra \T$ for $i=1,2$. Moreover, one can find $t>0$, a unitary $u\in \M$ and a permutation $\sigma$ of $\overline{1,2}$ such that $$u\P^t_{\sigma(1)} u^*= \L_{\mu_1}(G_{J_1})\text{ and }u\P^{1/t}_{\sigma(2)} u^*= \L_{\mu_2}(G_{J_2}).$$
\end{thm}

\begin{proof}
First, we argue that both $\P_1, \P_2$ are non-amenable. Assume by contradiction that $\P_1$ is amenable. Fix $i\in \overline{1,n}$. Since $G_i$ is icc, bi-exact and non-amenable, then $G_1$ is also non-inner amenable. Therefore by Theorem \ref{controlcentseq} all central sequences must satisfy $\M'\cap \M^\omega\subseteq \L_\mu(G_{\hat i})^\omega $.  Altogether, these relations for all $i$ and Lemma \ref{intersection} imply that $\M'\cap \M^\omega\subseteq \bigcap_{i=1}^n\L_\mu(G_{\hat i})^\omega= \mathbb C 1$. However, since $\P_1$ is hyperfinite then $\P_1\cap \P_1^\omega $ diffuse \cite{MD69b} and since  $\P_1'\cap \P_1^\omega \subseteq  \M'\cap \M^\omega$, the previous relation leads to a contradiction.

\noindent For the rest of the proof, we assume that $\P_1$ and $\P_2$ are non-amenable $\twoone$ factors. Also, we denote by $G= G_1\times G_2 \times \cdots \times G_n$. Since $\L_{\mu}(G)$ is bi-exact relative to $\{\L_{\mu}(G_{\hat i})\,|\,i\in \overline{1,n} \}$, by \cite{BO08} repeatedly we can find a proper maximal subset $\emptyset \neq F\subsetneq \overline{1,n}$ such that $$\P_1\prec_{\M} \L_{\mu} (G_{\hat i}) \text{ for all } i\in F.$$  Moreover, since $\mathscr N_\M(\P_i)'\cap \M=\mathbb C 1$ for $i=1,2$, using \cite[Lemma 2.4]{DHI16} we further have that $\P_1\preceq^{\rm s}_{\M} \L_{\mu} (G_{\hat i})\text{ for all } i\in F$. Furthermore, using \cite[Lemma 2.8(2)]{DHI16} we get that $\P_1 \prec_\M \L(G_{\hat F})$. Proceeding as before we further have  \begin{equation}\label{1}\P_1 \prec^{\rm s}_\M \L_\mu(G_{\hat F}).\end{equation}
A similar argument for $\mathcal P_2$ implies the existence of a maximal proper subset $\emptyset\neq K \subsetneq \overline{1,n}$ such that \begin{equation}\label{2'}
    \P_2 \prec^{\rm s}_\M \L_\mu(G_{\hat K}).\end{equation}  

\noindent In summary, letting $\hat F= J_1$ and $\hat K=J_2$ we have that \begin{equation}\P_i \prec^{\rm s}_\M \L_\mu(G_{J_i}) \text{ for all }i=\overline{1,2}\end{equation} 
Moreover, notice that the sets $J_i$ are minimal satisfying this intertwining. 

\noindent Next we argue that $J_1\cup J_2=\overline{1,n}$ form a nontrivial partition of $\overline{1,n}$. First, since $G_{J_1}$ and $G_{J_2}$ are normal subgroups of $G$, relations \eqref{1}-\eqref{2'} and \cite[Proposition 4.4]{CD-AD21} imply that $\L_\mu(G)=\M=\P_1 \bar\otimes \P_2 \prec \L_{\mu}(G_{J_1 \cup J_2})$. However, this further implies that the inclusion $G_{J_1 \cup J_2}\leqslant G$ has finite index. Since the factor groups $G_k$'s are infinite, this further entails that $J_1 \cup J_2 =\overline{1,n}$, as desired.


\noindent Using \cite[Proposition 2.4]{CKP14} (or \cite[Lemma 4.2]{CdSS17}), one can find non-zero projections $p\in 
\P_1$, $q\in \L_\mu(G_{J_1})$, a partial isometry $v\in \M$ and a $\ast$-isomorphism onto its image $$\theta:p\P_1p\ra \theta(p\P_1p)=Q\subset q\L_\mu(G_{J_1})q$$ such that \begin{enumerate}[label=(\alph*)]
    \item \label{3} $\theta(x)v=vx$ for every $x\in pP_1p$, and
    \item \label{2} the inclusion $\Q\vee (\Q'\cap q\L_\mu(G_1)q)\subseteq q \L_\mu(G_{J_1})q$ has finite index.
\end{enumerate}

\noindent Next we will prove that $\Q'\cap q \L_\mu(G_{J_1})q$ is completely atomic. 

\noindent First assume by contradiction it has a non-amenable direct summand, ie there is $0\neq z\in \Z (\Q'\cap q (\L_\mu(G_{J_1}))q))$ such that $z(\Q'\cap q (\L_\mu(G_{J_1}))q)z$ is nonamenable. Thus $\Q z$ and $(\Q'\cap q\L_\mu(G_{J_1})q)z$ are commuting non-amenable von Neumann subalgebras of $q \L_\mu(G_{J_1})q$. Since $G_{J_1}$ is bi-exact relative to $\{G_{J_1\setminus\{k\}}\,|\,k\in J_1\}$ by \cite{BO08} one can find a $k\in J_1$ such that $\Q \prec_{\L_\mu(G_{J_1})} \L_\mu(G_{J_1\setminus \{k\}})$. Using relation (a) above and the transitivity of the intertwining \cite{IPP05} we conclude that $\P_1\prec_\M \L_\mu (G_{J_1\setminus \{k\}})$ and hence $\P_1\prec^{\rm s}_\M \L_\mu (G_{J_1\setminus \{k\}})$. This, however, contradicts the minimality of $J_1$. Thus $\Q'\cap q \L_\mu(G_{J_1})p$ is amenable. 

\noindent Second assume by contradiction that $\Q'\cap q \L_\mu(G_{J_1})p$ is not purely atomic. Hence there exists a projection $0\neq z\in \Z (\Q'\cap q \L_{\mu}(G_{J_1})p)$ such that $(\Q'\cap q \L_\mu(G_{J_1})p)z$ is diffuse. From (b) it follows that $\Q z \vee (\Q'\cap q\L_\mu(G_1)q)z\subseteq z\L_\mu(G_{J_1})z$ has finite index as well. Since $\L_\mu(G_{J_1})$ is a factor we have that it follows that the center of $\Q z \vee (\Q'\cap q\L_\mu(G_1)q)z$ is finite dimensional. Thus, further cutting by nonzero central projection we can assume without any loss of generality that $\Q z \vee (\Q'\cap q\L_\mu(G_{J_1})q)z\subseteq z\L_\mu(G_{J_1})z$ is finite index inclusion of II$_1$ factors. Since $\Q z \vee (\Q'\cap q\L_\mu(G_1)q)z$ is a McDuff factor it follows by \cite{PP86} that $z\L_\mu(G_{J_1})z$ is McDuff as well. Thus $\L_\mu(G_{J_1})$ is also a McDuff factor. However now the same reasoning from the first paragraph of the proof leads to a contradiction.

\noindent In conclusion $Q'\cap qL_\mu(G_1)q$ is completely atomic. Then cutting the inclusion \ref{2} by a central projection $z\in \Z(Q'\cap q\L_\mu(G_{J_1})q)$, replacing $v$ by $zv$ and $\Q$ by $\Q z$, we may assume that \ref{3} holds and that \begin{equation}\label{findex2}\Q\subset q\L_\mu(G_{J_1})q\end{equation} has finite index.

\noindent Note that \eqref{findex2} together with (a) imply that $\L_\mu(G_{J_1})\preceq_\M \P_1$ and therefore, we have \begin{equation}\label{5'}
    \begin{split}
        \L_\mu(G_{J_1})\prec^{\rm s}_\M \P_1 \text{ and }
        \P_1\preceq^{\rm s}_\M \L_\mu(G_{J_1})
    \end{split}
\end{equation}

\noindent Proceeding as in the proof of \cite[Theorem 3.6, pages 11-12]{CU18} this further implies that there is a non-zero projection $z_0\in \Z(\L_\mu(G_{J_1})\vee \L_\mu(G_{J_1})' \cap \M)$ such that
\begin{equation}\label{findex1}z_0(\L_\mu(G_{J_1})\vee \L_\mu(G_{J_1})'\cap \M)z_0 \subset z_0\M z_0 \end{equation}
has finite index.

\noindent Next, by Proposition \ref{relcomprod} we have that \begin{enumerate}
    \item[(c)]\label{4'} $\L_\mu(G_{J_1})'\cap \M = \L_\mu(K_2)$, where $K_2=\{ h\in  G_{\hat{J_1}}\,|\,\mu(h,g)=\mu(g,h)\text{ for all }g\in G_{J_1}\}$. 

\end{enumerate}

\noindent Hence \eqref{findex1} and (c) further imply $z_0 \L_\mu(G_{J_1}\times K_2)z_0\subset z_o\L_\mu(G)z_0$ has finite index. Therefore $[G:G_{J_1}\times K_2]<\infty$ and furthermore $[G_{\hat{J_1}
}:K_2]<\infty$. 

\noindent A similar argument shows that the group $K_1=\{ h\in  G_{\hat{J_2}}\,|\,\mu(h,g)=\mu(g,h)\text{ for all }g\in G_{J_2}\}$ where $L_\mu (G_{J_2})'\cap\M = \L_\mu(K_1)$ also satisfies that $[G_{\hat{J_2}}: K_1]<\infty$.

\noindent Altogether these relations imply that \begin{equation}\label{5}
    \begin{split}
        \L_\mu(G_{J_2})\prec^{\rm s}_\M \P_2 \text{ and }
        \P_2\prec^{\rm s}_\M \L_\mu(G_{J_2})
    \end{split}
\end{equation}
\noindent By passing to intertwining of the relative commutants, first intertwining above implies that $\P_1 \preceq_\M \L_\mu(G_{J_2})'\cap \M=\L_\mu (K_1) \subseteq  \L_\mu (G_{\hat{J_2}})$. Combining with \eqref{5'} and \cite[Lemma 2.8(2)]{DHI16} we have $\P_1 \preceq_\M \L_\mu(G_{J_1\cap \hat{J_2}})$. Minimality of $J_1$ implies that $J_1=\hat{J_2}$ and hence $J_1 \sqcup J_2$ forms a partition of $\overline{1,n}$.

\noindent By passing to intertwining of the relative commutants, the second intertwining in \eqref{5} yields

\begin{equation}\L_\mu(K_1)=\L_\mu(G_{J_2})'\cap\M\preceq \P_2'\cap\M = \P_1\end{equation}
From definitions and Proposition \ref{relcomprod} we have that  $\L_\mu(K_1)'\cap \M=\L_\mu(G_{J_2})$ which is a $\twoone$ factor. 

\noindent Using \cite[Proposition 12]{OP03} one can find $u\in \U(\M)$ and $t>0$ such that \begin{equation*}
    u\L_\mu(K_1)u^* \subseteq \P_1^t
\end{equation*}

\noindent Passing to relative commutants we get
\begin{equation*}
    u(\L_\mu(K_1)'\cap\M)u^* \supseteq (\P_1^t)'\cap \M = (\P_1^t \otimes 1)' \cap (\P_1^t \bar\otimes \P_2^{1/t})=\P_2^{1/t}
\end{equation*}

\noindent Thus by a classical tensor-split result of Ge-Kadison \cite[Theorem A]{GK96} we have \begin{equation}\label{8}
    uL_\mu(G_{J_2})u^*=u(\L_\mu(K_1)'\cap\M)u^*=\P_2^{1/t}\bar\otimes \C
\end{equation} for some subalgebra $\C\subset u\L_\mu(G_{J_2})u^*$.

\noindent Next we argue that $\C\cong \mathbb M_k(\bC)$ for some positive integer $k$. 

\noindent First assume by contradiction $\C$ is non-amenbale. As $G_{J_2}$ is biexact relative to $\{ G_{J_2\setminus\{k\}}\,|\,k\in J_2\}$ the same arguments as above imply that $\P_2\preceq \L_{\mu}(G_{J_2\setminus\{k\}})$, for some $k\in J_2$. However, this contradicts the minimality of $J_2$. Thus $\mathcal C$ is an amenable factor. If we assume by contradiction $\C$ is a II$_1$ factor then \eqref{} further implies that $\L_\mu(G_{J_2})$ is McDuff, which arguing as in the first paragraph of the proof leads to a contradiction. Hence $\mathcal C$ is type I factor and hence there exists $k\in \mathbb N$ with $\mathcal C\cong \mathbb M_k(\mathbb C)$.  

\noindent Thus \eqref{8} implies that \begin{equation}\label{p}
\begin{split}
     u\L_\mu(G_{J_2})u^*=\P_2^{1/t}\bar\otimes \mathbb M_k(\bC)=\P_2^{k/t}\\
     u\L_\mu(K_1) u^*=(u\L_\mu(G_{J_2})u^*)'\cap \M=\P_1^{t/k}
\end{split}
\end{equation}

\noindent In particular, $\L_\mu(G_{J_2})$ and $\L_\mu(K_1)$ are in tensor position and commute with each other, and they generate $\P_1^{t/k}\bar\otimes \P_s^{k/t}=\M$. In particular thus implies that $K_1=G_{J_1}$. Hence $\mu(g,h)=\mu(h,g)$ for all $g\in G_{J_1}, h\in G_{J_2}$ and thus from Corollary \ref{0.1} it follows that  $\mu$ is cohomologous to $ \mu|_{G_{J_1}\times G_{J_1}}\times \mu|_{G_{J_2}\times G_{J_2}}$. The rest of the statement follows from this and relations \eqref{p}.
\end{proof}

\noindent We apply the preceding theorem to the cocycles from
Proposition~\ref{prop:free-group-cocycles}. The resulting examples
show that a prime factor can contain a finite-index tensor-product
subfactor.

\begin{cor}\label{relsoliditycontrol}
Let $n,m\geq2$ and let
$\kappa:\mathbb F_n\times\mathbb F_m\to\mathbb T$ be a nontrivial
bicharacter. Define
$\omega_\kappa((g,h),(g',h'))=\kappa(g,h')$.
Then $\mathcal M=\mathcal L_{\omega_\kappa}
(\mathbb F_n\times\mathbb F_m)$ is a prime $\mathrm{II}_1$ factor.

\noindent If $\kappa$ has finite image, the subgroup
$K_\kappa=\{g\in\mathbb F_n\,|\,\kappa(g,h)=1
\text{ for every }h\in\mathbb F_m\}$ has finite index
$d=[\mathbb F_n:K_\kappa]$, and $\mathcal M$ contains the subfactor $\mathcal L_{\omega_\kappa}
(K_\kappa\times\mathbb F_m)
\cong\mathcal L(\mathbb F_{1+d(n-1)})
\bar\otimes\mathcal L(\mathbb F_m)=:\mathcal N\subset \mathcal M$ such that 
$[\mathcal M:\mathcal N]=d$.

\noindent In particular, for the cocycle $\omega_q$ in
\eqref{eq:finite-order-free-cocycle}, one has $d=q$.
\end{cor}

\begin{proof}
As $\mathbb F_n\times\mathbb F_m$ is icc,
$\mathcal M$ is a $\mathrm{II}_1$ factor. If it admitted a tensor
decomposition into two $\mathrm{II}_1$ factors,
Theorem~\ref{thm:classification tensors of twist}, applied to
the two coordinate groups, would force $\omega_\kappa$ to be
cohomologous to a split cocycle. Its mixed commutation ratio is
$\kappa$, so Corollary~\ref{0.1} would give $\kappa=1$, a
contradiction. Thus $\mathcal M$ is prime.

\noindent Suppose that $\kappa$ has finite image. The homomorphism
$g\mapsto(\kappa(g,y_1),\ldots,\kappa(g,y_m))$ has finite image
and kernel $K_\kappa$. Hence $d<\infty$. The restriction of
$\omega_\kappa$ to $K_\kappa\times\mathbb F_m$ is trivial, and
the Schreier index formula gives
$K_\kappa\cong\mathbb F_{1+d(n-1)}$. This proves the
identification of $\mathcal N$ specified in the statement. Representatives of the $d$
left cosets of $K_\kappa\times\mathbb F_m$ in
$\mathbb F_n\times\mathbb F_m$ give an orthonormal basis of
$L^2(\mathcal M)$ as a right $\mathcal N$-module. Thus
$[\mathcal M:\mathcal N]=d$. For $\omega_q$, the radical is
$K_q=\ker(E_1\bmod q)$, which has index $q$.
\end{proof}

\section{Triple comultiplication}\label{sec:commultiplication thechniques}

Following \cite{Io10}, let $\mathcal M=\mathcal L_\nu(H)$, where $H$ is a countable group
and $\nu\in Z^2(H,\mathbb T)$. Denote the canonical projective
unitaries by $(v_h)_{h\in H}$. We use the conjugate von Neumann
algebra $\overline{\mathcal M}$, with
$\overline x\,\overline y=\overline{xy}$ and
$\lambda\overline x=\overline{\overline\lambda x}$.
Its canonical trace is
$\overline\tau(\overline x)=\overline{\tau(x)}$.
The triple comultiplication is the normal trace preserving embedding $\Delta:\mathcal M\longrightarrow
\mathcal M\bar\otimes\overline{\mathcal M}\bar\otimes\mathcal M$ given by 
\begin{equation}\label{eq:triple-comultiplication}
\Delta(v_h)=v_h\otimes\overline{v_h}\otimes v_h,
\text{ for all }h\in H.
\end{equation}
Indeed, the multipliers of the three tensor factors multiply to
$\nu(g,h)\overline{\nu(g,h)}\nu(g,h)=\nu(g,h)$.
The displayed unitaries therefore satisfy the same multiplication
and adjoint relations as $(v_h)_{h\in H}$. Their tensor product
trace is $\mathbf 1_{\{e\}}(h)$, so the correspondence extends by
the GNS construction to the asserted embedding. This embedding map will be used in an essential way in the next sections.

\section{Product rigidity for twisted group factors}
To prove our main result, we employ a strategy similar to that developed in \cite{CdSS15} (see also \cite{DHI16}). While some arguments carry over unchanged, others require additional care due to the presence of a twist. For completeness and the reader’s convenience, we include all proofs, indicating where they follow existing arguments.

\noindent The first result of this section is largely inspired by Ioana’s ultrapower technique \cite{Io11}. Its proof closely follows his argument and its subsequent adaptations in \cite{CdSS15,DHI16}. In this case, the presence of a scalar $2$-cocycle requires only minor modifications.
\begin{thm}\label{thm:extraction}
Let $G_1,G_2$ be nonamenable icc, bi-exact groups, let
$\mu\in Z^2(G_1\times G_2,\T)$, and let $\mathcal M=\mathcal L_\mu(G_1\times G_2)$ and $
 \mathcal P_i=\mathcal L_{\mu|_{G_i}}(G_i)\subset \mathcal M$ for $i=\overline{1,2}$.

\noindent Suppose that $\M=\L_\nu(H)$ for an arbitrary countable group $H$ and a scalar cocycle
$\nu\in Z^2(H,\T)$. Then there is a nonamenable subgroup $K<H$ with nonamenable centralizer  $C_H(K)$ such that  $\P_1\prec_\M \L_\nu(K)$.
The same assertion holds with $\P_2$ in place of $\P_1$.

\end{thm}

\begin{proof}
Let $\M=\L_\nu(H)$ and let $(v_h)_{h\in H}$ be the canonical projective unitaries. Consider the triple commultiplication introduced in Section \ref{sec:commultiplication thechniques}, i.e., $\Delta:\M\longrightarrow\M\bar\otimes \overline{\M }\bar\otimes \M =:\tilde{ \mathcal M}$ given by $\Delta(v_h)=v_h\otimes \overline{v_h}\otimes v_h$, for all $h\in H$. 

\noindent Throughout this proof we let $G'_i=[G_i,G_i]$ and denote by $\R_i= \L_\mu(G_i')$. Since $G_i$ is non-amenable, so is $G_i'$, and hence $\R_i$ has no amenable direct summand.   

\noindent Using the source presentation, let
$\Lambda=(G_1\times G_2)^3$ and
$\Omega=\mu\times\overline\mu\times\mu$, so that
$\widetilde{\mathcal M}=\mathcal L_\Omega(\Lambda)$.
For $j\in\overline{1,2}$ and $r\in\overline{1,3}$, let
$\Lambda_{j,r}<\Lambda$ be the subgroup obtained by replacing the
$r$-th copy of $G_1\times G_2$ by $G_j$. These are the six
five-fold coordinate products. By \cite[Lemma~15.3.3]{BO08},
$\Lambda$ is bi-exact relative to
$\{\Lambda_{j,r}\,|\,j\in\overline{1,2},\ r\in\overline{1,3}\}$.
By Lemma~\ref{lem:comm1}, $\Delta(\P_1)$ commutes with the
nonamenable algebra $\Delta(\R_2)$. Applying the relative-solidity
criterion \cite[Theorem~15.1.5]{BO08}, in its scalar-twisted form,
therefore yields $j\in\overline{1,2}$ and $r\in\overline{1,3}$ such that
\begin{equation}\label{eq:localize}
 \Delta(\P_1)\prec_{\widetilde{\mathcal M}}\mathcal B_r,
\end{equation}
where $\mathcal B_r=\mathcal L_{\Omega|_{\Lambda_{j,r}}}(\Lambda_{j,r})$.
The scalar-twisted form follows from
\cite[Theorem~5.3.3 and Remark~5.3.4]{Is13} by the
projective-representation stabilization described in the proof of
Theorem~\ref{thm:localfi} below. Equivalently, $\mathcal B_r$ is
obtained from $\widetilde{\mathcal M}$ by replacing its $r$-th
tensor leg by $\P_j$ if $r=1,3$, or by $\overline{\P_j}$ if $r=2$.
Let $\mathcal B=\P_j$ and $\mathcal R=\R_{3-j}$. Then
$\mathcal R$ has no amenable direct summand and commutes with
$\mathcal B$ by Lemma~\ref{lem:comm1}.

\noindent There is no need to assume that localization occurs in an outer tensor
leg; the following calculation treats the middle leg as well.

\noindent For $a\in \M$, write $\iota_r(a)$ for $a$ placed in leg $r$ when
$r=1,3$, and for $\overline a$ placed in the middle leg when $r=2$. Using \eqref{eq:localize} and 
Popa's intertwining technique \ref{corner}, basic $\|\cdot\|_2$-approximations show that there are finitely many
$a_k,b_k\in \M$ and $\kappa>0$ such that for all unitaries $u\in \mathscr U(\P_1)$ we have 
\begin{equation}\label{eq:nonweakmixing}
 \sum_{k=1}^d
 \bigl\|\mathbb E_{\mathcal B_r}
  \bigl(\iota_r(a_k)\Delta(u)\iota_r(b_k)\bigr)\bigr\|_2^2\geq\kappa.
\end{equation}
Denote by $C:=\sum_{k=1}^d\|a_k\|_\infty^2\|b_k\|_\infty^2$ and for every $h\in H$ we let $f(h)=\sum^d_{k=1} \|\mathbb E_{\mathcal B }(a_k v_h b_k)\|^2_2$ and notice that 
\begin{equation*}
    0\leq f(h)\leq C.
\end{equation*} 
Using these notations, \eqref{eq:nonweakmixing}, the Fourier decomposition $u=\sum_{h\in H}u_hv_h$ and orthogonality, for all $u\in \mathscr U(\P_1)$, we see that  
\begin{equation}\label{eq:mass}
 \kappa\leq \sum_{k=1}^d
 \bigl\|\mathbb E_{\mathcal B_r}
  \bigl(\iota_r(a_k)\Delta(u)\iota_r(b_k)\bigr)\bigr\|_2^2=
 \sum_{k=1}^d \sum_h |u_h|^2\|\mathbb E_{\B}(a_kv_hb_k)\|_2^2= \sum_h |u_h|^2f(h).
\end{equation}
For the middle leg the tested coefficient is
$\overline{a_kv_hb_k}$, and its expectation onto $\overline B$ has the
same $2$-norm as $\mathbb E_\B(a_kv_hb_k)$. Thus the same formula holds for
all three choices of $r$.

\noindent Let $\mathcal H=\{\Sigma<H\,|\,C_H(\Sigma)\text{ is nonamenable}\}$. Since $H$ is non-amenable then $\{e\}\in \mathcal H$. Now assume by contraduction that for every $\Sigma\in\mathcal H$ we have 
\begin{equation}\label{eq:avoid}
 \P_1\not\prec_M \mathcal L_\nu(\Sigma).
\end{equation}
A subset $S\subset \mathcal H$ is called small relative to $\mathcal H$ if it is contained in a finite
union of double translates $a\Sigma b$, with $\Sigma\in\mathcal H$.
Using Popa's intertwining technique Theorem \ref{corner}, relations \eqref{eq:avoid} imply that for every $\varepsilon>0$ and every small set $S\subset H$ there is $u\in \mathscr U(\P_1)$ such that    
   \begin{equation}\label{eq:escape}
 \sum_{h\in S}|u_h|^2<\varepsilon.
\end{equation} 
Let $\varepsilon<\kappa/2C$. Combining \eqref{eq:mass} and
\eqref{eq:escape} gives $\sum_{h\notin S}|u_h|^2f(h)>\kappa/2$. Since $\sum_h|u_h|^2=1$, for every small $S$ we may choose
\begin{equation}\label{eq:hs}
 h_S\in H\setminus S\quad\text{with}\quad f(h_S)\geq\delta
 \text{ and }\delta=\frac\kappa 4.
\end{equation}
In particular no small set equals $H$.\newline 
Let $\mathcal I$ be the directed set of small subsets, ordered by inclusion,
and let $\mathcal V$ be a cofinal ultrafilter on $\mathcal I$. Thus
$\{S\in\mathcal I\,|\,S\supset S_0\}\in\mathcal V$ for every $S_0\in\mathcal I$. In the corresponding ultrapower von Neumann algebra consider $U:=(v_{h_S})_{S\in\mathcal I}\in \M^{\mathcal V}$. Also, in the algebraic group ultraproduct consider
$h:=(h_S)_{S\in\mathcal I}\in H^{\mathcal V}$, identify $H$ with its diagonal copy, and define
$\Theta:=H\cap hHh^{-1}$.

\noindent We do not identify $H^{\mathcal V}$ with a group of canonical unitaries:
the scalar twist makes that identification inappropriate. We use only
the unitary $U$ and the following Fourier-support calculation.

\noindent For $s\in H$, one has $s\in\Theta$ precisely when there is $t\in H$
such that
\begin{equation}\label{eq:stabilize}
 \{S\in\mathcal I\,|\,h_S^{-1}sh_S=t\}\in\mathcal V.
\end{equation}
The elements $v_{h_S}^*v_sv_{h_S}$ are scalar multiples of
$v_{h_S^{-1}sh_S}$. If \eqref{eq:stabilize} holds, their expectation
onto the diagonal copy of $\M$ is a scalar multiple of $v_t$; the scalar
is an ultralimit in $\T$. If $s\notin\Theta$, every fixed Fourier
coefficient of that expectation is zero. Using $\|\cdot\|_2$-approximation and
contractivity, it follows that for every $x\in \M$,
\begin{equation}\label{eq:Fourier}
 \begin{split}
 {\mathbb E}_\M(U^*xU)&={\mathbb E}_\M\bigl(U^*{\mathbb E}_{\mathcal L_\nu(\Theta)}(x)U\bigr),\\
 \|{\mathbb E}_\M(U^*xU)\|_2&\leq\|{\mathbb E}_{\mathcal L_\nu(\Theta)}(x)\|_2.
 \end{split}
\end{equation}
Let $\mathscr K= \overline{\rm span}^{\|\cdot\|_2} \{\M U\M\}  \subset L^2(\M^{\mathcal V})$, and
let $e_{\mathscr K}$ be the orthogonal projection onto $\mathscr K$.
This is an $\M$-$\M$ bimodule, so $e_{\mathscr K}$ commutes with both
actions of $\M$. Using \eqref{eq:hs}, we get 
\begin{equation*}
 \sum_{k=1}^d\|{\mathbb E}_{\mathcal B^{\mathcal V}}(a_kUb_k)\|_2^2
 =\lim_{S\to\mathcal V} f(h_S)\geq\delta.
\end{equation*}
Choose $k$ such that $\eta={\mathbb E}_{{\mathcal B}^{\mathcal V}}(a_kUb_k)\ne0$. Then $\xi=e_{\mathscr K}\eta\ne0$.
Indeed, $a_kUb_k\in\mathscr K$ and
$\langle\eta,a_kUb_k\rangle=\|\eta\|_2^2>0$.
Since $\mathcal R$ commutes with $\mathcal B$, its diagonal copy commutes with $\mathcal B^{\mathcal V}$. The bimodularity of $e_{\mathscr K}$ yields that  for all $x\in \mathcal R$ we have 
\begin{equation}\label{eq:central-vector}
 x\xi=\xi x.
\end{equation}

\noindent We claim that $\R\prec_\M \mathcal L_\nu(\Theta)$. Otherwise, we can find 
$w_n\in\mathscr U(\R)$ such that for all $x,y\in \M$ we have 
$ \|{\mathbb E}_{\mathcal L_\nu(\Theta)}(xw_ny)\|_2\to 0$. Using this together with the definition of the trace of $\M^{\mathcal V}$ and
\eqref{eq:Fourier}, for all $x,y,x',y'\in 
\M$, we have 
\begin{align*}
 \bigl|\langle w_nxUy w_n^*,x'Uy'\rangle\bigr|
 =\bigl|\tau\bigl({\mathbb E}_\M(U^*x'^*w_nxU)\,y w_n^*y'^*\bigr)\bigr|
 \leq
 \|{\mathbb E}_{\mathcal L_\nu(\Theta)}(x'^*w_nx)\|_2\,
 \|y\|_\infty\|y'\|_\infty
 \to0.
\end{align*}
Density and the uniform norm bound of the left and right unitary
actions imply
$\langle w_n\zeta w_n^*,\zeta'\rangle\to0$ for all
$\zeta,\zeta'\in\mathscr K$. Taking $\zeta=\zeta'=\xi$ contradicts
\eqref{eq:central-vector}, as the inner product equals $\|\xi\|_2^2>0$. This proves the claim.

\noindent It remains to describe $\Theta$ in terms of centralizers in
$H$. For this we will repeat verbatim the argument form \cite{Io11}. Enumerate $\Theta=\{s_1,s_2,\ldots\}$, repeating elements if
$\Theta$ is finite. For each $j$, choose $t_j\in H$ and
$T_j\in\mathcal V$ such that $h_S^{-1}s_jh_S=t_j$ for every $S\in T_j$.
Consider $W_n=\bigcap_{j=1}^nT_j$ and $
 \Omega_n=\langle h_Sh_T^{-1}\,|\S,T\in W_n\rangle<H$.

\noindent  Then $W_n\in\mathcal V$, the groups $\Omega_n$ decrease, and $\Theta=\bigcup_{n\geq1}C_H(\Omega_n)$.
For one inclusion, $s_1,\ldots,s_n$ commute with every
$h_Sh_T^{-1}$ for $S,T\in W_n$, by construction. For the reverse
inclusion, if $s\in C_H(\Omega_n)$, fix $T\in W_n$. Then
$h_S^{-1}sh_S=h_T^{-1}sh_T$ for all $S\in W_n$, which is
\eqref{eq:stabilize}; hence $s\in\Theta$.

\noindent For every $n$, we have $\Omega_n\notin\mathcal H$. If $\Omega_n\in\mathcal H$,
fixing $T\in W_n$ makes $\Omega_nh_T$ a small subset of $H$.
Cofinality gives $W_n\cap\{S\in\mathcal I\,|\,S\supset\Omega_nh_T\}\in\mathcal V$. Choose $S$ in this nonempty set. Since $S,T\in W_n$,
$h_Sh_T^{-1}\in\Omega_n$, whence $h_S\in\Omega_nh_T\subset S$,
contrary to \eqref{eq:hs}. Thus $C_H(\Omega_n)$ is amenable for
every $n$ and hence $\Theta$ is amenable. This contradicts
$\R\prec_\M \mathcal L_\nu(\Theta)$, since $R$ has no amenable direct summand.

\noindent The contradiction disproves \eqref{eq:avoid}. Hence some
$K\in\mathcal H$ satisfies $\P_1\prec_\M \L_\nu(K)$. Its centralizer is
nonamenable by the definition of $\mathcal H$. Also $K$ itself is
nonamenable, because otherwise $\mathcal L_\nu(K)$ would be amenable while
$\P_1$ has no amenable direct summand. Interchanging $G_1$ and $G_2$
proves the final assertion.\end{proof}

\noindent We continue with the following result which builds on the methods developed in \cite[Proposition 2.4]{CKP14} and \cite[Claims 4.4--4.5]{CdSS15}.  Once again, we include all details.

\begin{thm}\label{thm:localfi}
Let $G_1,G_2$ be nonamenable, icc, bi-exact groups, and let
$\mu\in Z^2(G_1\times G_2,\T)$. Also let $H$ be any group and let $\nu\in Z^2(H,\T)$ such that
$\mathcal M=\mathcal L_\mu(G_1\times G_2)=\mathcal L_\nu(H)$. Denote by
$\mathcal P_i=\mathcal L_{\mu|_{G_i}}(G_i)$, for $i\in\overline{1,2}$.
Suppose that $K<H$ satisfies $\mathcal P_1\prec_{\mathcal M}\mathcal N$,
where $\mathcal N=\mathcal L_\nu(K)$, and that $C_H(K)$ is nonamenable.

\noindent Then there exist an integer $m\ge1$, a nonzero projection
$q\in\mathbb M_m(\mathcal N)$, a unital normal injective
$*$-homomorphism $\theta:\mathcal P_1\to q\mathbb M_m(\mathcal N)q$,
and a nonzero partial isometry $w\in q\mathbb M_{m,1}(\mathcal M)$ such that
\[
 \theta(x)w=wx\quad\text{for all }x\in\mathcal P_1
 \text{ and }
 [q\mathbb M_m(\mathcal N)q:\theta(\mathcal P_1)]<\infty,
\]
where both algebras in the inclusion are $\mathrm{II}_1$ factors.

\noindent Moreover, there exist nonzero projections $p\in\mathcal P_1$ and
$q_0\in\mathcal N$, a unital normal injective $*$-homomorphism
$\theta_0:p\mathcal P_1p\to q_0\mathcal Nq_0$, and a nonzero partial
isometry $w_0\in q_0\mathcal Mp$ such that
\begin{equation}\label{eq:FI}
 \theta_0(x)w_0=w_0x\quad\text{for all }x\in p\mathcal P_1p
 \text{ and }
 [q_0\mathcal Nq_0:\theta_0(p\mathcal P_1p)]<\infty,
\end{equation}
again with both algebras $\mathrm{II}_1$ factors.
\end{thm}

\begin{proof}
We follow the conditional expectation argument from
\cite[Proposition 2.4]{CKP14}, together with the atomicity argument from
\cite[Claim 4.4]{CdSS15}. We first note that if two subgroups $S,T$ commute
elementwise and $\omega$ is a scalar $2$-cocycle on the ambient group, then
their canonical unitaries satisfy
$u_su_t=\beta(s,t)u_tu_s$, where
$\beta(s,t)=\omega(s,t)\overline{\omega(t,s)}$ is a character in each
variable. Consequently, $\mathcal L_\omega([S,S])$ commutes with
$\mathcal L_\omega(T)$.

\noindent Since $\mathcal P_1$ is a factor, the amplified formulation of
$\mathcal P_1\prec_{\mathcal M}\mathcal N$ gives an integer $m\ge1$,
a nonzero projection $q\in\mathbb M_m(\mathcal N)$, a unital normal
injective $*$-homomorphism $\theta:\mathcal P_1\to q\mathbb M_m(\mathcal N)q$,
and a nonzero partial isometry $v\in q\mathbb M_{m,1}(\mathcal M)$ satisfying
$\theta(x)v=vx$, for all $x\in\mathcal P_1$.
Throughout the proof, write $\widetilde{\mathcal M}=\mathbb M_m(\mathcal M)$,
$\widetilde{\mathcal N}=\mathbb M_m(\mathcal N)$,
$\widetilde{\mathcal P}_i=\mathbb M_m(\mathcal P_i)$, and
$F_m=\mathbb M_m(\C)\otimes1$. We use the trace
$\tau_m={\rm Tr}_m\otimes\tau$ on $\widetilde{\mathcal M}$.

\smallskip
\noindent\textbf{Claim.}
\textit{If $\mathcal A,\mathcal B\subset s\widetilde{\mathcal M}s$ are commuting von Neumann
subalgebras with no amenable direct summands, then
$(\mathcal A\vee \mathcal B)'\cap s\widetilde{\mathcal M}s$ is atomic.}

\smallskip
\noindent\textit{Proof of the claim.}
Suppose otherwise. Then there exist a nonzero projection
$h\in(\mathcal A\vee \mathcal B)'\cap s\widetilde{\mathcal M}s$ and a diffuse abelian
subalgebra $\mathcal D_0\subset h((\mathcal A\vee \mathcal B)'\cap s\widetilde{\mathcal M}s)h$
with unit $h$. Set $\mathcal Q=(\mathcal A h)\vee\mathcal D_0$.
Then $\mathcal D_0\subset\mathcal Z(\mathcal Q)$ is diffuse, and
$\mathcal Q$ has no amenable direct summand, since $\mathcal A h$ has none.
Moreover, $\mathcal Q'\cap h\widetilde{\mathcal M}h$ contains the
nonamenable algebra $\mathcal B h$.

\noindent Let $\Gamma=G_1\times G_2$. By \cite[Lemma 15.3.3]{BO08}, $\Gamma$
is bi-exact relative to its two coordinate subgroups. We use the relative
solidity theorem in \cite[Theorem 5.3.3 and Remark 5.3.4]{Is13}, which
also applies to scalar cocycles by the following reduction. Let $\pi$ be
the $\overline\mu$-projective left regular representation of $\Gamma$, let $\mathcal C=\mathbb B(\ell^2\Gamma)$, and let
$\alpha_g={\rm ad}(\pi_g)$. This is a trace preserving action,
and there is a trace preserving isomorphism $\mathcal C\rtimes_\alpha\Gamma
   \cong\mathcal C\bar\otimes\mathcal L_\mu(\Gamma)$,
 given by  $a\mapsto a\otimes1$ and $v_g\mapsto\pi_g\otimes u_g$; here $v_g$ and $u_g$ denote the corresponding canonical unitaries.
The scalar multipliers cancel, and this isomorphism identifies
$\mathcal C\rtimes_\alpha\Lambda$ with
$\mathcal C\bar\otimes\mathcal L_{\mu|_\Lambda}(\Lambda)$ for every
$\Lambda<\Gamma$. Realizing $\widetilde{\mathcal M}$ as a finite rank
corner of this algebra, the cited theorem and remark imply that a
nonzero corner of $\mathcal Q$ embeds into a finite matrix amplification
of $\mathcal P_i$, for some $i\in\overline{1,2}$. Here the alternative that the
relative commutant is amenable is excluded by $\mathcal B h$.

\noindent Applying the same reduction to each $G_i$, relative to its trivial
subgroup, shows that every finite matrix amplification of $\mathcal P_i$
is solid. On the other hand, having diffuse center and no amenable
direct summand passes from $\mathcal Q$ to every nonzero corner and
every nonzero normal image of such a corner. Thus the preceding
embedding gives a nonamenable von Neumann subalgebra with diffuse
center inside a solid algebra. This contradicts solidity and proves
the claim.
\claimqed
\smallskip

\noindent Let $\mathbb E={\rm id}_{\mathbb M_m(\C)}\otimes \mathbb E_{\mathcal N}$, put $f=vv^*$,
and set $d=\mathbb E(f)$. Then
$f\in\theta(\mathcal P_1)'\cap q\widetilde{\mathcal M}q$ and
$d\in\theta(\mathcal P_1)'\cap q\widetilde{\mathcal N}q$.
Consider $\mathcal R=\mathcal L_\mu([G_1,G_1])$,
$\mathcal D=\theta(\mathcal R)'\cap q\widetilde{\mathcal N}q$, and
$\mathcal W=\theta(\mathcal P_1)\vee \mathcal D$. In particular, $d\in \mathcal D$.
Our initial observation gives $[\mathcal R,\mathcal P_2]=0$, so bimodularity of
$\mathbb E$ implies $\mathbb E(v\mathcal P_2v^*)\subset \mathcal D$. Therefore, for
$x\in\mathcal P_1$ and $y\in\mathcal P_2$, we have
$\mathbb E(vxyv^*)=\theta(x)\mathbb E(vyv^*)\in \mathcal W$.
Since the linear span of $\mathcal P_1\mathcal P_2$ is
$\|\cdot\|_2$-dense in $\mathcal M$ and
$v\mathcal Mv^*=f\widetilde{\mathcal M}f$, it follows that
\begin{equation}\label{eq:local-expected}
 \mathbb E(f\widetilde{\mathcal M}f)\subset \mathcal W.
\end{equation}
Using a technique from \cite{Io11} (see also \cite{CIK13,CKP14}) we show next that a nonzero corner of $\mathcal W$ has finite index in the
corresponding corner of $\widetilde{\mathcal N}$. Let
$\mathbb E_{\mathcal W}:q\widetilde{\mathcal N}q\to \mathcal W$ be the trace preserving conditional
expectation. Next we argue that for all $x\in q\tilde {\mathcal N} q$ we have that
\begin{equation}\label{eq: equal corner}
    fxf=f\mathbb E_{\mathcal W}(x)f.
\end{equation}
Indeed, just notice that using \eqref{eq:local-expected} we have  \begin{equation*}\begin{split}\| f(x-\mathbb E_\mathcal W(x))f\|^2_{2,q}&=\tau_q( (x^*-\mathbb E_{\mathcal W}(x^*)) f(x-\mathbb E_{\mathcal W}(x))f)= \tau_q( (x^*-\mathbb E_{\mathcal W}(x^*)) \mathbb E(f(x-\mathbb E_{\mathcal W}(x))f))\\ 
&=\tau_q( \mathbb E_{\mathcal W}(x^*-\mathbb E_{\mathcal W}(x^*)) \mathbb E(f(x-\mathbb E_{\mathcal W}(x))f)) =0.\end{split}\end{equation*}
Thus faithfullness of the trace yields our claim.
Choose $\varepsilon>0$ such that
$r=1_{[\varepsilon,\infty)}(d)\ne0$. Then
$r\in \mathcal D\cap\theta(\mathcal P_1)'$. For every
$x\in(r\widetilde{\mathcal N}r)_+$, using basic inequalities and \eqref{eq: equal corner} we obtain
\begin{align*}
 \|\mathbb E_{\mathcal W}(x)\|_2
 &\ge\|f\mathbb E_{\mathcal W}(x)f\|_2
   =\|fxf\|_2
   =\|x^{1/2}fx^{1/2}\|_2\ge\|\mathbb E(x^{1/2}fx^{1/2})\|_2
   =\|x^{1/2}dx^{1/2}\|_2
   \ge\varepsilon\|x\|_2.
\end{align*}
Here we used traciality and the inequality
$x^{1/2}dx^{1/2}\ge\varepsilon x$. Since $r\in \mathcal W$, the restriction of
$\mathbb E_{\mathcal W}$ to $r\widetilde{\mathcal N}r$ is the expectation onto $r\mathcal W r$.
Thus $[r\widetilde{\mathcal N}r:r\mathcal Wr]_{\rm PP}\le\varepsilon^{-2}$,
using the probabilistic index from \cite[Section 2.2]{CKP14}.

\noindent We now use the nonamenability of $C=C_H(K)$ to prove that $\mathcal D$ is atomic. Let $\mathcal T:=\mathcal L_\nu([C,C])$. Both $[G_1,G_1]$ and $[C,C]$ are
nonamenable, since their respective quotients are abelian. We use the
standard fact that the twisted group von Neumann algebra of a nonamenable
group has no amenable direct summand; the same holds for each of its
nonzero normal images. Our initial observation gives $[\mathcal T,\mathcal N]=0$.
Hence $\mathcal T_q=\{(1_m\otimes t)q\,|\,t\in \mathcal T\}$ is a nonzero normal image of $\mathcal T$
commuting with $q\widetilde{\mathcal N}q$. Applying the claim to
$\theta(\mathcal R)$ and $\mathcal T_q$ shows that their joint commutant in
$q\widetilde{\mathcal M}q$ is atomic. Its von Neumann subalgebra $\mathcal D$
is therefore atomic as well.

\noindent Let $(u_g)_{g\in G_1}$ be the canonical unitaries of $\mathcal P_1$.
Since $[G_1,G_1]$ is normal in $G_1$, each $\theta(u_g)$ normalizes $\mathcal D$.
As $r$ commutes with $\theta(\mathcal P_1)$, the unitaries
$\theta(u_g)r$ normalize $r\mathcal Dr$. Choose a minimal central projection
$z\in r\mathcal Dr$. Its distinct translates are orthogonal projections of the
same positive trace, so there are only finitely many of them. Their sum
$e$ is a nonzero projection in $\theta(\mathcal P_1)'\cap \mathcal Z(r\mathcal Dr)$ and $\dim_{\mathbb C}e\mathcal De<\infty$.

\noindent Normalization of $\mathcal D$ by the unitaries $\theta(u_g)$ gives
$r\mathcal Wr=(\theta(\mathcal P_1)r)\vee r\mathcal Dr$ and
$e\mathcal We=(\theta(\mathcal P_1)e)\vee e\mathcal De$.
Since $e\in r\mathcal Wr$, the preceding index estimate yields
$[e\widetilde{\mathcal N}e:e\mathcal We]_{\rm PP}<\infty$.
Let $\mathcal A_e=\theta(\mathcal P_1)e$ and $\mathcal B_e=e\widetilde{\mathcal N}e$.
The algebra $\mathcal A_e$ is a $\mathrm{II}_1$ factor, and its canonical unitaries
normalize $e\mathcal De$. Thus, if $b_1,\ldots,b_\ell$ is a vector-space basis
of $e\mathcal De$, then
\[
 L^2(e\mathcal We)
   =\overline{\sum_{j=1}^{\ell}b_jL^2(\mathcal A_e)}^{\,\|\cdot\|_2}.
\]
It follows that $\dim_{\mathcal A_e}L^2(e\mathcal We)\le\ell$, so $\mathcal A_e\subset e\mathcal We$
has finite index. By transitivity, $[\mathcal B_e:\mathcal A_e]_{\rm PP}<\infty$.

\noindent Since $A_e$ is a factor, \cite[Theorem 2.3(3)]{CdSS15} implies that
$\mathcal A_e'\cap \mathcal B_e$ is finite dimensional. In particular, $\mathcal Z(\mathcal B_e)$
is finite dimensional. Choose a minimal central projection
$q_1\in\mathcal Z(\mathcal B_e)$. Then $q_1\widetilde{\mathcal N}q_1$ is a factor,
and $x\mapsto\theta(x)q_1$ is injective on $\mathcal P_1$.
The resulting inclusion still has finite index. Indeed, if $\tau_e$ is
the normalized trace on $\mathcal B_e$ and $t=\tau_e(q_1)$, its trace preserving
expectation is given by
\begin{equation*}
 \mathbb E_{\mathcal A_eq_1}^{q_1\mathcal B_eq_1}(x)
   =t^{-1}\mathbb E_{\mathcal A_e}^{\mathcal B_e}(x)q_1,
 \text{ for all } x\in q_1\mathcal B_eq_1.
\end{equation*}
Consequently, since $[\mathcal B_e:\mathcal A_e]_{\rm PP}<\infty$, the previous formula implies that $\mathcal A_eq_1 \subseteq q_1\mathcal B_eq_1$ is an finite Jones index inclusion of factors.

\noindent Moreover, $q_1\le r$ gives
$\mathbb E(q_1fq_1)=q_1dq_1\ge\varepsilon q_1$, and hence $q_1v\ne0$.
Since $q_1$ commutes with $\theta(\mathcal P_1)$, the polar part $w$ of
$q_1v$ satisfies $(\theta(x)q_1)w=wx$, for every $x\in\mathcal P_1$.
Replacing $q$ and $\theta$ by $q_1$ and $x\mapsto\theta(x)q_1$ proves
the first assertion.

\noindent Finally, let $z$ be the central support of $q$ in
$\widetilde{\mathcal N}$. Since $q\widetilde{\mathcal N}q$ is a factor,
so is $z\widetilde{\mathcal N}$, and
$z=1_m\otimes z_0$ for some $z_0\in\mathcal Z(\mathcal N)$.
Choose a nonzero projection $p\in\mathcal P_1$ with trace small enough
that $\theta(p)\precsim e_{11}\otimes z_0$ in this factor. Then one can find
a row partial isometry $a\in\mathbb M_{1,m}(\mathcal N)$ such that
$a^*a=\theta(p)$ and $aa^*=q_0\in\mathcal N$.
Denote by $\theta_0(x)=a\theta(x)a^*$, for $x\in p\mathcal P_1p$, and
$w_0=awp$. Compression by $\theta(p)$ followed by conjugation with $a$
gives a finite-index inclusion of factors
$\theta_0(p\mathcal P_1p)\subset q_0\mathcal Nq_0$.
Also, $w^*w\in\mathcal P_1'\cap\mathcal M$ and
$\mathbb E_{\mathcal P_1}(w^*w)=\tau(w^*w)1$, so $wp\ne0$.
Thus $w_0^*w_0=pw^*wp$ is a nonzero projection, and $w_0$ is a
nonzero partial isometry. The identity $\theta_0(x)w_0=w_0x$ follows
from $\theta(x)w=wx$. This finishes the proof.
\end{proof}

\begin{rem}
The theorem does not require $H$ or $K$ to be icc, or the mixed
bicharacter to have finite image. For a general cocycle, the algebra $\mathcal D$
in the proof need not commute with $\theta(\mathcal P_1)$. 
\end{rem}

\begin{thm}\label{thm: virtual product}
Let $G_1,G_2$ be countable nonamenable icc bi-exact groups, let
$\mu_i\in Z^2(G_i,\T)$, and let $\mathcal P_i=\L_{\mu_i}(G_i)$,
for $i=\overline{1,2}$. Suppose that
$\M=\mathcal P_1\bar\otimes\mathcal P_2=\L_\nu(H)$ for a countable
group $H$ and $\nu\in Z^2(H,\T)$. Assume there is a subgroup $K<H$ such that there are projections $0\ne p\in \P_1, 0\ne q\in \L_\nu(K)=:\mathcal N$ and a unital injective homomorphism $
 \theta:p\P_1p\to q\mathcal Nq$ with 
 $\theta(p\P_1p)\subset q\mathcal Nq$ finite-index inclusion of factors and a partial isometry 
 $0\ne v\in q\M p$ such that for all $x\in p\P_1 p$ we have  $\theta(x)v=vx$.
 
\noindent Let $V={\rm vC}_H(K)$, $\mathcal D=\mathcal N'\cap\mathcal M$,
$\Q=\L_\nu(V)$, and $F=K\cap V$. Then the following hold:
\begin{enumerate}[label=(\roman*)]
\item $F$ is finite, $[H:KV]<\infty$, and $[H:{\rm Comm}_H(K)]<\infty$.
\item There is a  projection $0\neq f\in \D$ such that $f\D f$ is a factor stably spatially identified with $\P_2$, and $f\D f\subset f\Q f$ has finite Pimsner--Popa index. Here \emph{stably spatially} means that the identification is implemented through corners and matrix amplifications inside the given ambient algebra, not merely by an unrelated abstract isomorphism. In particular, $\P_2\prec_\M \Q$ and $\Q\prec_\Q \D$.

\item There exist finite-index subgroups $K_0<K$ and $V_0<V$ such that \begin{enumerate}
    \item $C=[K_0,V_0]$ is finite and central in $H_0:=\langle K_0,V_0\rangle$, and $[H:H_0]<\infty$.
    \item The subgroup $E=(K_0C)\cap(V_0C)$
is finite and normal in $H_0$, and multiplication induces $H_0/E\cong (K_0C/E)\times(V_0C/E)$. Both factors are non-amenable and $|E|\le |F||C|$.
\end{enumerate}

\item If $H$ is icc, then $C=E=\{e\}$ and 
 $H_0=K_0\times V_0$ with $H_0$ and $K_0$  non-amenable icc groups. The same finite-kernel removal holds whenever $H$ has no nontrivial finite subgroup contained in its FC-center, in particular when $H$ is torsion-free.
\end{enumerate}
\end{thm}

\begin{proof}By definition, $V$ is a subgroup normalized by $K$ and
$F=\operatorname{FC}(K)$. Put $\mathcal A=\mathcal N\vee \mathcal D$. By Lemma~\ref{lem:corner},
there is a nonzero projection $f\in \mathcal D$ such that $f\mathcal Af\subset f\M f$ is a
finite-index inclusion of factors, $f\mathcal Df$ is identified with a corner
of $\P_2$ as in that lemma, and $\P_2\prec_\M \mathcal D$. 

\noindent Next we show the following claim. 

\begin{claim}\label{claim:finite} $F$ is a finite group. 
\end{claim}

\noindent \emph{Proof of Claim \ref{claim:finite}.} First note that $F$ is amenable. Let $z=z_{\mathcal N}(q)\in \mathcal N$ be the
central support of $q$. As $q\mathcal Nq$ is a factor, $\mathcal Nz$ is an
amplification of $q\mathcal Nq$. The basic construction for the finite-index
inclusion $\R=\theta(p\P_1p)\subset q\mathcal Nq$ embeds $q\mathcal Nq$ into an
amplification of $\R$. More precisely, if $d=[q\mathcal Nq:\R]$ and
$s=\tau(q)/\tau(z)$, then the basic construction is isomorphic to
$\R^d$, and amplifying by $1/s$ gives an
embedding of $\mathcal Nz\subseteq \P_1^{d\tau(p)/s}$. Moreover, we can realize this amplification
as $\P_1^{d\tau(p)/s}=e\mathbb M_m(\P_1)e$ and use it freely throught the proof.
Moreover, $\mathcal Nz$ is non-amenable, since there is a non-amenable
subfactor $\theta(p\P_1p)\subseteq q\mathcal N q$.

\noindent Since $z\in\mathcal Z(\mathcal N)$, then by Proposition \ref{relcom1} implies $z\in\L_\nu(F)$.
Suppose that $F$ is infinite. Then $\L_\nu(F)$ is diffuse. Since $F$ is
amenable and $z$ is a nonzero central projection in $\L_\nu(F)$,
the algebra $\B_0=\L_\nu(F)z$ is diffuse and amenable.

\noindent The group $\mathcal G=\langle v_kz\,|\,k\in K\rangle$ normalizes $\B_0$
and generates $\mathcal Nz$. Its conjugation action $\mathcal G\curvearrowright \B_0$ is compact.
Indeed, for every $a\in F$, the $K$-conjugacy class of $a$ is finite,
and $(v_kz)(v_az)(v_kz)^*$ is a scalar multiple of
$v_{kak^{-1}}z$. Hence
${\rm span} \{v_{kak^{-1}}z\,|\,k\in K\}$ is a finite-dimensional invariant
subspace of $L^2(\B_0)$ for the normalized trace inherited from $\mathcal Nz$.
These spaces span a dense subspace of $L^2(\B_0)$, so the conjugation
representation is a direct sum of finite-dimensional
representations. Notice that $\nu$ do not affect this conclusion.

\noindent Finally, $\P_1=\L_{\mu_1}(G_1)$ and $G_1$ is bi-exact.
Apply Lemma~\ref{lem:compact-normalizers} to the images of
$\B_0$ and $\mathcal G$ under the above embedding into
$e\mathbb M_m(\P_1)e$. Since $\mathcal G''=\mathcal Nz$, the lemma
implies that $\mathcal Nz$ is amenable, contradicting its
non-amenability. Therefore $F$ is finite.\claimqed

\medskip
\noindent From definitions we have $\mathcal D\subset \mathcal Q$. Let $\B=\L_\nu(F)\vee \mathcal D$. Since $[\mathcal D,\mathcal N]=0$, the products of the form ${\rm span}\{ nd\,|\,n\in \mathcal N, d\in \mathcal D \}$ is a weakly dense
subspace of $\mathcal A$. Moreover, we have that 
$\mathbb E_{\mathcal Q}(nd)=\mathbb E_{\L_\nu(F)}(n)d\in \B$. Thus $\mathbb E_{\mathcal Q}(\mathcal A)=\B=\mathcal A\cap \mathcal Q$, and the corresponding expectations form a
commuting square. In particular, ${\mathbb E_{\mathcal A}}_{|\mathcal Q}={\mathbb E_{\B}}_{|\mathcal Q}$. Therefore, since
$f\mathcal Af\subset f\mathcal Mf$ is finite index, we get
$[f\mathcal Qf:f\B f]_{\mathrm{PP}}<\infty$.

\noindent The algebra $f\B f$ is generated by the commuting algebras $f\mathcal Df$ and
$\L_\nu(F)f$. The former is a factor and the latter is finite
dimensional. Uniqueness of the normalized trace on $f\mathcal Df$ shows that
their joint trace is the product trace. Hence $f\B f$ is their tensor
product and $[f\B f:f\mathcal Df]_{\mathrm{PP}}<\infty$. By transitivity,
$[f\mathcal Qf:f\mathcal Df]_{\mathrm{PP}}<\infty$, and consequently $\mathcal Q\prec_{\mathcal Q} \mathcal D$.
Combined with $\P_2\prec_\M \mathcal D\subset \mathcal Q$, this yields (ii).

\medskip 
\noindent Next notice we have $f\mathcal Af\subset f\L_\nu(KV)f\subset f\M f$. Thus
$f\L_\nu(KV)f\subset f\M f$ has finite index, which implies
$\M\prec_\M \L_\nu(KV)$. However by Lemma \ref{groupsint} this forces $[H:KV]<\infty$.
For any infinite-index subgroup $S<H$, the finite coset covering lemma
provides a sequence $(h_j)_j$ escaping every finite union of sets $aSb$.
The canonical unitaries then satisfy
$\|\mathbb E_{\L_\nu(S)}(xv_{h_j}y)\|_2\to0$ for all $x,y\in \M$, first for
finite Fourier sums and then by approximation. Theorem \ref{corner} gives $\M\not\prec_\M \L_\nu(S)$, proving the assertion.
Also, notice that $K$ and $V$ are non-amenable. Indeed, amenability of either group would
make $q\mathcal Nq$, respectively $f\mathcal Qf$, amenable, wich is impossible since these algebras
contain the non-amenable factors $\theta(p\P_1 p)$ and $f\D f$.

\vskip 0.03in 
\noindent By Lemma~\ref{lem:transfer}, the relation $\Q\prec_\Q \D$ implies
$\L(V)\prec_{\L(V)}\L(K)'\cap \L(H)$. Lemma~\ref{lem:DHI} therefore
provides finite-index subgroups $K_0<K$ and $V_0<V$ such that
$C=[K_0,V_0]$ is finite and central in
$H_0=\langle K_0,V_0\rangle$. Since $K$ normalizes $V$, we have
$C< V$. Moreover, $VK_0$ has finite index in $VK$, and every
coset of $H_0$ in $VK_0$ has a representative in $V$. Consequently, $[H:H_0]\le [H:KV][K:K_0][V:V_0]<\infty$. Let $A_1=K_0C$ and $A_2=V_0C$. Centrality of $C$ gives
$H_0=A_1A_2$, $[A_1,A_2]< C$, and $A_1,A_2\lhd H_0$.
Hence $E=A_1\cap A_2$ is normal in $H_0$ and contains $C$.
If $x\in E$, write $x=kc$ with $k\in K_0$ and $c\in C$. Since
$x,c\in V$, we have $k\in F$. Thus $E< FC$ and
$|E|\le |F||C|<\infty$. In $H_0/E$, the subgroups $A_1/E$ and
$A_2/E$ commute, have trivial intersection, and generate the quotient.
This proves the asserted direct product decomposition. Its factors
are non-amenable because $K$ and $V$ are non-amenable, and passing to
finite-index subgroups, finite extensions, and finite quotients
preserves nonamenability. This yields (iii).

\noindent Every element of a finite normal subgroup of a finite-index subgroup
of $H$ has finite conjugacy class in $H$. Hence
$E\subset\operatorname{FC}(H)$. If $\operatorname{FC}(H)$ contains no
nontrivial finite subgroup, then $E=\{e\}$ and also $C=\{e\}$,
since $C\subset E$. Thus $H_0=K_0\times V_0$.
This applies when $H$ is icc or torsion-free. In the icc case, $H_0$
is also icc, as a finite-index subgroup of $H$, and its two direct
factors are therefore icc. This proves (iv).

\noindent Finally, each $h\in V$ centralizes the finite-index subgroup
$C_K(h)<K$. This subgroup has finite index in both $K$ and
$hKh^{-1}$, so $h\in\operatorname{Comm}_H(K)$. Therefore
$KV\subset\operatorname{Comm}_H(K)$, and the commensurator has
finite index in $H$. This completes (i) and the proof. \end{proof}

\noindent We now turn to global reconstruction when $H$ is icc.
The proof combines Theorem~\ref{thm: virtual product} with arguments
similar to those used in the proof of
Theorem~\ref{thm:classification tensors of twist}. Here we must
also arrange that the canonical twisted subgroup algebras commute
before identifying the tensor factors.
\begin{thm}\label{thm:global}
Assume the setup of Theorem~\ref{thm: virtual product} and assume that $H$ is icc. 

\noindent Then there are nonamenable icc subgroups $H_1,H_2<H$,  with $H=H_1\times H_2$, a scalar $t>0$, and a unitary $u\in \M$ such that
 $u\L_\nu(H_1)u^*=\P_1^t$ and $
 u\L_\nu(H_2)u^*=\P_2^{1/t}$ inside a tensor decomposition $\M=\P_1^t\bar\otimes \P_2^{1/t}$. Moreover, $\nu\sim\nu|_{H_1}\times\nu|_{H_2}$.

\end{thm}

\noindent One of the needed ingredients  is the following result, obtained
in the proof of \cite[Proposition 12]{OP03}.

\begin{lem}[\cite{OP03}]\label{lem:placement}
Let $\M=\P_1\bar\otimes\P_2$, where $\P_1$ and $\P_2$ are
$\mathrm{II}_1$ factors, and let $\R\subset\M$ be a unital
$\mathrm{II}_1$ subfactor. If $\R\prec_\M\P_1$, then there are
$t>0$, a tensor decomposition
$\M=\P_1^t\bar\otimes\P_2^{1/t}$, and a nonzero partial isometry
$w\in\M$ such that
\[
 ww^*\in\P_2^{1/t},\qquad w^*w\in\R'\cap\M,
 \qquad w\R w^*\subset\P_1^tww^*.
\]
\end{lem}
\noindent We also recall the following lemma which is a twisted version of \cite{CdSS15}.

\begin{lem}\label{lem:phasekill}
Let $H$ be icc, let $\nu\in Z^2(H,\mathbb T)$, and let $S,T<H$
be commuting icc subgroups such that $[H:ST]<\infty$ and
$[\L_\nu(S),\L_\nu(T)]=0$. Denote by $W={\rm vC}_H(S)$.

\noindent Then $T<W$ has finite index, $W$ is icc, and there is a subgroup
$S'<S$ of finite index such that $S'$ centralizes $W$ and
$\L_\nu(S')$ commutes with $\L_\nu(W)$.
\end{lem}

\begin{proof}
Since $S$ is icc and $T$ centralizes $S$, we have $W\cap ST=T$.
Indeed, if $st\in W$, with $s\in S$ and $t\in T$, then the
$S$-conjugacy class of $s$ is finite, so $s=e$.
Consequently, $[W:T]\le[H:ST]<\infty$.
Choose representatives $w_1,\ldots,w_l$ for the left cosets of
$T$ in $W$, and let $S''=\bigcap_{j=1}^l C_S(w_j)$.
Each $w_j$ belongs to ${\rm vC}_H(S)$, so $S''$ has finite index
in $S$. Since $S$ centralizes $T$, the subgroup $S''$ centralizes
all of $W$.

\noindent Let $(v_h)_{h\in H}$ be the canonical unitaries of
$\L_\nu(H)$. The relation
$v_sv_w=\beta(s,w)v_wv_s$, for $s\in S''$ and $w\in W$,
defines a bicharacter $\beta:S''\times W\to\mathbb T$.
For each $j$, choose $m_j\ge1$ such that $w_j^{m_j}\in T$.
Since $[\L_\nu(S''),\L_\nu(T)]=0$, we have
$\beta(s,w_j)^{m_j}=\beta(s,w_j^{m_j})=1$ for all $s\in S''$.
Thus each character $s\mapsto\beta(s,w_j)$ has finite image.
Their common kernel $S'<S''$ has finite index in $S$.
Moreover, $\beta$ is trivial on $S''\times T$, so the choice of
the coset representatives gives $\beta(s,w)=1$ for all
$s\in S'$ and $w\in W$. Hence $[\L_\nu(S')
,\L_\nu(W)]=0$.

\noindent Finally, $S'W$ has finite index in $H$, since it contains
$S'T$, and $S'$ centralizes $W$. Every element with finite
conjugacy class in $W$ therefore has finite conjugacy class in
$H$. Since $H$ is icc, this element is trivial. Thus $W$ is icc.
\end{proof}

\begin{proof}[Proof of Theorem~\ref{thm:global}]
Keep with the notation of Theorem~\ref{thm: virtual product}. By the conclusion of that theorem, there is  product subgroup
$K_0\times V_0<H$ with $[H: K_0\times V_0]<\infty$, where $K_0<K$ and $V_0<V$ satisfy $[K:K_0],[V:V_0]<\infty$. Choose representatives for the finitely many cosets
of $V_0$ in $V$. Each representative centralizes a finite-index
subgroup of $K_0$, so their common centralizer $S$ in $K_0$ has
finite index. Since $K_0$ commutes with $V_0$, the group $S$
centralizes all of $V$. Moreover, $[H:SV]<\infty$.
Consequently, an element with finite conjugacy class in $V$ also has finite
conjugacy class in $H$, and hence it is trivial; thus $V$ is icc.
The group $S$ is also icc and non-amenable, since $[K_0:S]<\infty$.

\noindent Let $\beta:S\times V\to\mathbb T$ be the scalar commutation
bicharacter, and consider the subgroup
$T=\{g\in V\,|\,\beta(s,g)=1\text{ for every }s\in S\}$. By Proposition \ref{relcomprod} we have
$\L_\nu(S)'\cap \Q=\L_\nu(T)$. Since $\D\subset \L_\nu(T)$,
Theorem~\ref{thm: virtual product}(ii) gives
$f\D f\subset f\L_\nu(T)f\subset f\Q f$, with $[f\Q f : f\D f]<\infty$. Thus $[f\Q f : f\L_\nu(T) f]<\infty$ and, using Lemma \ref{groupsint}, we get
$[V:T]<\infty$. Thus $S$ and $T$ are commuting non-amenable icc
groups, their twisted group von Neumann algebras commute, and $[H:ST]<\infty$.

\noindent We also have $\L_\nu(S)\prec_\M \P_1$. Indeed, using trhe inverse intertwing and the finite index assumption we get
$\mathcal Nz\prec_\M \P_1$, where $z$ is the central support of the projection
$q\in \mathcal N$ from the statement of Theorem \ref{thm: virtual product}. The map
$x\mapsto xz$ is a nonzero normal homomorphism on the factor
$\L_\nu(S)$, and hence is faithful. Restricting the intertwining to
$\L_\nu(S)z$ gives $\L_\nu(S)z\prec_\M \P_1$, which implies the desired claim.

\noindent Using Lemma~\ref{lem:placement} we obtain a decomposition
$\M=\A_1\bar\otimes \A_2$, where $\A_1=\P_1^r$ and $\A_2=\P_2^{1/r}$
for some $r>0$, and a nonzero partial isometry $w\in \M$ such that
$p_0=ww^*\in \A_2$, $q_0=w^*w\in \L_\nu(S)'\cap \M$, and
$w\L_\nu(S)w^*\subset \A_1p_0$. Put
$W=\operatorname{vC}_H(S)$. By Lemma~\ref{lem:phasekill}, $W$ is
icc and there is a finite-index subgroup $S'<S$ such that
$\L_\nu(S')$ commutes with $\L_\nu(W)$. Proposition \ref{relcom1} implies that
$q_0\in \L_\nu(W)$.

\noindent We next replace $w$ by a unitary. Choose an integer $m$ large enough
and a projection $p'\le p_0$ in $\A_2$ with $\tau(p')=1/m$.
Then $q'=w^*p'w$ belongs to $\L_\nu(S)'\cap \M\subset \L_\nu(W)$.
Since $\A_2$ and $\L_\nu(W)$ are factors, there exist partial isometries
$a_j\in \A_2$ and $b_j\in \L_\nu(W)$, $j\in \overline{1,m}$, such that
 $a_j^*a_j=p'$, $b_jb_j^*=q'$, and 
 $\sum_{j=1}^m a_ja_j^*=
 \sum_{j=1}^m b_j^*b_j=1$.
Using these relations one can show that $u=\sum_{j=1}^m a_jwb_j$ is unitary.
For $x\in \L_\nu(S')$, write $wxw^*=\psi(x)p_0$, with
$\psi(x)\in A_1$. Since the $b_j$ commute with $x$ and the $a_j$
commute with $\A_1$, multiplication gives $uxu^*=\psi(x)$.
Consequently $u\L_\nu(S')u^*\subset \A_1$.

\noindent Passing to a finite-index subgroup does not change the virtual
centralizer, so $\operatorname{vC}_H(S')=W$. Taking commutants and
using Proposition \ref{relcom1}, we obtain
$\A_2\subset u(\L_\nu(S')'\cap \M)u^*\subset u\L_\nu(W)u^*$.
By Ge's tensor-splitting theorem \cite[Theorem A]{Ge95},
$u\L_\nu(W)u^*=\B\bar\otimes \A_2$ for a factor $\B\subset \A_1$.
The nonamenable algebra $u\L_\nu(S')u^*\subset \A_1$ commutes with
$\B$. Since $\A_1$ is solid, $\B$ cannot be diffuse, and hence
$\B\cong\mathbb M_d(\mathbb C)$ for some $d\ge1$.
Absorbing $\B$ into $\A_2$ gives a spatial tensor decomposition
$\M=\P_1^t\bar\otimes \P_2^{1/t}$, with $t=r/d$, such that
$u\L_\nu(W)u^*=\P_2^{1/t}$.

\noindent Let $H_2=W$ and $H_1=\operatorname{vC}_H(H_2)$.
Since $H_2$ is icc, $H_1\cap H_2=\{e\}$. Proposition \ref{relcom1} again, gives
$\P_1^t=u(\L_\nu(H_2)'\cap \M)u^*\subset u\L_\nu(H_1)u^*$.
Applying Ge's theorem again, we can write
$u\L_\nu(H_1)u^*=\P_1^t\bar\otimes \B_2$, where
$B_2\subset P_2^{1/t}$. However,
 $\B_2=u\bigl(\L_\nu(H_1)\cap \L_\nu(H_2)\bigr)u^*
     =u\L_\nu(H_1\cap H_2)u^*=\mathbb C1$; thus $u\L_\nu(H_1)u^*=\P_1^t$.

\noindent The two twisted subgroup von Neumann subalgebras commute and generate $\M$.
For $h_i\in H_i$, the equality $v_{h_1}v_{h_2}=v_{h_2}v_{h_1}$
implies both $h_1h_2=h_2h_1$ and equality of the scalar multipliers,
by orthogonality. Generation gives $H_1H_2=H$ and since $H_1\cap H_2=\{e\}$ we get 
$H=H_1\times H_2$. Since $H$ is icc it follows that the $H_i$s are non-amenable, icc groups. 

\noindent Finally, replace the canonical unitary associated with $(h_1,h_2)$
by $v_{h_1}v_{h_2}$. These differ by a scalar, and the two families
commute. The resulting multiplier is therefore
$\nu|_{H_1}\times\nu|_{H_2}$, yielding the cohomology assertion.\end{proof}

\noindent \emph{Proof of Theorem \ref{introthm:twisted product rigidity}.} This follows directly from Theorems \ref{thm:extraction}, \ref{thm:localfi}, \ref{thm: virtual product}, and \ref{thm:global}.\qed

\subsection{Twisted superrigidity for products of wreath-like groups}
For countable groups $A,B$ and an action $B\curvearrowright I$, we
write $\mathcal{WR}(A,B\curvearrowright I)$ for the class of
wreath-like products introduced in \cite{CIOS21}. These are
extensions $1\to A^{(I)}\to G\xrightarrow{\pi}B\to1$ such that
$gA_jg^{-1}=A_{\pi(g)j}$ for every $g\in G$ and $j\in I$, where
$A_j$ denotes the $j$-th copy of $A$ in
$A^{(I)}=\bigoplus_{j\in I}A_j$. We call $A^{(I)}$ the base.
Combining the preceding results with \cite[Theorem A]{CY26} and
\cite[Theorem F]{CFQOT26} gives the following consequence.

\begin{cor}\label{cor:wreathlike-twisted-products}
For $i=\overline{1,2}$, let $G_i\in\mathcal{WR}(A_i,B_i\curvearrowright I_i)$
be a group with property $(T)$, where $A_i$ is nontrivial
free abelian, $B_i$ is a nontrivial icc subgroup of a hyperbolic
group, and $B_i\curvearrowright I_i$ is an action on a nonempty
countable set with amenable stabilizers.
Let $\mu_i\in Z^2(G_i,\mathbb T)$ have cohomologically trivial
restriction to the base $A_i^{(I_i)}$, and put
$G=G_1\times G_2$ and $\mu=\mu_1\times\mu_2$.
Suppose that $H$ is icc, $\nu\in Z^2(H,\mathbb T)$, and
$\Theta:\L_\mu(G)\to \L_\nu(H)$ is a $*$-isomorphism.

\noindent Then there are a group isomorphism $\delta:G\to H$, a map
$b:G\to\mathbb T$, and a unitary $w\in \L_\nu(H)$ such that for every $g\in G$ we have 
\[
 \Theta(u_g)=b(g)wv_{\delta(g)}w^*
 \text { and }
 \mu\sim \nu\circ(\delta\times\delta).
\]
More precisely, $\mu(g,h)=b(g)b(h)\overline{b(gh)}
\nu(\delta(g),\delta(h))$ for all $g,h\in G$.
In particular, $H\cong G_1\times G_2$ and the isomorphism
identifies the corresponding scalar cohomology classes.
\end{cor}

\begin{proof}
Extending a scalar cochain from each base to $G_i$, we may assume
that $\mu_i$ is trivial on $A_i^{(I_i)}$. Since $A_i$ is amenable
and $B_i$ is bi-exact, \cite[Theorem A]{CY26} shows that $G_i$ is
bi-exact. The groups $G_i$ and their icc quotients $B_i$ are
infinite and have property $(T)$, so they are nonamenable.
The amenable stabilizers therefore give infinite orbits, and
\cite[Lemma 4.11]{CIOS21} shows that $G_i$ is icc.
Set $\P_i=\L_{\mu_i}(G_i)$ and identify
$P_1\bar\otimes \P_2=\L_\mu(G)$ with $\L_\nu(H)$ through $\Theta$.
Theorems~\ref{thm:extraction} and~\ref{thm:localfi} provide the
spatial finite-index inclusion required in
Theorem~\ref{thm:global}. Thus $H=H_1\times H_2$ for nonamenable
icc groups $H_i$, and, after a unitary conjugacy,
$\L_{\nu|_{H_i}}(H_i)=P_i^{t_i}$, where $t_1t_2=1$.
Moreover, $\nu$ is cohomologous to
$\nu|_{H_1}\times\nu|_{H_2}$.

\noindent Apply \cite[Theorem F]{CFQOT26} to each of these factor
isomorphisms. It gives $t_i=1$ and an isomorphism
$\delta_i:G_i\to H_i$ implementing the factor isomorphism up
to a unitary and a scalar cochain. Since the two target factor
algebras commute, the two unitaries combine into one unitary.
Taking $\delta(g_1,g_2)=\delta_1(g_1)\delta_2(g_2)$ and combining
the scalar cochains, including the cochain splitting $\nu$ and
the initial rephasing of the $\mu_i$, gives the asserted formula.
Its cocycle identity follows by applying
$\Theta$ to $u_gu_h=\mu(g,h)u_{gh}$.
\end{proof}


\section{Reconstruction for arbitrary source cocycles}
\setlength{\parindent}{0pt}

In this section we prove a reconstruction theorem for twisted group
von Neumann algebras of direct products with arbitrary scalar
$2$-cocycles. Although many of the arguments from the preceding
sections still apply, the conclusion differs from the case of product-cocycle. Specifically, after passing to a quotient by a finite normal subgroup, the
product subgroup is co-amenable, but need not have finite index.
Thus, the following result can be viewed as a co-amenable version of
Theorem~\ref{thm: virtual product}.

\begin{thm}\label{thm:general-cocycles}
Let $G_1,G_2$ be non-amenable, icc, bi-exact groups, let
$\mu\in Z^2(G_1\times G_2,\mathbb T)$, and suppose that
$\mathcal M=\mathcal L_\mu(G_1\times G_2)=\mathcal L_\nu(H)$
for a countable group $H$ and $\nu\in Z^2(H,\mathbb T)$.
Let $\mathcal P_i=\mathcal L_{\mu|_{G_i}}(G_i)$, for $i=\overline{1,2}$.
Let $K<H$ and $\mathcal N=\mathcal L_\nu(K)$, and assume that there exist nonzero projections
$p\in\mathcal P_1$ and $q\in\mathcal N$, a unital normal injective
$*$-homomorphism $\theta:p\mathcal P_1p\to q\mathcal Nq$, and a
nonzero partial isometry $v\in q\mathcal Mp$ such that
$q\mathcal Nq$ is a factor and
\[
 \theta(x)v=vx\quad\text{for every }x\in p\mathcal P_1p,
 \qquad [q\mathcal Nq:\theta(p\mathcal P_1p)]<\infty.
\]

Denote by  $V={\rm vC}_H(K)$ and $F=K\cap V$. Then the following hold:
\begin{enumerate}
\item[(i)] The group $F$ is finite, both $K$ and $V$ are non-amenable,
and $KV$ and ${\rm Comm}_H(K)$ are co-amenable in $H$.

\item[(ii)] There are a co-amenable subgroup $K_0<K$ and a finite-index
subgroup $V_0<V$ such that $C=[K_0,V_0]$ is finite and central in
$J=\langle K_0,V_0\rangle$. The group $J$ is co-amenable in $H$,
and $E=(K_0C)\cap(V_0C)$ is finite and normal in $J$, with
$|E|\le |F||C|$. Multiplication induces an isomorphism
\[
 J/E\cong(K_0C/E)\times(V_0C/E),
\]
and both factors are non-amenable.

\item[(iii)] The group $F_H={\rm FC}(H)$ is finite, $E\subset F_H$, and
$JF_H/F_H$ is a co-amenable direct product of two non-amenable groups
in $H/F_H$. In particular, if $H$ is icc or torsion-free, then $H$
contains a co-amenable direct product of two non-amenable groups.
\end{enumerate}
By Theorems~\ref{thm:extraction} and~\ref{thm:localfi}, a subgroup
$K$ satisfying the hypothesis always exists. Consequently, the
conclusion in (iii) holds for every twisted presentation in the
statement.
\end{thm}

We use coamenability for an inclusion $\mathcal{A}\subset \mathcal{M}$ in the sense that
$\mathcal{M}$ is amenable relative to $\mathcal{A}$. We recall that
$\mathcal{L}_\nu(S)\subset \mathcal{L}_\nu(H)$ is co-amenable if and only if $S<H$ is
co-amenable. 
We will also use transitivity of relative amenability and its passage
to full corners; see \cite[Lemma 2.6]{DHI16} and \cite[Section 2.6]{BMO20}.

We first record the properties of the source coordinate algebra
that replace the tensor-product decomposition used in the preceding section.

\begin{lem}\label{gen:source}
Assume the source hypotheses and notation of Theorem~\ref{thm:general-cocycles}, and
let $\mathcal{C}_2=\mathcal{P}_1'\cap \mathcal{M}$. Then $\mathcal{C}_2$ is a non-amenable factor,
$\mathcal{C}_2'\cap \mathcal{M}=\mathcal{P}_1$, and $\mathcal{P}_1\vee \mathcal{C}_2=\mathcal{P}_1\bar\otimes \mathcal{C}_2$ is
co-amenable in $\mathcal{M}$. Moreover, we have the orthogonal decomposition $L^2(\mathcal M)
=
\bigoplus_{h\in G_2}
\overline{\P_1u_h}^{\|\cdot\|_2}$
into $\P_1$-$\P_1$ bimodules, where each $u_h$ normalizes $\P_1$.\end{lem}

\begin{proof}
By Lemma~\ref{lem:comm1}, the relation
$u_gu_h=\beta(g,h)u_hu_g$, for $g\in G_1$ and $h\in G_2$,
defines a bicharacter. Let
$\Lambda_2=\{h\in G_2\,|\,\beta(g,h)=1\text{ for every }g\in G_1\}$.
This is a normal subgroup containing $[G_2,G_2]$, and
$G_2/\Lambda_2$ is abelian. In particular, $\Lambda_2$ is
nonamenable and coamenable in $G_2$. Fourier expansion, using
that $G_1$ is icc, gives $\mathcal{C}_2=\mathcal{L}_{\mu|_{G_2}}(\Lambda_2)$.

We claim that $\operatorname{vC}_{G_2}(\Lambda_2)=\{e\}$.
If $\operatorname{FC}(\Lambda_2)$ were infinite, its group algebra would be
diffuse and amenable, and the conjugation action of $\Lambda_2$
on it would be compact. Lemma~\ref{lem:compact-normalizers},
applied inside $\mathcal{L}(G_2)$, would then make $\mathcal{L}(\Lambda_2)$ amenable, a contradiction.
Thus $\operatorname{FC}(\Lambda_2)$ is finite. It is characteristic in
$\Lambda_2$ and hence normal in $G_2$, so it is trivial because
$G_2$ is icc. The group $W=\operatorname{vC}_{G_2}(\Lambda_2)$ is also normal
in $G_2$, and $W\cap\Lambda_2=\operatorname{FC}(\Lambda_2)=\{e\}$.
It follows that $W$ centralizes $\Lambda_2$. If $W$ were infinite,
solidity of $\mathcal{L}(G_2)$ would contradict non-amenability of
$\mathcal{L}(\Lambda_2)\subset \mathcal{L}(W)'\cap \mathcal{L}(G_2)$. Hence $W$ is finite,
and normality in the icc group $G_2$ gives $W=\{e\}$.

It follows that $\Lambda_2$ is icc, so $\mathcal{C}_2$ is a nonamenable
factor. Proposition \ref{relcom1} together with the claim,
give $\mathcal{C}_2'\cap \mathcal{M}=\mathcal{P}_1$. The algebras $\mathcal{P}_1$ and $\mathcal{C}_2$ commute,
and their joint trace is the product trace. Moreover,
$\mathcal{P}_1\vee \mathcal{C}_2=\mathcal{L}_\mu(G_1\times\Lambda_2)$ is coamenable in $\mathcal{M}$,
since $G_1\times\Lambda_2$ is coamenable in $G_1\times G_2$.

Finally, each $u_h$, with $h\in G_2$, normalizes $\P_1$, and
the automorphism $\theta_h={\rm ad}(u_h)|_{\P_1}$
satisfies $\theta_h(u_g)=\overline{\beta(g,h)}u_g$, for all $
 g\in G_1$.
The Fourier expansion gives the orthogonal decomposition $L^2(\mathcal M)
=
\bigoplus_{h\in G_2}
\overline{\P_1u_h}^{\|\cdot\|_2}$. Each summand is invariant under both left and right
multiplication by $\P_1$. More precisely, the unitary
identification $\xi\mapsto\xi u_h$ from $L^2(\P_1)$ onto
$\overline{\P_1u_h}^{\|\cdot\|_2}$ satisfies $a(\xi u_h)b
=
\bigl(a\xi\theta_h(b)\bigr)u_h$ for all $ a,b\in\P_1,\xi\in L^2(\P_1)$, which proves the last assertion.\end{proof}

The next lemma transfers the source structure to a corner of the
target subgroup algebra, providing coamenability, control of relative
commutants, and a uniform bound on irreducible bimodule dimensions.

\begin{lem}\label{gen:corner}
Let $\mathcal{M},\mathcal{P}_1,\mathcal{C}_2$ be as in Lemma~\ref{gen:source}, and let
$\mathcal{N}=\mathcal{L}_\nu(K)\subset \mathcal{M}$ satisfy the spatial finite-index hypothesis of Theorem~\ref{thm:general-cocycles}.
Let $\mathcal{D}=\mathcal{N}'\cap \mathcal{M}$ and $\mathcal{A}=\mathcal{N}\vee \mathcal{D}$. Suppose that
$F=\operatorname{FC}(K)$ is finite and that $\mathcal{D}\subset \mathcal{Q}\subset \mathcal{M}$, where
$\mathbb E_{\mathcal{N}}(\mathcal{Q})\subset \mathcal{L}_\nu(F)$. Then there is a nonzero projection
$f\in \mathcal{D}$ with the following properties:
\begin{enumerate}
\item[(i)] $\mathcal{N}f$ and $f\mathcal{D}f$ are non-amenable factors, and
$f\mathcal{A}f\subset f\mathcal{M}f$ is co-amenable.
\item[(ii)] The inclusion
$\mathcal{N}f\subset (f\mathcal{D}f)'\cap f\mathcal{M}f$ has finite Jones index, and
$(f\mathcal{D}f)'\cap f\mathcal{Q}f$ is finite dimensional.
\item[(iii)] A nonzero corner of $\mathcal{C}_2$ admits a spatial finite-index
embedding into $f\mathcal{D}f$. In particular, $\mathcal{C}_2\prec_{\mathcal{M}} \mathcal{D}$.
\item[(iv)] There is a constant $d<\infty$ such that every
irreducible $\mathcal{N}f$-$\mathcal{N}f$ subbimodule of $L^2(f\mathcal{M}f)$ has right
$\mathcal{N}f$-dimension at most $d$.
\end{enumerate}
\end{lem}

\begin{proof}
The support reduction and downward basic construction in the first
part of Lemma~\ref{lem:corner} use only
the spatial finite-index hypothesis of Theorem~\ref{thm:general-cocycles}. They give nonzero projections
$p\in \mathcal{P}_1$ and $e\in \mathcal{N}$, a finite-index subfactor
$\mathcal{T}\subset \mathcal{R}=p\mathcal{P}_1p$, a $\ast$-isomorphism $\psi:e\mathcal{N}e\to \mathcal{T}$, and a
nonzero partial isometry $w\in p\mathcal{M}e$ such that
$wx=\psi(x)w$ for $x\in e\mathcal{N}e$. The algebra $e\mathcal{N}e$ is a factor.
Let $\mathcal{B}=\mathcal{T}'\cap p\mathcal{M}p$, $s=ww^*\in \mathcal{B}$, and
$r=w^*w\in(e\mathcal{N}e)'\cap e\mathcal{M}e$.

We first check that $[\mathcal{B}:p\mathcal C_2]_{\rm PP}<\infty$. Let $d=[\mathcal{R}:\mathcal{T}]$ and choose a finite Pimsner--Popa basis
$v_0=p,v_1,\ldots,v_l$ for $\mathcal{R}$ over $\mathcal{T}$. The basis identities give
$\sum_i v_iv_i^*=dp$ and show the map $\mathcal E:\mathcal{B}\to p\mathcal{C}_2$, given by $\mathcal E(x)=d^{-1}\sum_{i=0}^l v_i x v_i^*$
is a normal conditional expectation with
$\mathcal E(x)\ge d^{-1}x$ for $x\in \mathcal{B}_+$. Indeed, the two
reconstruction identities imply that $\mathcal E(x)$ commutes
with $\mathcal{R}$, and $\mathcal{R}'\cap p\mathcal{M}p=p\mathcal{C}_2$. To get the same conclusion
for the expectation $\mathbb E_{p\mathcal{C}_2}$, let
$h=\sum_i v_i^*v_i$ and $\kappa=\|h\|$. For $a\in(p\mathcal{C}_2)_+$
and $x\in \mathcal{B}_+$, traciality and $ah=ha$ give
$\tau(a\mathcal E(x))=d^{-1}\tau(ahx)
\le\kappa d^{-1}\tau(ax)$. Thus
$\mathcal E(x)\le\kappa d^{-1}\mathbb E_{p\mathcal{C}_2}(x)$ and
$\mathbb E_{p\mathcal{C}_2}(x)\ge\kappa^{-1}x$, as required.

Since $p\mathcal{C}_2\subset \mathcal{B}$ and $\mathcal{C}_2'\cap \mathcal{M}=\mathcal{P}_1$, we have
$\mathcal{Z}(\mathcal{B})\subset \mathcal{T}'\cap p\mathcal{P}_1p$. The latter algebra is finite
dimensional. Choose a minimal central projection $z_0\in \mathcal{B}$
such that $sz_0\ne0$. Then $z_0\in \mathcal{P}_1$, $\mathcal{B}z_0$ is a factor,
and $\mathcal{C}_2z_0\subset \mathcal{B}z_0$ has finite index by the local index
formula. Moreover,
$\mathcal{B}z_0$ is non-amenable. Pick a projection $0\neq c\in \mathcal{C}_2$
small enough that $cz_0\precsim sz_0$ in $\mathcal{B}z_0$. Multiplying
$w$ on the left by a suitable partial isometry in $\mathcal{B}z_0$, we
may therefore assume that $s=cz_0$. This preserves the
intertwining relation and all preceding notations.

Let $z=z_{\mathcal N}(e)\in \mathscr Z(\mathcal N)$. As in
Lemma~\ref{lem:corner}, $\mathcal{N}z$ is a factor and compression gives
an isomorphism $\mathcal{D}z\to(e\mathcal{N}e)'\cap e\mathcal{M}e$, $x\mapsto ex$.
Consequently, $r=ef$ for a unique nonzero projection $f\in \mathcal{D}z$,
and taking commutants of the intertwining relation gives
\begin{equation*}
 w((e\mathcal{N}e)r)w^*=\mathcal{T}s
 \text{ and }
 w(f\mathcal{D}f)w^*=s\mathcal{B}s.
\end{equation*}
In particular, $f\mathcal{D}f$ is a non-amenable factor. Also, $\mathcal{N}f$ is
a non-amenable factor. These commuting factors generate $f\mathcal{A}f$.
The finite-index inclusion
$c\mathcal{C}_2c\,z_0\subset s\mathcal{B}s$ transfers to a unital finite-index
embedding $\rho:c\mathcal{C}_2c\to f\mathcal{D}f$ satisfying
$\rho(x)w^*=w^*x$ for $x\in c\mathcal{C}_2c$. This proves (iii).

We next verify co-amenability on this same corner. The 
factor $\mathcal{P}_1\vee \mathcal{C}_2$ is co-amenable in $\mathcal{M}$. Thus, since
$z_0\in \mathcal{P}_1$, 
$z_0(\mathcal{P}_1\vee \mathcal{C}_2)z_0$ is co-amenable in $z_0\mathcal{M}z_0$. Also, since $\mathcal{T}z_0\subset z_0\mathcal{P}_1z_0$ has finite index, so is
$(\mathcal{T}\vee p\mathcal{C}_2)z_0\subset z_0(\mathcal{P}_1\vee \mathcal{C}_2)z_0$.  Hence the
intermediate algebra $(\mathcal{T}\vee \mathcal{B})z_0$ is co-amenable in
$z_0\mathcal{M}z_0$. Since it is a factor, we can therefore compress by
$s\in(\mathcal{T}\vee \mathcal{B})z_0$ and conjugate by $w^*$, obtaining the
co-amenable inclusion $r\mathcal{A}r\subset r\mathcal{M}r$. Finally,
$0\neq r=ef\in f\mathcal{A}f$ and passage to full corners yields co-amenability of
$f\mathcal{A}f\subset f\mathcal{M}f$, proving (i).

Let $\mathcal{B}_0=\mathcal{B}'\cap p\mathcal{M}p$. The algebras $\mathcal{B}$ and $\mathcal{B}_0$ are mutual
relative commutants, so they have the same center. Moreover,
$\mathcal{T}\subset \mathcal{B}_0\subset p\mathcal{P}_1p$, because $p\mathcal{C}_2\subset \mathcal{B}$.
Thus $\mathcal{T}z_0\subset \mathcal{B}_0z_0$ is a finite-index inclusion of
factors. Since $s$ has central support $z_0$ in $\mathcal{B}$, the
full-corner commutant identity gives
$(s\mathcal{B}s)'\cap s\mathcal{M}s=\mathcal{B}_0s$. Thus $\mathcal{T}s\subset \mathcal{B}_0s$
has finite index. Transporting by $w^*$ yields
$(e\mathcal{N}e)r\subset r((f\mathcal{D}f)'\cap f\mathcal{M}f)r$ with finite index.
Next we briefly argue $(f\mathcal{D}f)'\cap f\mathcal{M}f$ is a factor. Indeed, its relative
commutant in $f\mathcal{M}f$ is $f\mathcal{D}f$, since
$(\mathcal{N}f)'\cap f\mathcal{M}f=f\mathcal{D}f$, and the two mutual commutants have
the same center. Removing the common nonzero corner
$r\in \mathcal{N}f$ proves that
$\mathcal{N}f\subset(f\mathcal{D}f)'\cap f\mathcal{M}f$ has finite index.

For the finite-dimensional assertion in (ii), let
$\mathcal{S}:=(f\mathcal{D}f)'\cap f\mathcal{Q}f$. The preceding index gives a constant
$\lambda>0$ such that $\mathbb E_{\mathcal{N}f}(x)\ge\lambda x$ for all
$x\in \mathcal{S}_+$. Since $\mathbb E_{\mathcal{N}}(f)=\tau(f)\tau(z)^{-1}z$,
we have 
$\mathbb E_{\mathcal{N}f}(x)=\tau(z)\tau(f)^{-1}\mathbb E_{\mathcal{N}}(x)f$ for $x\in f\mathcal{M}f$.
Thus $\mathbb E_{\mathcal{N}f}(\mathcal{S})\subset \mathcal{L}_\nu(F)f$, a finite-dimensional
algebra. Its normalized trace admits a constant $\eta>0$
with $\tau_f(a)f\ge\eta a$ for every positive $a$ in this
algebra. It follows that
$\tau_f(x)f\ge\eta\lambda x$ for $x\in \mathcal{S}_+$. Therefore, every nonzero projection in $\mathcal{S}$ has trace at
least $\eta\lambda$; hence $\mathcal{S}$ is finite dimensional.

Finally, by Lemma~\ref{gen:source}, the $\mathcal{R}$-$\mathcal{R}$ bimodule
$pL^2(\mathcal{M})p$ is a direct sum of automorphism bimodules, each
of right dimension one. Restricting both actions to $\mathcal{T}$
gives summands of right $\mathcal{T}$-dimension $d=[\mathcal{R}:\mathcal{T}]$.
Every irreducible $\mathcal{T}$-$\mathcal{T}$ subbimodule of this direct sum
embeds into one of these summands, by taking the polar part
of a nonzero coordinate projection. Its right dimension
is therefore at most $d$. The space $sL^2(\mathcal{M})s$ is a
$\mathcal{T}$-$\mathcal{T}$ subbimodule, since $s\in \mathcal{T}'\cap p\mathcal{M}p$.
Conjugation by $w^*$ transfers the same bound to the
$r(\mathcal{N}f)r$-$r(\mathcal{N}f)r$ subbimodules of $L^2(r\mathcal{M}r)$.
The equivalence of bimodules under compression by the common
projection $0\neq r\in \mathcal{N}f$ preserves irreducibility and
the left and right dimensions. Hence the bound also holds
for the irreducible $\mathcal{N}f$-$\mathcal{N}f$ subbimodules of $L^2(f\mathcal{M}f)$,
proving (iv).
\end{proof}

\begin{lem}\label{gen:degree}
Let $\mathcal{N}=\mathcal{L}_\nu(K)\subset \mathcal{M}$ be a unital inclusion of tracial von
Neumann algebras, and suppose that $F=\operatorname{FC}(K)$ is finite. Let
$\mathcal{Q}\subset \mathcal{M}$ be a von Neumann subalgebra normalized by the
canonical unitaries of $K$, with compact conjugation action, and
assume that $\mathbb E_{\mathcal{N}}(\mathcal{Q})\subset \mathcal{L}_\nu(F)$. Suppose that $f\in \mathcal{N}'\cap \mathcal{Q}$
is a nonzero projection, $\mathcal{N}f$ is a factor, and every
irreducible $\mathcal{N}f$-$\mathcal{N}f$ subbimodule of $L^2(f\mathcal{M}f)$ has right
$\mathcal{N}f$-dimension at most $d<\infty$. Then the dimensions of the
irreducible representations occurring in
$K\curvearrowright L^2(f\mathcal{Q}f)$ are uniformly bounded.
\end{lem}

\begin{proof}
Let $z\in\mathscr Z(\mathcal{N})$ be the support of the $\ast$-homomorphism
$\mathcal{N}\to \mathcal{N}f$, $x\mapsto xf$. Since $\mathcal{N}f$ is a factor, $z$ is a minimal
central projection, and Proposition \ref{relcom1} gives $z\in \mathcal{L}_\nu(F)$.
Identify $\mathcal{N}f$ with $\mathcal{N}z$, equipped with its normalized trace, and
let $\mathcal{A}=\mathcal{L}_\nu(F)z$. For $x\in f\mathcal{M}f$, we have
$\mathbb E_{\mathcal{N}f}(x)=\tau(z)\tau(f)^{-1}\mathbb E_{\mathcal{N}}(x)f$. Consequently,
$\mathbb E_{\mathcal{N}f}(f\mathcal{Q}f)\subset \mathcal{A}$ under this identification.

Let $m=\dim_{\mathbb C}\mathcal{A}$ and let $\tau_{\mathcal{A}}$ be the restriction
of the normalized trace of $\mathcal{N}z$. Choose $c>0$ such that
$a\mapsto\tau_{\mathcal{A}}(a)1-ca$ is completely positive on $\mathcal{A}$. Indeed,
if $\mathcal{A}=\bigoplus_j\mathbb M_{d_j}(\mathbb C)$ and
$\tau_{\mathcal{A}}=\sum_jt_j\operatorname{tr}_{d_j}$, one may take
$c=\min_j\{t_j/d_j^2\}$.

Let $\pi$ be an irreducible representation of dimension $n$
occurring in $L^2(f\mathcal{Q}f)$. Applying the Peter--Weyl projection to
bounded elements gives an invariant copy $W\subset f\mathcal{Q}f$.

Next we show the following estimate holds
\[
 cn\leq \dim_{\mathcal Nf}
 \overline{W\mathcal Nf}^{\|\cdot\|_2}\leq md.
\]
The lower bound comes from the Gram operator, and the upper bound
from a bound on the dimension of the bimodule endomorphism algebra. Choose an orthonormal basis $w_1,\ldots,w_n$ of $W$ for the
normalized trace on $f\mathcal{M}f$. On
$\mathcal H=\mathbb C^n\otimes L^2(\mathcal{N}z)$ consider the normal
left $\mathcal{N}$-representation
$\phi_\pi(v_k)=\pi(k)\otimes v_kz$ and the usual right
$\mathcal{N}z$-action. To see normality, the unitary
$\xi\otimes\delta_h\mapsto\pi(h)^*\xi\otimes\delta_h$
conjugates $\pi(k)\otimes\lambda_\nu(k)$ to
$1\otimes\lambda_\nu(k)$ on
$\mathbb C^n\otimes\ell^2(K)$; one then compresses by $1\otimes z$.

The multiplication operator $T:\mathcal H\to L^2(f\mathcal{M}f)$, given by
$T(e_i\otimes a)=w_i a$, intertwines both actions. Its Gram
operator is
$G=T^*T=(\mathbb E_{\mathcal{N}f}(w_i^*w_j))_{i,j}\in \mathbb M_n(\mathcal{A})$.
Orthonormality gives $(\operatorname{id}\otimes\tau_{\mathcal{A}})(G)=1_n$, so
$G\le c^{-1}1$. If $r$ is the support of $G$, it follows that $\dim_{\mathcal{N}f}\overline{W\mathcal{N}f}
 = (\operatorname{Tr}_n\otimes\tau_{\mathcal{A}})(r)
 \ge c(\operatorname{Tr}_n\otimes\tau_{\mathcal{A}})(G)=cn$.
Moreover, $\phi_\pi(z)G=G$, since $T$ intertwines with $\mathcal{N}f$.
Thus the left action on this range factors through $\mathcal{N}z$.

Let $\mathcal E:=\phi_\pi(\mathcal{N})'\cap \mathbb M_n(\mathcal{N}z)$. For
$X\in\mathcal E$, commutation with
$\pi(k)\otimes v_kz$ gives
$X_{khk^{-1}}=\omega(k,h)\pi(k)X_h\pi(k)^*$ for 
$\omega(k,h)\in\mathbb T$. Hence the Hilbert--Schmidt norms of
the Fourier coefficients are constant on $K$-conjugacy classes.
Square summability forces $X_h=0$ for $h\notin F$. Therefore
$\mathcal E=(\operatorname{End}(\mathbb C^n)\otimes \mathcal{A})^K$,
where $K$ acts by $\operatorname{Ad}\pi\otimes\rho$ and
$\rho$ is its conjugation representation on $\mathcal{A}$.
Let $\mathcal L$ be the compact closure of $\pi\oplus\rho$.
The representation $\pi$ remains irreducible on $\mathcal L$.
Character orthogonality, together with $|\chi_\rho|\le m$, gives
\begin{equation*}
 \dim\mathcal E
 =\int_{\mathcal L}|\chi_\pi(\ell)|^2\chi_\rho(\ell)\,d\ell
 \le m\int_{\mathcal L}|\chi_\pi(\ell)|^2\,d\ell=m.
\end{equation*}
Since $T$ intertwines the left action, $G=T^*T$ commutes with
$\phi_\pi(\mathcal N)$, so its support projection $r$ belongs to
$\mathcal E$.
The endomorphism algebra of $\overline{W\mathcal{N}f}$ is
$r\mathcal E r$. Decomposing its identity into minimal
projections shows that this bimodule is a sum of at most $m$
irreducible bimodules, counting multiplicities. Its right
$\mathcal{N}f$-dimension is therefore at most $md$. The preceding lower
bound yields $n\le md/c$, independently of $\pi$.
\end{proof}

We next use this representation-dimension bound to prove
amenability of the effective compact group when viewed as a discrete group.

\begin{lem}\label{gen:compact-amenable}
Let $\mathcal K$ be a compact group acting faithfully and
continuously by trace-preserving automorphisms on a finite von
Neumann algebra $\mathcal{Q}$ with separable predual. Suppose that the
identity component of $\mathcal K$ is abelian, that $\mathcal{D}=\mathcal{Q}^{\mathcal K}$
is a factor, and that $\mathcal{S}=\mathcal{D}'\cap \mathcal{Q}$ is finite dimensional.
If the dimensions of the irreducible representations occurring
in $L^2(\mathcal{Q})$ are uniformly bounded, then $\mathcal K$ is amenable
when viewed as a discrete group.
\end{lem}

\begin{proof}
We first assume that $\mathcal{Q}$ is a factor. Since
$\mathcal{S}^{\mathcal K}=\mathbb C1$, the action permutes the minimal
central projections of $\mathcal{S}$ transitively. Fix such a projection
$z$ and let $\mathcal K_z$ be its open stabilizer. Then
$(z\mathcal{Q}z)^{\mathcal K_z}=\mathcal{D}z$. Indeed, an element of $z\mathcal{Q}z$ fixed by
$\mathcal K_z$ extends, by summing its translates over
$\mathcal K/\mathcal K_z$, to an element of $\mathcal{D}$; compression by
$z$ recovers the original element.

Write $\mathcal{S}z=\mathbb M_n(\mathbb C)$ and let $\mathcal{R}=(\mathcal{S}z)'\cap z\mathcal{Q}z$. Thus
$z\mathcal{Q}z=\mathcal{S}z\bar\otimes \mathcal{R}$, and both tensor factors are preserved by
$\mathcal K_z$. The faithful image $\mathcal L$ of
$\mathcal K_z$ in $\operatorname{Aut}(\mathcal{R})$ acts minimally:
$\mathcal{R}^{\mathcal L}=\mathcal{D}z$ and $(\mathcal{D}z)'\cap \mathcal{R}=\mathbb Cz$.
Every irreducible representation of $\mathcal L$ occurs in
$L^2(\mathcal{R})$. Indeed, apply full spectrum for minimal compact actions
to $\mathcal{R}\bar\otimes\mathbb B(\ell^2)$, with the trivial action on
the second factor, and take a nonzero normal slice of each
irreducible subspace; see
\cite[Section~3, preceding Theorem~3.15]{ILP98}.
Restricting a direct sum of representations of bounded dimension
to an open subgroup preserves that bound. Since
$L^2(\mathcal{R})\subset L^2(\mathcal{Q})$ as $\mathcal K_z$-representations,
the irreducible representations of $\mathcal L$ have uniformly
bounded dimension. By \cite[Theorem~1]{Moore72}, $\mathcal L$
has an abelian subgroup of finite index.

We claim that the kernel $\mathcal J$ of
$\mathcal K_z\to\mathcal L$ is a compact Lie group. If
$\alpha\in\mathcal J$, its restriction to $\mathcal{S}z$ is implemented
by a unitary of $\mathcal{S}z$. Extending this unitary to a unitary
$a\in \mathcal{S}$, the automorphism
$\beta=\operatorname{Ad}(a^*)\circ\alpha$ fixes $z\mathcal{Q}z$ pointwise.
It is inner: choose finitely many partial isometries $r_i\in \mathcal{Q}$
with $r_i^*r_i\le z$ and orthogonal range projections summing
to $1$. Then $u=\sum_i\beta(r_i)r_i^*$ is a unitary and
$\beta=\operatorname{Ad}(u)$. Since $\beta$ also fixes $\mathcal{D}$
pointwise, $u\in \mathcal{S}$. Thus every element of $\mathcal J$ belongs
to the compact Lie group $\operatorname{Ad}(\mathscr U(\mathcal{S}))$.
The action is faithful, so $\mathcal J$ identifies with a closed
subgroup of this group and is itself a compact Lie group.
Its identity component is contained in that of $\mathcal K$,
and is therefore abelian. Hence $\mathcal J$ also has an abelian
subgroup of finite index. Both $\mathcal J$ and $\mathcal L$
are amenable as discrete groups, so their extension
$\mathcal K_z$ is amenable. Since $\mathcal K_z$ has finite
index in $\mathcal K$, the same holds for $\mathcal K$.

In general, $\mathscr Z(\mathcal{Q})\subset \mathcal{S}$ is finite dimensional,
and $\mathcal K$ permutes its minimal projections transitively.
For such a projection $q$, its open stabilizer acts on the
factor $q\mathcal{Q}q$ with fixed algebra $\mathcal{D}q$ and relative commutant
$\mathcal{S}q$. The faithful image of this action has abelian identity
component, and its occurring irreducible representations retain
the given dimension bound. The factor case therefore makes this
image amenable as a discrete group. The common stabilizer of
all the minimal central projections of $\mathcal{Q}$ embeds faithfully
into the finite product of these images, and hence is amenable.
It has finite index in $\mathcal K$, which proves the lemma.
\end{proof}

\begin{lem}\label{gen:ambient-kernel}
Let $H$ be a countable group admitting no conjugation-invariant mean
on $\ell^\infty(H)$ that vanishes on $c_0(H)$. Then
$F_H=\operatorname{FC}(H)$ is finite, and every finite normal subgroup $E$ of
a co-amenable subgroup $J<H$ is contained in $F_H$.
If, moreover, $J/E\cong A_1\times A_2$, then there are finite
normal subgroups $F_i\lhd A_i$ such that
$JF_H/F_H\cong(A_1/F_1)\times(A_2/F_2)$ is co-amenable in
$H/F_H$. If the $A_i$ are non-amenable, so are the $A_i/F_i$.
The hypothesis on $H$ holds, in particular, for every twisted
presentation in Theorem~\ref{thm:general-cocycles}.
\end{lem}

\begin{proof}

We first justify the last assertion, including the scalar twist.
By \cite[Proposition 1.6 and Proposition 4.10(1)]{BIP18}, the
group $G_1\times G_2$ is properly proximal. The equivalence between
proper proximality of a group and of its von Neumann algebra in
\cite[Theorem 6.4]{DKP23} also holds for scalar-twisted group
algebras, as follows from the same diagonal maps. We give the
details needed here.

Let $\mathcal{A}=\mathcal{L}_\omega(\Gamma)$, represented on
$L^2(\mathcal{A})=\ell^2\Gamma$, and let $\mathcal E$ be the diagonal
conditional expectation from $\mathbb B(\ell^2\Gamma)$ onto
$\ell^\infty(\Gamma)$. In the notation of \cite{DKP23},
$\mathcal K^{\infty,1}(\mathcal{A})$ is the closure of the compact operators
in the norm $\|T\|_{\infty,1}
=\sup_{\|x\|,\|y\|\le1}|\langle T\widehat{x},\widehat{y}\rangle|$,
where $x,y\in \mathcal{A}$. The operator system $\mathcal S(\mathcal{A})$ consists
of the bounded operators $T$ for which
$[T,J_{\mathcal{A}}aJ_{\mathcal{A}}]\in\mathcal K^{\infty,1}(\mathcal{A})$ for every $a\in \mathcal{A}$,
where $J_{\mathcal{A}}$ is the standard modular conjugation.
Write $\mathcal S(\Gamma)$ for the algebra of bounded functions
whose differences under right translations belong to $c_0(\Gamma)$.
Since $\delta_g=\widehat{u_g}$ and $u_g$ is unitary, we have
\[
 |\mathcal E(T)(g)|
 =|\langle T\widehat{u_g},\widehat{u_g}\rangle|
 \le \|T\|_{\infty,1}.
\]
The diagonal of a compact operator belongs to $c_0(\Gamma)$,
so $\mathcal E(\mathcal K^{\infty,1}(\mathcal{A}))\subset c_0(\Gamma)$.
The left and right canonical unitaries are weighted shifts, and
their conjugation actions on diagonal operators are the usual
left and right translations. Thus
$\mathcal E(\mathcal S(\mathcal{A}))\subset\mathcal S(\Gamma)$,
$\mathcal E|_{\mathcal{A}}=\tau$, and $\mathcal E$ is equivariant for left
translation. A left $\Gamma$-invariant state on
$\mathcal S(\Gamma)$ therefore gives a state on $\mathcal S(\mathcal{A})$
that extends $\tau$ and is central for every $u_g$.
Cauchy--Schwarz and $L^2$-density make this state $\mathcal{A}$-central.
Conversely, if $f\in\mathcal S(\Gamma)$, its multiplication
operator has compact commutator with every right canonical
unitary. By \cite[Lemma 6.1]{DKP23}, this multiplication operator
belongs to $\mathcal S(\mathcal{A})$. Restricting an $\mathcal{A}$-central state on
$\mathcal S(\mathcal{A})$ gives a left $\Gamma$-invariant state on
$\mathcal S(\Gamma)$. The state characterizations of proper
proximality now give the claimed equivalence.
It follows that $\mathcal{L}_\mu(G_1\times G_2)$, and hence $\mathcal{L}_\nu(H)$
and $H$, are properly proximal. By
\cite[Proposition 4.11]{BIP18}, $H$ admits no conjugation-invariant
mean vanishing on $c_0(H)$.

Suppose that $F_H$ is infinite. Choose pairwise distinct finite
$H$-conjugacy classes contained in $F_H$ and take a weak$^*$
cluster point of their uniform probability measures. This gives
a conjugation-invariant mean vanishing on every finite subset
of $H$, and hence on $c_0(H)$, a contradiction. Thus $F_H$ is
finite.

Let $E\lhd J$ be finite, with $J$ coamenable in $H$, and suppose
that $S=E\setminus F_H$ is nonempty. Let $m$ be an $H$-invariant
mean on $\ell^\infty(H/J)$. Since $S$ is invariant under
conjugation by $J$, the formula
\[
 \eta(f)=m\left(gJ\longmapsto
       \frac{1}{|S|}\sum_{s\in S}f(gsg^{-1})\right)
 \text{ for all } f\in\ell^\infty(H),
\]
defines a conjugation-invariant mean on $H$. It is supported
outside $F_H$. Every point outside $F_H$ has infinite conjugacy
class, so conjugation invariance forces its $\eta$-mass to be
zero. Thus $\eta$ vanishes on $c_0(H)$, again a contradiction.
We conclude that $E\subset F_H$.

Finally, identify $J/E$ with $A_1\times A_2$ and let
$F_i\lhd A_i$ be the coordinate projections of the finite normal
subgroup $(F_H\cap J)/E$. The inverse images in $J$ of
$F_1\times\{e\}$ and $\{e\}\times F_2$ are finite normal
subgroups of $J$. By the preceding argument both are contained
in $F_H\cap J$. Hence $(F_H\cap J)/E=F_1\times F_2$, and
$JF_H/F_H\cong(A_1/F_1)\times(A_2/F_2)$.
The invariant mean on $H/J$ passes to $H/JF_H$, which identifies
with $(H/F_H)/(JF_H/F_H)$, proving co-amenability.
Quotienting by a finite normal subgroup preserves
non-amenability, completing the proof.
\end{proof}

\begin{proof}[Proof of Theorem~\ref{thm:general-cocycles}]
\emph{Step 1: The target corner and co-amenability.}
Let $\mathcal{N}=\mathcal{L}_\nu(K)$, $\mathcal{D}=\mathcal{N}'\cap \mathcal{M}$, and $\mathcal{Q}=\mathcal{L}_\nu(V)$.
The proof that $F=\operatorname{FC}(K)$ is finite in
Theorem~\ref{thm: virtual product} uses only the spatial finite-index
hypothesis of the present theorem and the hypothesis on $\mathcal{P}_1$.
It therefore applies without change. Also, Proposition \ref{relcom1} gives $\mathcal{D}\subset \mathcal{Q}$, while
$\mathbb E_{\mathcal{N}}(\mathcal{Q})\subset \mathcal{L}_\nu(F)$ follows from $K\cap V=F$.

Applying Lemmas~\ref{gen:source} and~\ref{gen:corner} we get a nonzero projection $f\in \mathcal{D}$ such that $\mathcal{N}f$ and $f\mathcal{D}f$
are non-amenable factors, $f(\mathcal{N}\vee \mathcal{D})f\subset f\mathcal{M}f$ is co-amenable,
and $(f\mathcal{D}f)'\cap f\mathcal{Q}f$ is finite dimensional. The lemma also gives
a uniform bound on the right dimensions of the irreducible
$\mathcal{N}f$-$\mathcal{N}f$ subbimodules of $L^2(f\mathcal{M}f)$.
Since $f(\mathcal{N}\vee \mathcal{D})f\subset f\mathcal{L}_\nu(KV)f$, the latter inclusion
is co-amenable in $f\mathcal{M}f$. Relative amenability extends from this
nonzero corner to $\mathcal{M}$, since $f$ has full central support
in the factor $\mathcal M$ (see \cite[Section~2.6]{BMO20}). Thus $KV$ is
co-amenable in $H$. The containment $KV<{\rm Comm}_H(K)$ from
the proof of Theorem~\ref{thm: virtual product} yields the assertion about
the commensurator. The non-amenability of $K$ follows from
the finite-index hypothesis, and that of $V$ follows from
the nonamenable factor $f\mathcal{D}f\subset f\mathcal{Q}f$.

\emph{Step 2: A co-amenable subgroup acting trivially on $f\mathcal Qf$.}
Consider the conjugation action of $K$ on $\mathcal{Q}$. As in the proof
of Theorem~\ref{thm: virtual product}, each finite $K$-conjugacy orbit in $V$
spans a finite-dimensional invariant space of canonical unitaries.
These spaces exhaust $L^2(\mathcal{Q})$, so the action has compact closure
$\mathcal L\subset\operatorname{Aut}(\mathcal{Q})$ in the topology of pointwise $\|\cdot\|_2$-convergence. On each orbit space,
$\mathcal L$ acts by permutation matrices with scalar entries.
Let $\mathcal L^\circ$ denote the connected component of the
identity in $\mathcal L$. It acts trivially on
the finite permutation quotient and hence acts diagonally.
Since the orbit spaces span $L^2(\mathcal{Q})$, $\mathcal L^\circ$ is abelian.
Let $\mathcal L_f$ be the image of $\mathcal L$ in
$\operatorname{Aut}(f\mathcal Qf)$. It is a continuous quotient
of $\mathcal L$, so its connected component is also abelian.

Its fixed algebra is $f\mathcal{D}f$. Lemma~\ref{gen:degree} gives a uniform
bound on the dimensions of its occurring irreducible representations.
Lemma~\ref{gen:compact-amenable} therefore makes $\mathcal L_f$ amenable
as a discrete group. 
Let
\begin{equation*}
 K_1=\{k\in K\mid v_kxv_k^*=x
       \text{ for every }x\in f\mathcal Qf\}
     =\ker(K\to\mathcal L_f).
\end{equation*}

Then $K_1\lhd K$ and $K/K_1$ is amenable. In particular,
$K_1$ is coamenable in $K$ and nonamenable. By construction,
$f\mathcal{Q}f\subset \mathcal{L}_\nu(K_1)'\cap \mathcal{Q}$, so the identity on this corner
witnesses $\mathcal{Q}\prec_{\mathcal{Q}} \mathcal{L}_\nu(K_1)'\cap \mathcal{Q}$.

\emph{Step 3: A product decomposition modulo a finite subgroup.}
We apply the proofs of Lemmas~\ref{lem:transfer} and~\ref{lem:DHI}
with $K_1$ in place of $K$, retaining the original subgroup $V$.
Only the containments $V<{\rm vC}_H(K_1)$ and
$K_1< N_H(V)$ are needed in those proofs: the fixed algebras
are taken inside $\mathcal{L}_\nu(V)$ and $\mathcal{L}(V)$, and every finite Fourier
set in $V$ is centralized by a finite-index subgroup of $K_1$.
Thus scalar-phase removal gives
$\mathcal{L}(V)\prec_{\mathcal{L}(V)}\mathcal{L}(K_1)'\cap \mathcal{L}(V)$, and the almost-commuting
subgroup argument gives finite-index subgroups $K_0<K_1$ and
$V_0<V$ such that $C=[K_0,V_0]$ is finite and central in
$J=\langle K_0,V_0\rangle$.

The group $K_1V$ is co-amenable in $KV$, since
$KV/K_1V$ is a quotient of the amenable group $K/K_1$.
Moreover, $J$ has finite index in $K_1V$, bounded by
$[K_1:K_0][V:V_0]$. Hence $J$ is co-amenable in $H$, and
$K_0$ is co-amenable in $K$. The final group argument in
Theorem~\ref{thm: virtual product} applies unchanged: $E=(K_0C)\cap(V_0C)$
is finite and normal in $J$, it is contained in $FC$, and
$J/E=(K_0C/E)\times(V_0C/E)$. Both factors are non-amenable,
since $K_0$ and $V_0$ are non-amenable and the kernels are finite.
This proves (i) and (ii).

By Lemma~\ref{gen:ambient-kernel}, $F_H=\operatorname{FC}(H)$ is finite,
$E\subset F_H$, and $JF_H/F_H$ is a coamenable direct product
of two nonamenable groups in $H/F_H$. If $H$ is icc or
torsion-free, then $F_H=\{e\}$, proving (iii).
Finally, Theorems~\ref{thm:extraction} and~\ref{thm:localfi}
provide the required subgroup $K$ for every twisted presentation
in the statement.
\end{proof}

\noindent \emph{Proof of Theorem \ref{introthm:general-cocycles}.} This follows directly from Theorems \ref{thm:extraction}, \ref{thm:localfi},  and \ref{thm:general-cocycles}.\qed

\begin{rem}
No weak amenability assumption is used in
Theorem~\ref{thm:general-cocycles}. The coamenable product need
not have finite index, even when both source groups are weakly
amenable with Cowling--Haagerup constant one, as the following
example shows. The statement concerns the group quotient:
an arbitrary $\nu$ need not descend to $H/\operatorname{FC}(H)$.
\end{rem}

\subsection{A counterexample}

\noindent The coamenability conclusion in Theorem~\ref{thm:general-cocycles} is sharp; the counterexample below
shows that the product subgroup cannot, in general, be chosen to
have finite index.

\begin{thm}\label{thm:counterexample}
Let $K=\mathbb F(a_1,a_2,\ldots)$ and
$\Gamma=\mathbb F(t_1,t_2,\ldots)$, and let
$A=\bigoplus_{j\ge1}\mathbb Z_2$. Denote by $e_j$ the standard
generators of $A$, and let $r:K\to A$ and $\varepsilon:\Gamma\to A$
be the surjective homomorphisms determined by $r(a_j)=e_j$ and
$\varepsilon(t_j)=e_j$. For $s=(s_j)_j\in A$, let
$\delta_s\in\operatorname{Aut}(K)$ be given by
$\delta_s(a_j)=a_j^{(-1)^{s_j}}$. Set
$H=K\rtimes_{\delta\circ\varepsilon}\Gamma$ and
$\Gamma_0=\ker\varepsilon$. Then the following hold.
\begin{enumerate}
\item[(i)] The formula
\begin{equation}\label{eq:counterexample-cocycle}
 \mu\bigl((g,\gamma),(g',\gamma')\bigr)
 =(-1)^{\langle r(g'),\varepsilon(\gamma)\rangle}
\end{equation}
defines a normalized scalar $2$-cocycle on $K\times\Gamma$, trivial
on both factors. Here $\langle s,s'\rangle=\sum_j s_js'_j\in\mathbb Z_2$.
There is a trace preserving isomorphism
$\Phi:\mathcal L_\mu(K\times\Gamma)\to\mathcal L(H)$.

\item[(ii)] The group $H$ is torsion-free and icc, and
$\operatorname{Rad}_{\mathrm a}(J)=\{e\}$ for every finite-index
subgroup $J<H$.

\item[(iii)] No finite-index subgroup of $H$ is a direct product
of two nontrivial groups.

\item[(iv)] The subgroup $H_0=K\times\Gamma_0$ is normal and
coamenable in $H$, with infinite index, and both of its factors
are nonamenable.

\item[(v)] Let $\mathcal M=\mathcal L(H)$. Under $\Phi$, the canonical
coordinate algebras are $\mathcal P_1=\mathcal L(K)$ and
$\mathcal P_2=\mathcal L(\Gamma)$, and
\begin{equation}\label{eq:counterexample-centralizer}
 \operatorname{vC}_H(K)=C_H(K)=\Gamma_0,
 \qquad \mathcal P_1'\cap\mathcal M=\mathcal L(\Gamma_0).
\end{equation}
\noindent Moreover, $\mathcal P_2\nprec_{\mathcal M}\mathcal L(\Gamma_0)$,
although $\mathcal P_2$ is amenable relative to
$\mathcal L(\Gamma_0)$ inside $\mathcal M$.
\end{enumerate}
\end{thm}

\begin{proof}
Inverting any subset of a free basis defines an automorphism, and
$\delta_s\delta_{s'}=\delta_{s+s'}$. Thus the semidirect product is
well defined. Its multiplication is
$(k,\gamma)(k',\gamma')=(k\delta_{\varepsilon(\gamma)}(k'),\gamma\gamma')$.
We identify $K$ and $\Gamma$ with their canonical subgroups of $H$
and denote the canonical unitaries of $\mathcal M$ by $(v_h)_{h\in H}$.

\noindent We first construct the isomorphism in (i). Define a Borel map
$f:\mathbb T\to\mathbb T$ by
\[
f(z)=
 \begin{cases}
 z,&\operatorname{Im}z>0,\\
 -\overline z,&\operatorname{Im}z<0,
 \end{cases}
\]
and let $f(1)=1$ and $f(-1)=-1$.
This is a Haar-measure-preserving involution and satisfies
$f(\overline z)=-f(z)$ almost everywhere. Let $b_j=f(v_{a_j})$,
using bounded Borel functional calculus. Then each $b_j$ is a Haar
unitary and $W^*(b_j)=W^*(v_{a_j})$. Hence $(b_j)_{j\ge1}$ is a
freely independent family generating $\mathcal L(K)$. Let
$g\mapsto w_g$ be the representation of $K$ determined by
$w_{a_j}=b_j$. It follows that $\tau(w_g)=\mathbf 1_{\{e\}}(g)$
and that the $w_g$ generate $\mathcal L(K)$.
The covariance relation in $H$ gives
$v_\gamma b_jv_\gamma^*=(-1)^{\varepsilon(\gamma)_j}b_j$.
Multiplying along reduced words, including inverse letters, yields
$v_\gamma w_gv_\gamma^*
=(-1)^{\langle r(g),\varepsilon(\gamma)\rangle}w_g$.
Consequently, the unitaries $W_{(g,\gamma)}=w_gv_\gamma$ satisfy
\[
 W_{(g,\gamma)}W_{(g',\gamma')}
 =(-1)^{\langle r(g'),\varepsilon(\gamma)\rangle}
   W_{(gg',\gamma\gamma')}.
\]
Associativity proves the cocycle identity, while
\eqref{eq:counterexample-cocycle} shows that $\mu$ is normalized
and trivial on each factor. The Fourier decomposition over
$H=K\rtimes\Gamma$ gives
$\tau(w_gv_\gamma)=\mathbf 1_{\{e\}}(g)\mathbf 1_{\{e\}}(\gamma)$.
Thus $u_{(g,\gamma)}\mapsto W_{(g,\gamma)}$ preserves the canonical
trace and extends, by the GNS construction, to a normal isomorphism
onto the von Neumann algebra generated by the $W_{(g,\gamma)}$.
This algebra is $\mathcal M$, since the $w_g$ and $v_\gamma$
generate $\mathcal M$. This proves (i) and the coordinate
identifications in (v).

\noindent Write $\pi:H\to\Gamma$ for the quotient map. Since both $K$ and
$\Gamma$ are torsion-free, a finite-order element of $H$ first
projects trivially to $\Gamma$ and then is trivial in $K$.
Hence $H$ is torsion-free. If $\pi(h)\ne e$, the conjugacy class
of $h$ projects onto the infinite conjugacy class of $\pi(h)$ in
$\Gamma$. If $h\in K\setminus\{e\}$, its conjugacy class under
$K$ is already infinite. Thus $H$ is icc.

\noindent We use the following elementary facts about free groups. The
centralizer of a nontrivial element is cyclic, and roots are unique.
Moreover, a nonabelian free group has no nontrivial amenable normal
subgroup. 

\noindent Let $J<H$ have finite index and let $R\trianglelefteq J$ be
amenable. Both $\pi(J)<\Gamma$ and $J\cap K<K$ have finite index
and are nonabelian free groups. Since $\pi(R)$ is amenable and
normal in $\pi(J)$, it is trivial. Then $R\subset J\cap K$ is
again amenable and normal, so $R=\{e\}$. This proves (ii).

\noindent We next compute ${\rm vC}_H(K)$. An automorphism
$\alpha$ of a free group that fixes a finite-index subgroup
pointwise is the identity. Indeed, for each $g$ some positive power
$g^m$ belongs to that subgroup, so $\alpha(g)^m=g^m$ and uniqueness
of roots gives $\alpha(g)=g$. If
$h=(k,\gamma)\in\operatorname{vC}_H(K)$, conjugation by $h$ fixes
$C_K(h)$ pointwise, hence fixes all of $K$. Its restriction to
$K$ is $\operatorname{Inn}(k)\circ\delta_{\varepsilon(\gamma)}$.
On $K^{\mathrm{ab}}=\bigoplus_j\mathbb Z[a_j]$, inner
automorphisms act trivially, whereas $\delta_s$ sends $[a_j]$
to $(-1)^{s_j}[a_j]$. Therefore $\varepsilon(\gamma)=0$, and
then $k$ is central in $K$, so $k=e$. Conversely, every element
of $\Gamma_0$ centralizes $K$. This proves
$\operatorname{vC}_H(K)=C_H(K)=\Gamma_0$.

\noindent Suppose that $J=X\times Y$ has finite index in $H$, with $X,Y$
nontrivial, and set $K_0=J\cap K$. The commuting subgroups
$\pi(X)$ and $\pi(Y)$ generate the nonabelian free group $\pi(J)$.
If both images were nontrivial, cyclicity of centralizers would
force the generated group to be abelian. After exchanging $X,Y$,
we may assume $X\subset K$. Then $X$ is a nontrivial normal
subgroup of $K_0$, so it is nonabelian. Cyclicity of centralizers
in $K$ now gives $C_K(X)=\{e\}$. Since $Y$ centralizes $X$, we
obtain $Y\cap K=\{e\}$. Decomposing the elements of $K_0$ in
$X\times Y$ gives $X=K_0$. Hence $Y$ centralizes a finite-index
subgroup of $K$, and the preceding calculation yields
$Y\subset\Gamma_0$. It follows that
$\pi(J)=\pi(Y)\subset\Gamma_0$, contradicting
$[\Gamma:\pi(J)]<\infty$ and $\Gamma/\Gamma_0\cong A$ infinite.
This proves (iii).

\noindent Since $\Gamma_0$ acts trivially on $K$, we have
$H_0=\pi^{-1}(\Gamma_0)=K\times\Gamma_0$ and $H/H_0\cong A$.
The quotient is infinite and locally finite, hence amenable.
Thus $H_0$ is normal and coamenable, with infinite index.
The elements $t_1^2,t_2^2$ freely generate a nonabelian free 
subgroup of $\Gamma_0$. Hence both factors of $H_0$ are
nonamenable, proving (iv).

\noindent  By Proposition \ref{relcom1} we have $ \P_1'\cap \mathcal M\subseteq \L(vC_H(K))=\L(\Gamma_0)$. The reverse
inclusion follows because $\Gamma_0$ centralizes $K$. This proves
the remaining equality in \eqref{eq:counterexample-centralizer}.

\noindent Let $\mathcal B=\mathcal L(\Gamma_0)$. Since $\Gamma_0$ is normal
in $\Gamma$ and centralized by $K$, it is normal in $H$.
The cosets $t_n\Gamma_0$ are pairwise distinct. Thus, for fixed
$h,h'\in H$, the condition $ht_nh'\in\Gamma_0$ holds for at
most one $n$, and
$\mathbb E_{\mathcal B}(v_hv_{t_n}v_{h'})=0$ eventually. Using this in combinations basic $\|\cdot\|_2$-approximations it follows that 
$\|\mathbb E_{\mathcal B}(xv_{t_n}y)\|_2\to0$ for all $x,y\in \mathcal M$.
As $v_{t_n}\in\mathscr U(\mathcal P_2)$, Theorem \ref{corner} gives
$\mathcal P_2\nprec_{\mathcal M}\mathcal B$.

\noindent Next we prove  relative amenability. Let
$(\langle\mathcal M,e_{\mathcal B}\rangle, {\rm Tr})$ be the basic construction, where ${\rm Tr}$ is the canonical semifinite trace, such that
${\rm Tr}(xe_{\mathcal B}y)=\tau(yx)$, for all
$x,y\in\mathcal M$.
For each $a\in A$, pick $\gamma_a\in\Gamma$ with
$\varepsilon(\gamma_a)=a$ and let
$p_a=v_{\gamma_a}e_{\mathcal B}v_{\gamma_a}^*$.
This projection is independent of the choice of $\gamma_a$ as it is the orthogonal projection onto
$\ell^2(\gamma_a\Gamma_0)\subset\ell^2(H)$.
The projections $p_a$ are pairwise orthogonal and satisfy
$\operatorname{Tr}(p_a)=1$. For
$A_n=\langle e_1,\ldots,e_n\rangle<A$, let
 $q_n=\sum_{a\in A_n}p_a$ and consider the map $\omega_n : \langle \mathcal M,e_{\mathcal B}\rangle\to \mathbb C$ given by $\omega_n(T)=\frac{\operatorname{Tr}(q_nTq_n)}{|A_n|}$, for all $T\in\langle\mathcal M,e_{\mathcal B}\rangle$. 
Since ${\rm Tr}(q_n)=|A_n|$, each $\omega_n$ is a normal
state. For $x\in\mathcal M$, we can see that
$\operatorname{Tr}(p_axp_a)
=\tau(v_{\gamma_a}^*xv_{\gamma_a})=\tau(x)$.
Summing over $a\in A_n$ yields $\omega_n|_{\mathcal M}=\tau$. For every $\gamma \in \Gamma$ 
conjugation by $v_\gamma$ sends $p_a$ to
$p_{\varepsilon(\gamma)+a}$. Hence
$v_\gamma q_nv_\gamma^*=q_n$ whenever
$\varepsilon(\gamma)\in A_n$, and $\omega_n$ is then invariant
under ${\rm ad}(v_\gamma)$.
Since $A=\bigcup_n A_n$, this invariance holds eventually for
each fixed $\gamma\in\Gamma$.

\noindent Let $\omega$ be a weak$^*$ cluster point of $(\omega_n)_n$.
Then $\omega|_{\mathcal M}=\tau$ and
$\omega(v_\gamma T)=\omega(Tv_\gamma)$ for all $\gamma\in\Gamma$
and $T\in\langle\mathcal M,e_{\mathcal B}\rangle$. Thus, $\omega(y T)=\omega(Ty)$ for all $y\in{\rm span}\{ v_\gamma \,|\, \gamma \in \Gamma\}$, $T\in\langle\mathcal M,e_{\mathcal B}\rangle$.
To see $\mathcal P_2$-centrality, fix $x\in\mathcal P_2$ and $\eta>0$ and pick $y\in {\rm span}\{ v_\gamma \,|\,\gamma \in \Gamma\}$ with $\|x-y\|_2<\eta$. By Cauchy--Schwarz inequality we get
$|\omega(xT-Tx)|\le2\|T\|\|x-y\|_2\le2\eta \|T\|$.
Letting $\eta \searrow0 $ we get that $\omega$ is a
$\mathcal P_2$-central state on
$\langle\mathcal M,e_{\mathcal B}\rangle$ extending $\tau$.
This yields the claimed relative amenability and completes (v).

\noindent Finally, $K$ and $\Gamma$ are nonamenable icc free groups, hence
are bi-exact and weakly amenable with Cowling--Haagerup constant
one; see \cite{BO08,Ha79}.
\end{proof}

\begin{rem}
In this example, let $\mathcal N=\mathcal L(K)=\mathcal P_1$.
The spatial finite-index condition in Theorem~\textcolor{red}{\hypersetup{linkcolor=red,citecolor=red}\ref{thm: virtual product}}
holds with $p=q=v=1$ and
$\theta=\operatorname{id}_{\mathcal P_1}$, while
$K\operatorname{vC}_H(K)=H_0$ has infinite index in $H$.
The coordinate algebras satisfy $v_{t_j}b_j=-b_jv_{t_j}$ for
every $j$, so they do not give the tensor decomposition
$\mathcal M=\mathcal P_1\bar\otimes\mathcal P_2$ required in
Theorem~\textcolor{red}{\hypersetup{linkcolor=red,citecolor=red}\ref{thm: virtual product}}. Thus the scalar-twisted product presentation
alone does not imply its virtual product conclusion, even when
the source groups are weakly amenable.
\end{rem}

\bigskip
\noindent
Ionu\c{t} Chifan\\
Email: \texttt{ionut-chifan@uiowa.edu}\\
14 MacLean Hall, Department of Mathematics, The University of Iowa, Iowa City, 52246, IA, USA

\medskip
\noindent
Nandita Nair\\
Email: \texttt{nandita-nair@uiowa.edu}\\
14 MacLean Hall, Department of Mathematics, The University of Iowa, Iowa City, 52246, IA, USA


\begin{thebibliography}{CFQOT26}














\bibitem[BMO20]{BMO20}
J.~Bannon, A.~Marrakchi, N.~Ozawa,
\textit{Full factors and co-amenable inclusions},
Comm. Math. Phys. \textbf{378} (2020), no.~2, 1107-1121.
\href{https://arxiv.org/abs/1903.05395}{arXiv:1903.05395}.


\bibitem[BIP18]{BIP18} R. Boutonnet, A. Ioana, J. Peterson,  {\it Properly proximal groups and their von Neumann algebras}, Ann. Sci. Ec. Norm. Super. (4)  {\bf 54} (2021), no. 2, 445-482.

\bibitem[Br82]{Br82} K. S. Brown, {\it Cohomology of groups}, Graduate Texts in Mathematics, 87. Springer-Verlag, New York-Berlin, 1982. x+306 pp.







\bibitem[BO08]{BO08} N. P. Brown, N. Ozawa, \textit{$\mathrm{C}^\ast$-algebras and finite-dimensional approximations}, Graduate Studies in Mathematics, vol. 88, AMS, Providence, RI.







\bibitem[CdSS17]{CdSS17} I. Chifan, R. de Santiago, W. Sucpikarnon: {\it Tensor product decompositions of II$_1$ factors arising from
extensions of amalgamated free product groups}, Comm. Math. Physics {\bf 364} (2018), 1163-1194.




\bibitem[CdSS15]{CdSS15}
I. Chifan, R. de Santiago, T. Sinclair,
{\it $W^*$-rigidity for the von Neumann algebras of products
of hyperbolic groups},
Geom. Funct. Anal. {\bf 26} (2016), no. 1, 136-159.





\bibitem[CDAD20]{CDAD20} I. Chifan, A. Diaz-Arias, D. Drimbe, {\it New examples of $W^*$ and $C^*$
-superrigid groups}, Adv. Math. \textbf{412} (2023), Paper no. 108797, 57pp.



 \bibitem[CD-AD21]{CD-AD21} I. Chifan, A. Diaz-Arias, D. Drimbe, \textit{$W^*$  and $C^*$-superrigidity results for coinduced groups}, J. Funct. Anal. \textbf{284} (2023), no.1, 109730.
 



\bibitem[CFQOT26]{CFQOT26}
I.~Chifan, A.~Fern\'andez Quero, D.~Osin, H.~Tan,
\textit{$W^*$-superrigidity for property $(T)$ groups with infinite center},
Adv. Math. \textbf{496} (2026), Paper No.~110979.



\bibitem[CF26]{CF26}I.~Chifan, Z.~Flood,\textit{  Intermediate subalgebras of cross-product von Neumann algebras
arising from weakly compact actions}, Preprint 2026, arXiv:2610.33320. 


 \bibitem[CI18]{CI18} I. Chifan, A. Ioana, {\it Amalgamated free product rigidity for group von Neumann algebras}, Adv. Math., \textbf{329} (2018), 819-850.
	
	\bibitem[CIK13]{CIK13} I. Chifan, A. Ioana, Y. Kida, \textit{$W^*$-superrigidity for arbitrary actions of central quotients of braid groups}, Math. Ann. \textbf{361} (2015), 563-582.


\bibitem[CIOS21]{CIOS21} I. Chifan, A. Ioana, D. Osin, B. Sun: {\it Wreath-like products of groups and their von {N}eumann algebras {I}: {$\rm W^\ast $}-superrigidity}, Ann. of Math. (2), {\bf 198} (2023), no. 3, 1261-1303.




	


	


	
\bibitem[CKP14]{CKP14} I. Chifan, Y. Kida, S. Pant, \textit{Primeness results for von Neumann algebras associated with surface braid groups}, Int. Math. Res. Not. IMRN, \textbf{16} (2016), 4807-4848.



\bibitem[CY26]{CY26}
I.~Chifan, Z.~Yang,
\textit{Bi-exact wreath-like product groups},
preprint (2026), \href{https://arxiv.org/abs/2609.24923}{arXiv:2609.24923}.





\bibitem[CS11]{CS11} I. Chifan, T. Sinclair, {\it On the structural theory of II$_1$ factors of negatively curved groups}, Ann. Scient. Éc. Norm. Sup, {\bf 46} (2013), no. 1, 1-33.


\bibitem[CSU11]{CSU11} I. Chifan, T. Sinclair,  B. Udrea, {\it On the structural theory of {$\rm{II}_1$} factors of negatively curved groups, {II}: {A}ctions by product groups}, Adv. Math. {\bf 245} (2013), 208-236.



	
	\bibitem[CU18]{CU18} I. Chifan, B. Udrea, \textit{Some rigidity results for II$_1$ factors arising from wreath products of property (T) groups}, https://arxiv.org/abs/1804.04558. 






\bibitem[DKP23]{DKP23}
C.~Ding, S.~Kunnawalkam Elayavalli, J.~Peterson,
\textit{Properly proximal von Neumann algebras},
Duke Math. J. \textbf{172} (2023), no.~15, 2821--2894.


\bibitem[Dr21]{Dr21}
D. Drimbe,
{\it Product rigidity in von Neumann and $C^*$-algebras
via s-malleable deformations},
Comm. Math. Phys. {\bf 388} (2021), no. 1, 329-349.

\bibitem[Dr20]{Dr20}
D. Drimbe,
{\it Prime II$_1$ factors arising from actions of product groups},
J. Funct. Anal. {\bf 278} (2020), no. 5,
Paper No. 108366.



\bibitem[DHI16]{DHI16} D. Drimbe, D. Hoff, A. Ioana, {\it Prime II$_1$ factors arising from irreducible lattices in products of rank one simple Lie groups}, J. Reine Angew. Math. {\bf 757} (2019), 197-246.  

\bibitem[DV25]{DV25}
M. Donvil, S. Vaes,
{\it $W^*$-superrigidity for cocycle twisted group
von Neumann algebras},
Invent. Math. {\bf 240} (2025), no. 1, 193-260.


\bibitem[Ge98]{Ge98}
L. Ge,
{\it Applications of free entropy to finite von Neumann algebras, II},
Ann. of Math. (2) {\bf 147} (1998), no. 1, 143-157.























\bibitem[Ge95]{Ge95}
L.~Ge, \textit{A splitting property for subalgebras of tensor products},
Bull. Amer. Math. Soc. (N.S.) \textbf{32} (1995), no.~1, 57-60.


\bibitem[GK96]{GK96}
L.~Ge, R.~V.~Kadison,
\textit{On tensor products of von Neumann algebras},
Invent. Math. \textbf{123} (1996), no.~3, 453-466.













\bibitem[Ha79]{Ha79} U. Haagerup, {\it An example of a non-nuclear C$^*$-algebra, which has the metric approximation property}, Invent. Math. {\bf 50} (1978/79), 279-293.


\bibitem[HI17]{HI17}
C. Houdayer, Y. Isono,
{\it Unique prime factorization and bicentralizer problem
for a class of type III factors},
Adv. Math. {\bf 305} (2017), 402-455.









\bibitem[Io11]{Io11} A. Ioana, {\it Uniqueness of the group measure space decomposition for Popa's $\mathcal H\mathcal T$ factors}, Geom. Funct. Anal. {\bf 22} (2012), no. 3, 699-732.

\bibitem[Io10]{Io10}
A. Ioana,
{\it $W^*$-superrigidity for Bernoulli actions
of property $(T)$ groups},
J. Amer. Math. Soc. {\bf 24} (2011),
no. 4, 1175-1226.


    
	


\bibitem[IPP05]{IPP05} A. Ioana, J. Peterson, S. Popa, {\it Amalgamated free products of weakly rigid factors and calculation of their symmetry groups}, Acta Math. {\bf 200} (2008), no. 1, 85-153.
	


\bibitem[Is13]{Is13}
Y.~Isono, \textit{Weak exactness for $C^*$-algebras and application to condition (AO)},
J. Funct. Anal. \textbf{264} (2013), no.~4, 964-998.


\bibitem[Is19]{Is19}
Y. Isono,
{\it Unique prime factorization for infinite tensor product factors},
J. Funct. Anal. {\bf 276} (2019), no. 7, 2245-2278.

\bibitem[IM22]{IM22}
Y. Isono, A. Marrakchi,
{\it Tensor product decompositions and rigidity of full factors},
Ann. Sci. \'Ec. Norm. Sup\'er. (4)
{\bf 55} (2022), no. 1, 109-139.



\bibitem[ILP98]{ILP98}
M.~Izumi, R.~Longo, S.~Popa,
\textit{A Galois correspondence for compact groups of automorphisms
of von Neumann algebras with a generalization to Kac algebras},
J. Funct. Anal. \textbf{155} (1998), no.~1, 25-63.






	
	
\bibitem[MD69b]{MD69b}D. McDuff, \textit{Central sequences and the hyperfinite factor}, Proc. London Math. Soc. \textbf{21} (1970), 443-461.
	
	
	














\bibitem[Moore72]{Moore72}
C.~C.~Moore, \textit{Groups with finite dimensional irreducible representations},
Trans. Amer. Math. Soc. \textbf{166} (1972), 401-410.


%



\bibitem[OP03]{OP03}
N.~Ozawa, S.~Popa,
\textit{Some prime factorization results for type II$_1$ factors},
Invent. Math. \textbf{156} (2004), no.~2, 223-234.


\bibitem[OP07]{OP07} N. Ozawa, S. Popa, {\it On a class of II$_1$ factors with at most one Cartan subalgebra}, Ann. of Math. (2) {\bf 172} (2010), no. 1, 713-749.




 \bibitem[Oz03]{Oz03} N. Ozawa, {\it Solid von Neumann algebras}, Acta Math. {\bf 192} (2004), no. 1, 111-117.

 \bibitem[Oz04]{Oz04} N. Ozawa, {\it A Kurosh type theorem for type II$_1$ factors}, Int. Math. Res. Not. (2006), Art. ID 97560, 21 pp.

 \bibitem[Oz08]{Oz08} N. Ozawa, {\it Weak amenability of hyperbolic groups}, Groups Geom. Dyn. {\bf 2}
 (2008), 271-280.


\bibitem[Pe06]{Pe06}
J. Peterson,
{\it $L^2$-rigidity in von Neumann algebras},
Invent. Math. {\bf 175} (2009), no. 2, 417-433.


 
\bibitem[PP86]{PP86} M. Pimsner, S. Popa, {\it Entropy and index for subfactors}, Ann. Sci. Ecole Norm. Sup.  {\bf 19} (1986), 57-106.












	


\bibitem[Po83]{Po83}
S. Popa,
{\it Orthogonal pairs of $*$-subalgebras in finite von Neumann algebras},
J. Operator Theory {\bf 9} (1983), no. 2, 253-268.


\bibitem[Po03]{Po03} S. Popa, {\it Strong rigidity of II$_1$ factors arising from malleable actions of {\it w}-rigid groups. I.}, Invent. Math. {\bf 165} (2006), no. 2, 369-408.



\bibitem[Po06b]{Po06b}
S. Popa,
{\it On Ozawa's property for free group factors},
Int. Math. Res. Not. IMRN (2007), no. 11,
Art. ID rnm036, 10 pp.











 \bibitem[PV11]{PV11} S. Popa, S. Vaes, Unique {C}artan decomposition for $\rm II_1$ factors arising from arbitrary actions of free groups, \textit{Acta Math.}  \textbf{212} (2014), no. 1, 141-198.





























\end{thebibliography}
\end{document}